\documentclass{article}
\usepackage{amsfonts}
\usepackage{graphicx} % Required for inserting images
\usepackage{tikz-cd}
\title{\textbf{Geometric Properties and Deformations of \textit{p}-Cyclically Hyperbolic Compact Complex Manifolds}}
\author{ABDELOUAHAB KHELIFATI}
\date{}
\usepackage{graphicx} 
\usepackage{booktabs}
\usepackage[english]{babel}
\usepackage{amsmath}
\usepackage{amssymb}
\usepackage{amsfonts}
\usepackage{amsthm}
\usepackage{mathrsfs}
\usepackage{amscd}
\usepackage{enumitem}
\usepackage{extpfeil}
\usepackage{extarrows}
\usepackage{musicography}
\usepackage[utf8]{inputenc}
\usepackage[T1]{fontenc}
\usepackage[parfill]{parskip}
\usepackage{hyperref}
\hypersetup{colorlinks=true, linkcolor=blue, citecolor=red, urlcolor=blue
}
\usepackage{lipsum}
\usepackage{mathtools}

\usepackage[all]{xy}

\usepackage{makeidx}

\renewcommand{\thesubsection}{\arabic{section}.\arabic{subsection}}
\usepackage{fullpage}
\usepackage{amssymb, amsmath, amsthm, amscd}
\usepackage{titlesec}
\titleformat{\subsection}
  {\normalfont\Large\bfseries}
  {\thesubsection}{1em}{}
\numberwithin{equation}{section}
\theoremstyle{plain}
\newtheorem{theorem}{Theorem}[section]
\newtheorem{dfn}[theorem]{Definition}
\newtheorem{cl}[theorem]{Claim}
\newtheorem{thm}[theorem]{Theorem}
\newtheorem*{thmA}{Theorem A}
\newtheorem*{thmB}{Theorem B}
\newtheorem*{thmC}{Theorem C}
\newtheorem*{thmD}{Theorem D}
\newtheorem{prop}[theorem]{Proposition}
\newtheorem{lem}[theorem]{Lemma}
\newtheorem{cor}[theorem]{Corollary}
\newtheorem{conj}[theorem]{Conjecture}
\theoremstyle{definition}

\newtheorem{rmk}[theorem]{Remark}

\newcommand{\B}{\mathbb{B}}
\newcommand{\C}{\mathbb{C}}
\newcommand{\D}{\mathbb{D}}
\newcommand{\T}{\mathbb{T}}
\newcommand{\Hyp}{\mathbb{H}}
\newcommand{\CP}{\mathbb{P}}
\newcommand{\R}{\mathbb{R}}
\newcommand{\Sp}{\mathbb{S}}
\newcommand{\N}{\mathbb{N}}
\newcommand{\Z}{\mathbb{Z}}
\newcommand{\Q}{\mathbb{Q}}

\begin{document}

\maketitle

\vspace{5ex}

\large{\textbf{Abstract.}} We investigate $p$-cyclic hyperbolicity on compact complex manifolds in arbitrary degree. We provide a systematic study of examples and non-examples, with particular emphasis on compact non-Kähler surfaces, and obtain characterizations of cyclic hyperbolicity for several classes of higher-dimensional manifolds. We establish structural properties concerning complex submanifolds, finite étale covers and products, and revisit the monotonicity problem with respect to the degree $p$, identifying obstructions to the inheritance of subexponential growth by affine slices and obtaining partial positive results. We show that $p$-measure hyperbolicity implies $p$-cyclic hyperbolicity, but that the converse fails for every $p\geq2$. More generally, in these degrees, cyclic hyperbolicity cannot be characterized by the positive definiteness of a holomorphically contractive homogeneous infinitesimal pseudometric on decomposable $p$-vectors. Finally, we prove that $p$-cyclic hyperbolicity is not closed under holomorphic deformations for any $p\geq1$ and is not open in general for any $p\geq2$. These results reveal fundamental differences between higher-dimensional cyclic hyperbolicity and classical Kobayashi hyperbolicity.

\section{Introduction}
\hspace{2pt} The study of hyperbolicity in complex geometry has developed along two closely related directions. The first is based on intrinsic metrics and distances, beginning with the Schwarz--Pick principle and the Kobayashi pseudodistance. A complex manifold is called \textit{Kobayashi hyperbolic} if its Kobayashi pseudodistance is a genuine distance. For compact complex manifolds, Brody's theorem provides a geometric characterization: Kobayashi hyperbolicity is equivalent to the non-existence of non-constant entire curves. The key ingredient is Brody's reparametrization lemma, which allows one to extract a non-constant entire curve from a suitable sequence of holomorphic discs \cite{kobayashi1970hyperbolic,brody1978compact}.

\hspace{2pt} A different, but closely related, approach was introduced by M.~Gromov through the notion of \textit{Kähler hyperbolicity} \cite{gromov1991kahler}. A compact Kähler manifold is \textbf{Kähler hyperbolic} if it admits a Kähler metric whose lift to the universal cover is exact with a bounded primitive. M.~Gromov observed that Kähler hyperbolicity implies Kobayashi hyperbolicity \cite[Section~0.3.B]{gromov1991kahler} (see also \cite[Theorem 4.1 \& Corollary 4.2]{chen2018compact}). This metric viewpoint has since been extended to compact complex manifolds that need not be Kähler, by replacing the Kähler condition with weaker Hermitian conditions and imposing suitable boundedness requirements on the corresponding differential forms on the universal cover.

\hspace{2pt} In particular, S.~Marouani and D.~Popovici introduced \textit{balanced hyperbolicity}, together with its geometric counterpart, \textit{divisorial hyperbolicity} \cite{marouani2023balanced}. Their main result establishes that every balanced hyperbolic compact complex manifold is divisorially hyperbolic \cite[Theorem~2.8]{marouani2023balanced}. This is a higher-dimensional analogue of the implication from Kähler hyperbolicity to Kobayashi hyperbolicity: entire curves are replaced by non-degenerate holomorphic maps from $\C^{n-1}$, subject to appropriate subexponential growth conditions.

\hspace{2pt} Further metric notions were subsequently introduced by S.~Marouani, who defined \textit{SKT hyperbolicity} and \textit{Gauduchon hyperbolicity} \cite{marouani2023skt}. These notions yield two further links between metric and geometric hyperbolicity. More precisely, every SKT hyperbolic compact complex manifold is Kobayashi hyperbolic \cite[Theorem~3.5]{marouani2023skt}, whereas every Gauduchon hyperbolic compact complex manifold is divisorially hyperbolic \cite[Theorem~3.11]{marouani2023skt}. In a related direction, Y.~Ma introduced \textit{strongly Gauduchon hyperbolicity} and proved that every sG-hyperbolic compact complex manifold is divisorially hyperbolic \cite[Theorem~2.6]{ma2024strongly}. Finally, the notion of \textit{Hermitian-symplectic hyperbolicity}, introduced in \cite{khelifati2026deformations}, provides another extension of Kähler hyperbolicity to the non-Kähler setting. Every HS-hyperbolic compact complex manifold is Kobayashi hyperbolic \cite[Corollary~3.7]{khelifati2026deformations}.

\hspace{2pt} These implications reveal a striking correspondence between the degree of the differential form used to define a metric notion and the dimension of the complex Euclidean spaces that must be excluded by its geometric counterpart. This correspondence was further developed in intermediate degrees by F.~Haggui and S.~Marouani, who introduced \textit{$p$-Kähler hyperbolicity} and proved that every compact $p$-Kähler hyperbolic manifold is $p$-cyclically hyperbolic \cite[Theorem~3.15]{haggui2023compact}. Y.~Ma established the analogous implication for \textit{$p$-H-S hyperbolicity} \cite[Theorem~3.2]{ma2024strongly}. In the same spirit, we introduced \textit{$p$-SKT hyperbolicity}, extending SKT and Gauduchon hyperbolicity to arbitrary degree, and proved that every compact $p$-SKT hyperbolic manifold is $p$-cyclically hyperbolic \cite[Theorem~3.24]{khelifati2026deformations}. For every $1\leq p\leq n-1$, these notions fit into the hierarchy:
\begin{align*}
    p\text{-Kähler hyperbolicity}\Longrightarrow p\text{-HS hyperbolicity}&\Longrightarrow p\text{-SKT hyperbolicity}\\
    &\Longrightarrow p\text{-cyclic hyperbolicity},
\end{align*}
where the first two implications follow from the defining conditions of the corresponding metric notions, while the implication to $p$-cyclic hyperbolicity provides the link with geometric hyperbolicity.

\hspace{2pt} The endpoint cases clarify the meaning of this hierarchy. For $p=1$, the metric notions are respectively Kähler, HS and SKT hyperbolicity, while their geometric counterpart is Kobayashi hyperbolicity. For $p=n-1$, they recover balanced, strongly Gauduchon and Gauduchon hyperbolicity, whose geometric counterpart is divisorial hyperbolicity. In maximal degree, the recently introduced notion of Calabi--Yau hyperbolicity, defined on compact complex manifolds with holomorphically trivial canonical bundle, implies $n$-cyclic hyperbolicity \cite[Theorem~3.23]{khelifati2026calabi}. 

\hspace{2pt} A complementary approach was developed by H.~Kasuya and D.~Popovici through their notions of partial hyperbolicity, in which restrictions are imposed on entire holomorphic maps whose differentials take values in a prescribed $\mathscr{C}^\infty$ complex vector subbundle $E\subset T^{1,0}X$. They also established sufficient metric criteria for such directional hyperbolicity \cite[Theorem~5.3]{kasuya2025partially}. The case $E=T^{1,0}X$ recovers their notion of $p$-hyperbolicity, which corresponds to the full $p$-cyclic hyperbolicity considered here in the relevant range of degrees.

\hspace{2pt} The purpose of the present paper is to investigate $p$-cyclic hyperbolicity as a geometric notion in its own right, independently of the metric structures that motivated its introduction. Following the terminology used in \cite{khelifati2026deformations}, and allowing here the maximal degree $p=n$, we say that a compact complex manifold $X$ of complex dimension $n$ is \textit{$p$-cyclically hyperbolic}, for $1\leq p\leq n$, if there exists no holomorphic map $f:\C^p\longrightarrow X$ which is non-degenerate at some point and satisfies the two subexponential growth conditions recalled below. The case $p=1$ coincides with Kobayashi hyperbolicity, while the case $p=n-1$, for $n\geq2$, coincides with divisorial hyperbolicity. This definition is closely related to the notions of $p$-dimensional hyperbolicity and $p$-hyperbolicity introduced respectively by Haggui--Marouani and Kasuya--Popovici \cite[Definition~3.14]{haggui2023compact}, \cite[Definition~2.5]{kasuya2025partially}.

\hspace{2pt} Our first objective is to provide a systematic study of examples and non-examples of $p$-cyclically hyperbolic compact complex manifolds. We begin with the standard classes of compact non-Kähler surfaces, for which we obtain a detailed picture of $2$-cyclic hyperbolicity. In particular, we establish $2$-cyclic hyperbolicity for non-Kähler elliptic surfaces with hyperbolic orbifold base, Inoue surfaces, Inoue--Hirzebruch surfaces and intermediate Kato surfaces. In contrast, primary and secondary Kodaira surfaces, primary and secondary Hopf surfaces, as well as Enoki surfaces, are not $2$-cyclically hyperbolic. The proofs combine the geometry of universal coverings and holomorphic fibrations with explicit constructions of non-degenerate entire maps satisfying the required growth conditions.

\hspace{2pt} We then turn to higher-dimensional examples. Among others, we study diagonal Hopf manifolds, Oeljeklaus--Toma manifolds and Kuga manifolds. For the latter two classes, we obtain precise criteria in terms of their defining dimensions: an Oeljeklaus--Toma manifold of type $(s,t)$ is $p$-cyclically hyperbolic precisely when $p>t$, while a Kuga manifold with abelian fibers of dimension $g$ is $p$-cyclically hyperbolic precisely when $p>g$. Diagonal Hopf manifolds, on the other hand, fail to be $p$-cyclically hyperbolic in every degree.

\hspace{2pt} We also settle a question left open in the discussion of divisorial hyperbolicity of projective spaces by Marouani and Popovici \cite[Example~(V)]{marouani2023balanced}. Their linear embedding of $\C^{n-1}$ into $\CP^n$ satisfies one of the required growth conditions but fails the other, and therefore does not decide whether projective space is divisorially hyperbolic. We resolve this issue by constructing an explicit exponential holomorphic map. In fact, our construction yields the stronger statement that projective space is not $p$-cyclically hyperbolic in any degree:
\[
\CP^n\ \text{is not $p$-cyclically hyperbolic for every }1\leq p\leq n.
\]
Thus, in particular, $\CP^n$ is never divisorially hyperbolic.

\hspace{2pt} Several further examples in complex dimension three illustrate the range of possible behaviours. The non-Kähler Calabi--Yau threefolds on the connected sums $X_k=\#_k(\Sp^3\times\Sp^3)$, with $k\geq2$, constructed by R. Friedman \cite{friedman1991threefolds} and P. Lu and G. Tian \cite{lu1996complex}, are $2$-cyclically hyperbolic. This follows from their balanced hyperbolicity, using the balanced metrics constructed by Fu, Li and Yau \cite{fu2012balanced} and the vanishing of their fourth de Rham cohomology. By examining the persistence of rational curves under the conifold transitions used in these constructions, we establish the existence of Kobayashi non-hyperbolic complex structures with trivial canonical bundle on $X_k$ for $k\in\{70,85,88,92,97\}\cup\{k\geq103\}$. The details are given in Appendix~\ref{app:connected-sums}. We also examine complex structures on $\Sp^6$ arising from recent torus-fibration constructions \cite{alpoege2026modular,engel2026complexs6,viaclovsky2026twoparameter}: these examples are not $2$-cyclically hyperbolic, although their $3$-cyclic hyperbolicity remains open. Finally, compact quotients of $\mathrm{SL}_2(\C)$ provide examples which are divisorially hyperbolic and $3$-cyclically hyperbolic, while failing to be Kobayashi hyperbolic. The divisorial statement follows from their degenerate balanced geometry \cite{yachou1998varietes,marouani2023balanced}, and the $3$-cyclic statement follows from their Calabi--Yau hyperbolicity \cite{khelifati2026calabi}. We also discuss the $p$-cyclic hyperbolicity of the Iwasawa manifold and the Nakamura manifold. These results are summarized in the following theorem:
\begin{thmA}[\textbf{Examples and non-examples of \textit{p}-cyclically hyperbolic manifolds}] \leavevmode
\begin{enumerate}
    \item Among non-Kähler compact complex surfaces, elliptic surfaces with hyperbolic orbifold base, Inoue surfaces, Inoue--Hirzebruch surfaces and intermediate Kato surfaces are $2$-cyclically hyperbolic. Primary and secondary Kodaira surfaces, as well as primary and secondary Hopf surfaces, and Enoki surfaces are not $2$-cyclically hyperbolic.
    \item The non-Kähler Calabi--Yau threefolds $X_k=\#_k(\Sp^3\times\Sp^3)$ constructed by Lu--Tian are $2$-cyclically hyperbolic for every $k\geq2$. In addition, compact quotients of $\mathrm{SL}_2(\C)$ are divisorially and $3$-cyclically hyperbolic, but Kobayashi non-hyperbolic.
    \item Diagonal Hopf manifolds and Calabi-Eckmann manifolds of complex dimension $n$ are not $p$-cyclically hyperbolic for every $1\leq p\leq n$.
    \item For every $n\geq1$ and every $1\leq p\leq n$, the projective space $\CP^n$ and the complex torus $\T^n$ are not $p$-cyclically hyperbolic.
    \item An Oeljeklaus--Toma manifold of type $(s,t)$ is $p$-cyclically hyperbolic if and only if $p>t$.
    \item A compact Kuga manifold with abelian fibers of complex dimension $g$ is $p$-cyclically hyperbolic if and only if $p>g$.
\end{enumerate}
\end{thmA}
\hspace{2pt} We next establish several structural properties of $p$-cyclic hyperbolicity. These include its inheritance by compact complex submanifolds, its invariance under finite étale covers, and its behaviour under products with Kobayashi hyperbolic manifolds. We also show that Kobayashi hyperbolicity implies $p$-cyclic hyperbolicity in every degree. Conversely, the presence of an abelian submanifold of dimension at least $p$ obstructs $p$-cyclic hyperbolicity. These properties are gathered in the next theorem.
\begin{thmB}[\textbf{Basic properties of \textit{p}-cyclic hyperbolicity}]
Let $X$ and $Y$ be compact complex manifolds.
\begin{enumerate}
    \item If $X$ is $p$-cyclically hyperbolic and $Z\xhookrightarrow{\quad} X$ is a compact complex submanifold with $\dim_\C Z\geq p$, then $Z$ is $p$-cyclically hyperbolic.
    \item If $\pi:Y\longrightarrow X$ is a finite étale cover, then $X$ is $p$-cyclically hyperbolic if and only if $Y$ is $p$-cyclically hyperbolic.
    \item If $X$ is Kobayashi hyperbolic, then $X$ is $p$-cyclically hyperbolic for every $1\leq p\leq\dim_{\C}X$.
    \item If $X$ is $p$-cyclically hyperbolic and $Y$ is Kobayashi hyperbolic, then $X\times Y$ is $p$-cyclically hyperbolic.
\end{enumerate}
\end{thmB}
\hspace{2pt} We further investigate the behaviour of cyclic hyperbolicity under products, establishing a complementary criterion for the failure of $(p+q)$-cyclic hyperbolicity of product manifolds. We also formulate a conjecture asserting that the product of a $p$-cyclically hyperbolic manifold and a $q$-cyclically hyperbolic manifold is $(p+q-1)$-cyclically hyperbolic.

\hspace{2pt} We then revisit the monotonicity problem raised in \cite[Problem~2]{khelifati2026deformations}, namely whether $p$-cyclic hyperbolicity implies $(p+1)$-cyclic hyperbolicity. A natural approach consists in restricting entire holomorphic maps to suitable affine subspaces of their domains. We show that, although condition~(\textit{ii}) is inherited by almost every parallel affine slice on which the restricted map is non-degenerate, the boundary-to-volume estimate required by condition~(\textit{i}) may fail on such slices, even in the Kähler setting. This reveals a substantial obstruction to the slicing approach. Nevertheless, we obtain several partial positive results through compactness arguments, nonlinear holomorphic reparametrizations and additional volume growth hypotheses, without imposing any Kähler assumption.

\hspace{2pt} The next result concerns the relationship between $p$-cyclic hyperbolicity and the infinitesimal geometry encoded by the Kobayashi--Eisenman pseudometric. Recall that $X$ is called \textit{$p$-measure hyperbolic} if its $p$-dimensional Kobayashi--Eisenman pseudometric is locally uniformly positive definite on decomposable $p$-vectors. We prove that $p$-measure hyperbolicity excludes all non-degenerate holomorphic maps from $\C^p$, independently of their growth, and therefore implies $p$-cyclic hyperbolicity. The converse fails for every $p\geq2$. More generally, we show that the obstruction is intrinsic to holomorphically contractive infinitesimal pseudometrics on decomposable $p$-vectors.
\begin{thmC}[\textbf{Relation with metric notions of hyperbolicity}]
Let $X$ be a compact complex manifold and let $1\leq p\leq\dim_{\C}X$.
\begin{enumerate}
    \item If $X$ is $p$-measure hyperbolic, then there exists no non-degenerate holomorphic map $f:\C^p\longrightarrow X$. In particular, $X$ is $p$-cyclically hyperbolic. For every $p\geq2$, the converse implication fails, even among compact K\"ahler manifolds.
    \item More generally, for every $p\geq2$, $p$-cyclic hyperbolicity cannot be characterized by the positive definiteness of any finite homogeneous infinitesimal pseudometric on decomposable $p$-vectors that is contractive under holomorphic maps.
\end{enumerate}
\end{thmC}
\hspace{2pt} Finally, we investigate the behaviour of $p$-cyclic hyperbolicity under holomorphic deformations. We prove that $p$-cyclic hyperbolicity is not closed under holomorphic deformations for any $p\geq1$, and that it is not open in general for any $p\geq2$. The non-closedness construction relies on the classical family of R. Brody and M. Green \cite{brody1977family}, while the failure of openness is obtained by exploiting a deformation of Inoue--Hirzebruch surfaces into Enoki surfaces due to G. Dloussky \cite{dloussky2014from}, together with suitable product constructions.
\begin{thmD}[\textbf{Deformation properties}] \leavevmode
\begin{enumerate}
    \item For every $1\leq p$, $p$-cyclic hyperbolicity is not closed under holomorphic deformations.
    \item For every $2\leq p$, $p$-cyclic hyperbolicity is not open under holomorphic deformations.
\end{enumerate}
\end{thmD}

\section{\textit{p}-Cyclic hyperbolicity}
Throughout this paper, $X$ will be a compact connected complex manifold of complex dimension $\dim_\C X=n\geq 2$ unless otherwise stated. Moreover, for any semi-positive $(1,1)$-form $\gamma$ on a complex manifold and any integer $1\leq p\leq n$, we will use the notation: $\gamma_p=\dfrac{\gamma^p}{p!}$. Also for any $r>0$, let $\B_r=\{z\in\C^p\hspace{1pt}:\hspace{1pt}|z|<r\}\subset \C^p$ be the open ball of radius $r$ centered at the origin $0\in\C^p$, and let $\Sp_r=\partial\B_r=\{z\in\C^p\hspace{1pt}:\hspace{1pt}|z|=r\}\subset\C^p$ be the sphere of radius $r$ centered at the origin $0\in\C^p$.

\subsection{Definition and examples}
Let $\omega$ be a Hermitian metric on $X$, and let $f:\C^p\longrightarrow X$ be a holomorphic map, with $1\leq p\leq n$, which is \textit{non-degenerate} at some point $z_0\in\C^p$, i.e. $d_{z_0}f:\C^p\longrightarrow T^{1,0}_{f(z_0)}X$ is of maximal rank $p$. Set $\displaystyle\Sigma_f:=\{z\in\C^p\hspace{1pt}:\hspace{1pt}\operatorname{rank}_\C d_zf<p\}$. This is a proper analytic subset of $\C^p$. Thus, $f^*\omega$ defines a possibly \textit{degenerate metric} on $\C^p$, with degeneration set $\Sigma_f$; that is, $f^*\omega\geq0$ on $\C^p$ and $f^*\omega$ defines a genuine Hermitian metric on $\C^p\setminus\Sigma_f$. We do not assume that $f$ is non-degenerate at the origin, since, as we shall see below, the subexponential growth condition is not necessarily preserved under translations of the source. For any $r>0$, we define the \textbf{($\omega,f$)-volume} of the ball $\B_r\subset\C^p$ by: $\displaystyle V_{\omega,f}(r):=\int_{\B_r}f^*\omega_p>0$. For any $z\in\C^p$, let $\beta(z)=|z|^2$ be its squared Euclidean norm. By definition of the Hodge star operator induced by the Hermitian metric $f^*\omega$ on $\C^p\setminus\Sigma_f$, we have: 
\[
\dfrac{d\beta(z)}{|d\beta(z)|_{f^*\omega}}\wedge*_{f^*\omega}\left(\dfrac{d\beta(z)}{|d\beta(z)|_{f^*\omega}}\right)=f^*\omega_p(z),\quad\forall z\in\C^p\setminus(\Sigma_f\cup\{0\}).
\]
Consequently, the restriction of the $(2p-1)$-form $\displaystyle d\sigma_{\omega,f}:=*_{f^*\omega}\left(\dfrac{d\beta}{|d\beta|_{f^*\omega}}\right)$ to $\Sp_r\setminus\Sigma_f$, coincides with the hypersurface measure induced by $f^*\omega$ on $\Sp_r\setminus\Sigma_f$. This measure extends continuously to $\Sp_r$ as the hypersurface density associated with the restriction of the possibly degenerate metric $f^*\omega$ to $T\Sp_r$. Since $\Sigma_f\cap\Sp_r$ has zero Euclidean hypersurface measure, the degeneration set does not affect the computation of the corresponding area. We therefore define the \textbf{($\omega,f$)-area} of the sphere $\Sp_r$ by $\displaystyle A_{\omega,f}(\Sp_r):=\int_{\Sp_r}d\sigma_{\omega,f,r}>0$, where $\displaystyle\sigma_{\omega,f,r}=\left(d\sigma_{\omega,f}\right)_{|\Sp_r\setminus\Sigma_f}$, with the continuous extension of the hypersurface density understood. Although the norm $|d\beta|_{f^*\omega}$ is only defined on $\C^p\setminus\Sigma_f$, the product $|d\beta|_{f^*\omega}d\sigma_{\omega,f,r}$ admits a smooth extension across $\Sigma_f\cap\Sp_r$. Indeed: $\displaystyle *_{f^*\omega}d\beta=i(\bar\partial-\partial)\beta\wedge\frac{(f^*\omega)^{p-1}}{(p-1)!}$ on $\C^p\setminus\Sigma_f$. Hence, on $\Sp_r\setminus\Sigma_f$, we have: $\displaystyle |d\beta|_{f^*\omega}d\sigma_{\omega,f,r}=\left(i(\bar\partial-\partial)\beta\wedge\frac{(f^*\omega)^{p-1}}{(p-1)!}\right)_{|\Sp_r}$. The differential form on the right-hand side is smooth on all of $\C^p$, so the boundary integral appearing in the following definition is well defined and finite for every $r>0$.

\begin{dfn}[Definition 2.3, \cite{marouani2023balanced} and Definition 2.3, \cite{kasuya2025partially}]
In the same setting, we say that $f$ has \textbf{subexponential growth} if:
\renewcommand{\labelenumi}{$($\textit{\roman{enumi}}$)$}
\begin{enumerate}
    \item $\exists C_0,r_0>0$ such that: $\displaystyle I_{\omega,f}(r):=\int_{\Sp_r}|d\beta|_{f^*\omega}d\sigma_{\omega,f,r}\leq C_0rV_{\omega,f}(r)$, $\forall r>r_0$.
    \item $\forall\lambda>0$, we have: $\displaystyle\underset{t\longrightarrow+\infty}{\limsup}\left(\dfrac{t}{\lambda}-\log F(t)\right)=+\infty$, where $\displaystyle F(t):=\int_0^tV_{\omega,f}(r)\,dr$.
\end{enumerate}
\label{1}
\end{dfn}
\begin{rmk}
\begin{enumerate}
    \item As already observed in \cite[Remark 3.21]{khelifati2026deformations}, since $X$ is compact, any two Hermitian metrics on $X$ are uniformly equivalent. Consequently, the subexponential growth condition is independent of the choice of Hermitian metric on $X$. Indeed, let $\omega_0$ and $\omega_1$ be two Hermitian metrics on $X$. By compactness, there exist constants $0<c\leq C$ such that $c\omega_0\leq\omega_1\leq C\omega_0$. Let $f:\C^p\longrightarrow X$ be a holomorphic map which is non-degenerate at some point, and set $h_j:=f^*\omega_j$ for $j\in\{0,1\}$. The preceding inequalities yield: $\displaystyle c^pV_{\omega_0,f}(\B_r)\leq V_{\omega_1,f}(\B_r)\leq C^pV_{\omega_0,f}(\B_r)$. In particular, we obtain $c^pF_0(t)\leq F_1(t)\leq C^pF_0(t)$. Hence, $\left|\log F_1(t)-\log F_0(t)\right|$ is uniformly bounded, which shows that condition~(\textit{ii}) holds with respect to $\omega_0$ if and only if it holds with respect to $\omega_1$. On the other hand, the uniform equivalence of $h_0$ and $h_1$ on $\C^p\setminus\Sigma_f$ yields: $\displaystyle |d\beta|_{h_1}\leq c^{-\frac{1}{2}}|d\beta|_{h_0}$. Moreover, the induced hypersurface measures on $\Sp_r\setminus\Sigma_f$ satisfy: $\displaystyle d\sigma_{\omega_1,f,r}\leq C^{\frac{2p-1}{2}}d\sigma_{\omega_0,f,r}$. Since $\Sigma_f\cap\Sp_r$ has zero Euclidean hypersurface measure and the weighted hypersurface densities extend smoothly across $\Sigma_f\cap\Sp_r$, these inequalities can be integrated over $\Sp_r$. Suppose that $f$ satisfies condition~(\textit{i}) with respect to $\omega_0$, then: $\displaystyle I_{\omega_1,f}(r)\leq c^{-\frac{1}{2}}C^{\frac{2p-1}{2}}I_{\omega_0,f}(r)\leq c^{-\frac{1}{2}}C^{\frac{2p-1}{2}}C_0rV_{\omega_0,f}(\B_r)\leq c^{-\frac{2p+1}{2}}C^{\frac{2p-1}{2}}C_0rV_{\omega_1,f}(\B_r)$, for all sufficiently large $r$. Interchanging the roles of $\omega_0$ and $\omega_1$, we conclude that condition~(\textit{i}) holds with respect to $\omega_0$ if and only if it holds with respect to $\omega_1$.
    \item Condition~(\textit{ii}) is precisely what motivates the terminology \textit{subexponential growth}. Indeed, since $f$ is non-degenerate at some point, its volume function is positive and non-decreasing, so $F(t)\longrightarrow+\infty$ as $t\longrightarrow+\infty$. Consequently, condition~(\textit{ii}) is equivalent to: $\displaystyle\liminf_{t\longrightarrow+\infty}\dfrac{\log F(t)}{t}=0$. In other words, for every $\varepsilon>0$, there exists a sequence $t_k\longrightarrow+\infty$ such that $F(t_k)e^{-\varepsilon t_k}\longrightarrow0$. Furthermore, the monotonicity of the volume function gives: $\displaystyle F(t)\leq tV_{\omega,f}(\B_t)\leq F(2t)$, $\forall t>0$. It follows that condition~(\textit{ii}) is also equivalent to: $\displaystyle\liminf_{t\longrightarrow+\infty}\dfrac{\log V_{\omega,f}(\B_t)}{t}=0$. In particular, any holomorphic map with at most polynomial volume growth satisfies condition~(\textit{ii}).
    \item Unlike the independence of the choice of Hermitian metric on the target, the invariance of the subexponential growth condition under changes of coordinates on the source is more delicate. In particular, let $a\in\C^p$, let $\ell_a:\C^p\longrightarrow\C^p$ be the translation defined by $\ell_a(z)=z+a$, and set $f_a:=f\circ\ell_a$. Since: $\displaystyle\B_{r-|a|}\subset\ell_a(\B_r)\subset\B_{r+|a|}$, $\forall r>|a|$, we obtain: $\displaystyle V_{\omega,f}(\B_{r-|a|})\leq V_{\omega,f_a}(\B_r)\leq V_{\omega,f}(\B_{r+|a|})$. In particular, if $f$ satisfies condition~(\textit{ii}), there exists a sequence $r_j\longrightarrow+\infty$ such that: $\displaystyle\frac{\log V_{\omega,f}(\B_{r_j})}{r_j}\longrightarrow0$. Putting $s_j:=r_j-|a|$, we obtain, for all sufficiently large $j$: $\displaystyle\frac{\log V_{\omega,f_a}(\B_{s_j})}{s_j}\leq\frac{r_j}{r_j-|a|}\frac{\log V_{\omega,f}(\B_{r_j})}{r_j}\longrightarrow0$. Since the volume function of $f_a$ is positive and non-decreasing, this proves that $f_a$ satisfies condition~(\textit{ii}). Applying the same argument to the inverse translation $\ell_{-a}$, we conclude that condition~(\textit{ii}) is invariant under translations of the source. In contrast, condition~(\textit{i}) is not invariant under translations in general. The difficulty lies in the fact that the preceding inclusions control the volume functions but do not provide the required comparison of the boundary integrals with the corresponding volume functions. For $p=1$, this difficulty does not arise, since, as we shall see below, $\displaystyle I_{\omega,f}(r)=4\pi r^2$, independently of the choice of the map $f$. Thus, condition~(\textit{i}) is equivalent to the existence of a constant $c>0$ such that $V_{\omega,f}(r)\geq cr$ for all sufficiently large $r$, which is clearly invariant under translations by the preceding volume comparisons. However, for every $p\geq2$, translation invariance fails, even when the target is a compact complex torus endowed with a flat Kâhler metric, as shown by the following proposition:
\end{enumerate}
\end{rmk}
\begin{prop}
For every $p\geq2$, condition~$(i)$ of subexponential growth is not invariant under translations of the source.
\end{prop}
\begin{proof}
Let $E$ be an elliptic curve, let $q:\C\longrightarrow E$ be the quotient map, and let $\omega_E$ be the flat K\"ahler metric on $E$ normalized by $\displaystyle q^*\omega_E=\frac{i}{2}\,dz\wedge d\bar z$. We equip the compact complex torus $X:=E^p$ with the product K\"ahler metric $\omega$. We write the coordinates on $\C^p$ as $(z,w,\zeta)$, where $z,w\in\C$ and $\zeta=(\zeta_1,\ldots,\zeta_{p-2})\in\C^{p-2}$. Let $P:\C\longrightarrow\C$ be an entire function satisfying $P(0)=1$, to be specified later, and let $H:\C\longrightarrow\C$ be an entire primitive of $P$. Let $f:\C^p\longrightarrow X$, $\displaystyle f(z,w,\zeta)=\bigl(q(H(z)),q((w+1)^2),q(\zeta_1),\ldots,q(\zeta_{p-2})\bigr)$. Clearly, $f$ is non-degenerate at the origin. Letting $\ell:\C^p\longrightarrow\C^p$ be the translation defined by $\ell(z,w,\zeta)=(z,w-1,\zeta)$, we set $\displaystyle g:=f\circ\ell$, which is non-degenerate outside the proper analytic subset $\{P(z)=0\}\cup\{w=0\}$. For simplicity, we put $V_\varphi(r):=V_{\omega,\varphi}(\B_r)$ and $I_\varphi(r):=I_{\omega,\varphi}(r)$ for $\varphi\in\{f,g\}$. Let $\displaystyle\omega_{\mathrm{eucl}}:=\frac{i}{2}\partial\bar\partial\beta$ denote the standard Euclidean Hermitian form on $\C^p$. Since $\omega$ is K\"ahler, the differential-form expression for the weighted hypersurface density established above, together with Stokes' theorem, gives:
\[
I_\varphi(r)=\int_{\Sp_r}i(\bar\partial-\partial)\beta\wedge\frac{(\varphi^*\omega)^{p-1}}{(p-1)!}=4\int_{\B_r}\omega_{\mathrm{eucl}}\wedge\frac{(\varphi^*\omega)^{p-1}}{(p-1)!}.
\]
Denoting by $h_\varphi$ the Hermitian matrix of $\varphi^*\omega$ relative to the Euclidean metric, and by $\sigma_{p-1}(h_\varphi)$ the $(p-1)$-st elementary symmetric function of its eigenvalues, we obtain:
\[
V_\varphi(r)=\int_{\B_r}\det h_\varphi\,dV_{\mathrm{eucl}},\qquad I_\varphi(r)=4\int_{\B_r}\sigma_{p-1}(h_\varphi)\,dV_{\mathrm{eucl}}.
\]
These identities remain valid in the presence of a non-empty degeneration set, since the corresponding differential forms extend smoothly across that set. Putting $\mu(z):=|P(z)|^2$, the Hermitian matrices of $f^*\omega$ and $g^*\omega$ are respectively given by:
\[
h_f=\operatorname{diag}\bigl(\mu(z),4|w+1|^2,1,\ldots,1\bigr),\qquad h_g=\operatorname{diag}\bigl(\mu(z),4|w|^2,1,\ldots,1\bigr).
\]
Consequently for $f$: $\displaystyle\det h_f=4\mu(z)|w+1|^2$, $\displaystyle\sigma_{p-1}(h_f)=\mu(z)+4|w+1|^2+(p-2)\det h_f$, and for $g$: $\displaystyle\det h_g=4\mu(z)|w|^2$, $\displaystyle\sigma_{p-1}(h_g)=\mu(z)+4|w|^2+(p-2)\det h_g$. We first show that $f$ satisfies condition~(\textit{i}) independently of the choice of $P$. Indeed, denoting by $dA$ the Euclidean area measure on $\C$, we have, for every $s>0$: $\displaystyle\int_{|w|<s}|w+1|^2\,dA(w)=\pi s^2+\dfrac{\pi}{2}s^4$. Moreover, since $\mu$ is subharmonic and $\mu(0)=1$, the submean inequality gives $\displaystyle\int_{|z|<s}\mu(z)\,dA(z)\geq\pi s^2$. Applying Fubini's theorem to the $w$-slices and the $z$-slices of $\B_r$, respectively, we obtain:
\[
\int_{\B_r}\mu(z)\,dV_{\mathrm{eucl}}\leq\frac14V_f(r),\qquad 4\int_{\B_r}|w+1|^2\,dV_{\mathrm{eucl}}\leq V_f(r).
\]
It follows from the expression of $\sigma_{p-1}(h_f)$ that: $I_f(r)\leq(4p-3)rV_f(r)$ for every $r\geq1$. Thus, $f$ satisfies condition~(\textit{i}). We now examine the translated map $g$. By the expressions of $\det h_g$ and $\sigma_{p-1}(h_g)$, we have $\displaystyle V_g(r)=4\int_{\B_r}\mu(z)|w|^2\,dV_{\mathrm{eucl}}$ and $\displaystyle I_g(r)\geq4\int_{\B_r}\mu(z)\,dV_{\mathrm{eucl}}$. Integrating first with respect to the variables $(w,\zeta)\in\C^{p-1}$, we obtain:
\[
V_g(r)=\frac{4\pi^{p-1}}{p!}\int_{|z|<r}(r^2-|z|^2)^p\mu(z)\,dA(z).
\]
Differentiating with respect to $r$, which is justified by the smoothness of $\mu$ and the vanishing of the integrand on the boundary of the disc of radius $r$, gives:
\[
V_g'(r)=\frac{8\pi^{p-1}r}{(p-1)!}\int_{|z|<r}(r^2-|z|^2)^{p-1}\mu(z)\,dA(z)=8r\int_{\B_r}\mu(z)\,dV_{\mathrm{eucl}}.
\]
Consequently, $\displaystyle I_g(r)\geq\frac{V_g'(r)}{2r}$. If $g$ were to satisfy condition~(\textit{i}), there would exist constants $C_0,r_0>0$ such that: $\dfrac{V_g'(r)}{V_g(r)}\leq2C_0r^2$, $\forall r>r_0$. Integrating this inequality, we would obtain $\displaystyle\log V_g(r)\leq\log V_g(r_0)+\frac{2C_0}{3}(r^3-r_0^3)$ for every $r\geq r_0$. In particular, condition~(\textit{i}) for $g$ necessarily implies that $\log V_g(r)=O(r^3)$. It therefore remains to construct an entire function $P$ for which $f$ satisfies condition~(\textit{ii}), while $\log V_g(r)$ is not bounded above by a polynomial of degree three. To this end, we consider a lacunary entire function of the following form: $\displaystyle P(z):=1+\sum_{j=1}^{+\infty}2^{-j}\left(\frac{z}{R_j}\right)^{m_j}$, where $(R_j)_{j\geq1}$ and $(m_j)_{j\geq1}$ are strictly increasing sequences of positive real numbers and positive integers, respectively, constructed inductively as follows. Suppose that $R_1,\ldots,R_{j-1}$ and $m_1,\ldots,m_{j-1}$ have already been chosen, and put $\displaystyle P_{j-1}(z):=1+\sum_{k=1}^{j-1}2^{-k}\left(\frac{z}{R_k}\right)^{m_k}$, with $P_0\equiv1$. Since $P_{j-1}$ is a polynomial, we may choose $R_j\geq j$, with $R_j>2R_{j-1}$ when $j\geq2$, sufficiently large to ensure that: $\displaystyle\sup_{|z|\leq R_j}|P_{j-1}(z)|\leq e^{R_j/j}$. We then choose an integer $m_j\geq R_j^4$, with $m_j>m_{j-1}$ when $j\geq2$. Since $R_j\longrightarrow+\infty$, the series defining $P$ converges normally on every compact subset of $\C$: indeed, for any fixed $R>0$ and all sufficiently large $j$, we have $\displaystyle\sup_{|z|\leq R}2^{-j}\left|\frac{z}{R_j}\right|^{m_j}\leq2^{-j}$. Hence, $P$ is an entire function satisfying $P(0)=1$. By construction, we have:
\[
|P(z)|\leq|P_{j-1}(z)|+\sum_{k=j}^{+\infty}2^{-k}\left|\frac{z}{R_k}\right|^{m_k}\leq e^{R_j/j}+1,\quad\forall|z|\leq R_j.
\]
Consequently, there exists a constant $C>0$, independent of $j$, such that:
\[
V_f(R_j)=4\int_{\B_{R_j}}|P(z)|^2|w+1|^2\,dV_{\mathrm{eucl}}\leq CR_j^{2p}(R_j+1)^2e^{2R_j/j}.
\]
Since $R_j\longrightarrow+\infty$, we infer that:
\[
\limsup_{j\longrightarrow+\infty}\frac{\log V_f(R_j)}{R_j}\leq\limsup_{j\longrightarrow+\infty}\left(\frac{\log C+2p\log R_j+2\log(R_j+1)}{R_j}+\frac2j\right)=0.
\]
On the other hand, the positivity and monotonicity of $V_f$ imply that $\displaystyle\liminf_{r\longrightarrow+\infty}\frac{\log V_f(r)}{r}\geq0$. Hence, $\displaystyle\liminf_{r\longrightarrow+\infty}\frac{\log V_f(r)}{r}=0$, which proves that $f$ satisfies condition~(\textit{ii}). Thus, $f$ has subexponential growth. Since condition~(\textit{ii}) is invariant under translations of the source, $g$ also satisfies this condition. Finally, we establish a lower bound for $V_g(2R_j)$. Since all the coefficients of $P$ are non-negative, we have: $\displaystyle P\left(\frac32R_j\right)\geq2^{-j}\left(\frac32\right)^{m_j}$. Consider the disc $\displaystyle D_j:=\left\{z\in\C:\left|z-\frac32R_j\right|<\frac14R_j\right\}$. For every $z\in D_j$, we have $\displaystyle|z|\leq\frac74R_j$ and hence $\displaystyle4R_j^2-|z|^2\geq\frac{15}{16}R_j^2$. Applying the submean inequality to $\mu=|P|^2$ on $D_j$, we obtain:
\[
\int_{D_j}\mu(z)\,dA(z)\geq\frac{\pi R_j^2}{16}\left|P\left(\frac32R_j\right)\right|^2\geq\frac{\pi R_j^2}{16}\,4^{-j}\left(\frac32\right)^{2m_j}.
\]
Combining this inequality with the expression of $V_g$ established above, we infer that:
\[
\begin{aligned}
V_g(2R_j)&=\frac{4\pi^{p-1}}{p!}\int_{|z|<2R_j}(4R_j^2-|z|^2)^p\mu(z)\,dA(z)\\
&\geq\frac{4\pi^{p-1}}{p!}\left(\frac{15}{16}R_j^2\right)^p\int_{D_j}\mu(z)\,dA(z)\\
&\geq c_pR_j^{2p+2}4^{-j}\left(\frac32\right)^{2m_j},
\end{aligned}
\]
where $c_p>0$ is independent of $j$. Recalling that $m_j\geq R_j^4$ and $R_j\geq j$, we conclude that:
\[
\frac{\log V_g(2R_j)}{(2R_j)^3}\geq\frac{\log c_p+(2p+2)\log R_j-j\log4+2R_j^4\log(3/2)}{8R_j^3}\underset{j\longrightarrow+\infty}{\longrightarrow}+\infty.
\]
This contradicts the estimate $\log V_g(r)=O(r^3)$ that would follow from condition~(\textit{i}). Therefore, $g=f\circ\ell$ satisfies condition~(\textit{ii}) but fails to satisfy condition~(\textit{i}), although $f$ has subexponential growth. This completes the proof.
\end{proof}
\begin{dfn} We say that $X$ is $p$\textbf{-cyclically hyperbolic} for some $1\leq p\leq n$ if there is no holomorphic map $f:\C^p\longrightarrow X$ that is non-degenerate at some point $x_0\in\C^p$ and has subexponential growth in the sense of Definition~\ref{1} $($see \cite[Definition 3.14]{haggui2023compact}, \cite[Definition 2.5]{kasuya2025partially}, \cite[Definition 3.22]{khelifati2026deformations}$)$.
\end{dfn}
\begin{rmk}\cite[Remark 3.23]{khelifati2026deformations}
    \begin{enumerate}
        \item The case $p=n-1$ corresponds to \textbf{divisorial hyperbolicity} \cite[Definition 2.7]{marouani2023balanced}. 
        \item For $p=1$, we show that $1$-cyclic hyperbolicity is equivalent to Kobayashi hyperbolicity. This was already stated in our previous work \cite{khelifati2026deformations}, but the proof of the converse implication given therein contains a gap, which we remedy here. The latter hyperbolicity notion clearly implies the former. Conversely, suppose that $X$ is not Kobayashi hyperbolic. By Brody's Renormalisation Lemma~\cite[Lemma 2.1]{brody1978compact}, there exists a nonconstant holomorphic map $f:\C\longrightarrow X$ whose differential is bounded with respect to the Euclidean metric on $\C$ and a Hermitian metric $\omega$ on $X$. Since $X$ is compact, the choice of $\omega$ is immaterial. In particular, setting $A(r):=V_{\omega,f}(r)=\int_{\B_r}f^*\omega$, there exists a constant $C>0$ such that $A(r)\leq Cr^2$, $r>0$. We shall show that, after a suitable holomorphic reparametrisation of $\C$, we can arrange that both subexponential growth conditions of Definition~\ref{1} are satisfied. We first observe that, for any nonconstant holomorphic map $h:\C\longrightarrow X$, writing $h^*\omega=\frac{i}{2}\mu_h(z)\,dz\wedge d\bar z$, the function $\mu_h$ is smooth and nonnegative, and its zero set is discrete. On the complement of this zero set, $h^*\omega$ induces the Hermitian metric $\mu_h|dz|^2$. Writing $z=re^{i\theta}$, we have $\beta(z)=|z|^2=r^2$, $d\beta=2r\,dr$, and hence $\displaystyle|d\beta|_{h^*\omega}=\frac{2r}{\sqrt{\mu_h}}$. Moreover, the length measure induced on $\Sp_r$ by $h^*\omega$ is $\displaystyle d\sigma_{\omega,h,r}=*_{h^*\omega}\left(\frac{d\beta}{|d\beta|_{h^*\omega}}\right)=r\sqrt{\mu_h}\,d\theta$. Consequently, the product of these two quantities extends across the discrete critical set, and we obtain:
        \begin{equation}
        I_{\omega,h}(r)=\int_{\Sp_r}|d\beta|_{h^*\omega}\,d\sigma_{\omega,h,r}=4\pi r^2. \label{2}
        \end{equation}
        In particular, condition~(\textit{i}) of Definition~\ref{1} is equivalent, for a nonconstant entire curve $h$, to the existence of constants $c,r_0>0$ such that $V_{\omega,h}(\B_r)\geq cr$, $r\geq r_0$. Since $f$ is nonconstant, $A(r)$ is positive for all sufficiently large $r$. We set: $\displaystyle\alpha:=\liminf_{r\longrightarrow+\infty}\frac{\log A(r)}{\log r}$. The boundedness of $df$ gives $A(r)\leq Cr^2$, whereas the positivity and monotonicity of $A$ imply that $\alpha\geq0$. Thus $\alpha\in[0,2]$. We distinguish two cases: \smallskip
        
        \noindent\textbf{Case 1:} $\alpha>0$. Choose an integer $k\geq2/\alpha$ and consider the holomorphic map $g:\C\longrightarrow X$, $g(z):=f(z^k)$. By the change-of-variables formula, taking into account the multiplicity of the map $z\mapsto z^k$, we have: $V_{\omega,g}(\B_r)=kA(r^k)$. By the definition of $\alpha$, there exists $r_1>1$ such that: $A(r)\geq r^{\alpha/2}$, $r\geq r_1$. It follows that, for all sufficiently large $r$: $V_{\omega,g}(\B_r)=kA(r^k)\geq kr^{k\alpha/2}\geq kr$. In view of~\eqref{2}, this proves condition~(\textit{i}) for $g$. On the other hand, the upper bound on $A$ yields: $V_{\omega,g}(\B_r)=kA(r^k)\leq kCr^{2k}$, which implies condition~(\textit{ii}) of Definition~\ref{1}. \smallskip
        
        \noindent\textbf{Case 2:} $\alpha=0$. Consider instead the holomorphic map $g:\C\longrightarrow X$, $g(z):=f(e^z)$. We first establish a lower bound for its area. Let $d\mu:=f^*\omega$ be the positive measure on $\C$ associated with $f^*\omega$. Since $f$ is nonconstant, we can choose a closed Euclidean disc $D\Subset\C^*$ such that $a:=\mu(D)>0$. Set $R:=\max_{w\in D}\big|\log|w|\big|$. For $w=|w|e^{i\theta}\in D$, its inverse images under the exponential map are $z_m=\log|w|+i(\theta+2\pi m)$, $m\in\Z$, where $\theta$ is any fixed argument of $w$. Thus, every integer $m$ satisfying $|\theta+2\pi m|<\sqrt{r^2-R^2}$ gives an inverse image of $w$ in $\B_r$. Since these imaginary parts form an arithmetic progression with common difference $2\pi$, there exist $r_0>0$ and a constant $c_0>0$ such that, uniformly for $w\in D$: $\#\{z\in\B_r:e^z=w\}\geq c_0r$, $r\geq r_0$. For instance, we may take $c_0=1/(2\pi)$ after increasing $r_0$ if necessary. Applying the area formula to the holomorphic map $z\mapsto e^z$, we obtain:
        \[ 
        V_{\omega,g}(\B_r)=\int_{\C^*}\#\{z\in\B_r:e^z=w\}\,d\mu(w)\geq\int_D\#\{z\in\B_r:e^z=w\}\,d\mu(w)\geq c_0a\,r
        \]
        for every $r\geq r_0$. Again, in view of~\eqref{2}, this proves condition~(\textit{i}) for $g$. It remains to verify condition~(\textit{ii}). For any $w\in\C^*$, the number of its inverse images under the exponential map lying in $\B_r$ is at most $1+r/\pi$. Moreover, if $e^z=w$ for some $z\in\B_r$, then $|w|<e^r$. Applying the area formula once again, we get: $\displaystyle V_{\omega,g}(\B_r)\leq\left(1+\frac r\pi\right)A(e^r)$. Since $V_{\omega,g}(\B_r)$ is nondecreasing, it follows that:
        \begin{equation}
        F_g(t)=\int_0^tV_{\omega,g}(\B_r)\,dr\leq t\left(1+\frac t\pi\right)A(e^t). \label{17}
        \end{equation}
        Since $\alpha=0$, there exists a sequence $r_j\longrightarrow+\infty$ such that $\displaystyle\frac{\log A(r_j)}{\log r_j}\longrightarrow0$. Setting $t_j:=\log r_j$, we deduce from~\eqref{17} that:
        \[
        \log F_g(t_j)\leq\log t_j+\log\left(1+\frac{t_j}{\pi}\right)+\log A(e^{t_j})=\log t_j+\log\left(1+\frac{t_j}{\pi}\right)+\log A(r_j)=o(t_j).
        \]
        On the other hand, the linear lower bound for $V_{\omega,g}(\B_r)$ established above implies that $F_g(t)\geq c_1t^2$ for some $c_1>0$ and all sufficiently large $t$. Hence $\displaystyle\lim_{j\longrightarrow+\infty}\frac{\log F_g(t_j)}{t_j}=0$, and hence condition~(\textit{ii}) of Definition~\ref{1} holds. \smallskip
        
        In both cases, we have constructed a nonconstant holomorphic map $g:\C\longrightarrow X$ satisfying conditions~(\textit{i}) and~(\textit{ii}) of Definition~\ref{1}. Thus, $X$ is not $1$-cyclically hyperbolic. We conclude that $1$-cyclic hyperbolicity is equivalent to Kobayashi hyperbolicity.
    \end{enumerate} \label{4}
\end{rmk}
\hspace{2pt} We shall now illustrate the notion of $p$-cyclic hyperbolicity through a series of examples and non-examples. First, we establish an identity that will be useful in the sequel:
\begin{lem}
Let $f:\C^p\longrightarrow X$ be a holomorphic map which is non-degenerate at some point, and let $h$ be the Hermitian matrix of $f^*\omega$ in the standard coordinates on $\C^p$. Then, we have$:$ $\displaystyle I_{\omega,f}(r)=2r\int_{\Sp_r}\operatorname{cof}(h)(\nu,\nu)\,dS_{\mathrm{eucl}}$, $\nu=z/r$, where $dS_{\mathrm{eucl}}$ is the Euclidean hypersurface measure and $\operatorname{cof}(h)$ denotes the cofactor matrix, with the Hermitian pairing understood.
\end{lem}
\begin{proof}
Since $f$ is non-degenerate at some point, its critical locus $\Sigma_f$ is a proper analytic subset of $\C^p$. In particular, $\Sigma_f\cap\Sp_r$ has zero Euclidean hypersurface measure, $\forall r>0$. On $\Sp_r\setminus\Sigma_f$, the map $f$ is an immersion. Thus, the usual change-of-metric formula for the induced hypersurface measure gives: $\displaystyle |d\beta|_{f^*\omega}\,d\sigma_{\omega,f,r}=2r\det(h)h^{-1}(\nu,\nu)\,dS_{\mathrm{eucl}}=2r\operatorname{cof}(h)(\nu,\nu)\,dS_{\mathrm{eucl}}$. Integrating over $\Sp_r\setminus\Sigma_f$, we obtain: $\displaystyle I_{\omega,f}(r)=2r\int_{\Sp_r\setminus\Sigma_f}\operatorname{cof}(h)(\nu,\nu)\,dS_{\mathrm{eucl}}$. Finally, since $\operatorname{cof}(h)$ is polynomial in the entries of $h$, the integrand extends continuously across $\Sigma_f$. Since $\Sigma_f\cap\Sp_r$ has zero Euclidean hypersurface measure, we get the desired identity.
\end{proof}
\begin{enumerate}[label=\textbf{(\Roman*)}]
    \item Let $X$ be a compact Riemann surface, i.e. $\dim_\C X=1$. In this setting, only the case $p=1$ is relevant, corresponding to Kobayashi hyperbolicity by Remark~\ref{4}. By the uniformization theorem~\cite{koebe1907uniformisierung,poincare1908uniformisation}, its universal covering Riemann surface $\widetilde{X}$ is biholomorphic to one of the following: $\CP^1$, $\C$, or $\D$. Moreover, by~\cite[Chapter~IV, Theorem~4.7]{kobayashi1970hyperbolic}, $X$ is Kobayashi hyperbolic if and only if $\widetilde{X}$ is. Consequently, 
    \[
    X\text{ is Kobayashi hyperbolic}\Longleftrightarrow \widetilde{X}\simeq\D\Longleftrightarrow g(X)\geq 2.
    \]
    \item For compact complex surfaces, the case $p=1$ corresponds to both Kobayashi hyperbolicity and divisorial hyperbolicity. In particular, by \cite[Theorem~3.20]{khelifati2026calabi}, every $1$-cyclically hyperbolic compact complex surface is Kähler, provided that the announced proof of the Global Spherical Shell conjecture in \cite{OpenAI2026GSS} is valid. We therefore focus on the case $p=2$, which allows for the possibility of non-Kähler $2$-cyclically hyperbolic surfaces. We use the Enriques--Kodaira classification of compact complex surfaces; we refer to \cite{barth2004compact} for a comprehensive account. Recall that, up to blowing up points, every non-Kähler compact complex surface belongs to one of the following three families: non-Kähler elliptic surfaces, Kodaira surfaces, and surfaces of class~VII.
    \begin{enumerate}
    \item \textbf{Non-K\"ahler elliptic surfaces.} A compact complex surface $X$ is called an \textit{elliptic surface} if there exists a surjective holomorphic map $\pi:X\longrightarrow B$ with connected fibers onto a compact Riemann surface $B$, whose general fiber is a smooth elliptic curve. An elliptic fibration is said to be \textit{relatively minimal} if none of its fibers contains a $(-1)$-curve. Recall that a relatively minimal non-K\"ahler elliptic surface is an isotrivial elliptic fibration whose only non-smooth fibers are multiples of smooth elliptic curves (see \cite[Lemma~7.2]{wall1986geometric} and \cite[Chapter~V, Section~12]{barth2004compact}). In particular, such a surface has odd first Betti number and satisfies $\chi(\mathcal{O}_X)=0$. Moreover, in the non-K\"ahler case, relative minimality implies minimality, since the elliptic fibration admits no multisections. Let $\displaystyle\Delta:=\sum_{i=1}^k\left(1-\frac{1}{m_i}\right)b_i$ be the orbifold divisor on $B$ associated with the multiple fibers of $\pi$, where $m_i\geq2$ denotes the multiplicity of the fiber over $b_i$. The orbifold Euler characteristic of $(B,\Delta)$ is given by: $\displaystyle\chi_{\mathrm{orb}}(B,\Delta)=2-2g(B)-\sum_{i=1}^k\left(1-\frac{1}{m_i}\right)=-\deg(K_B+\Delta)$. By Kodaira's canonical bundle formula and its application to relatively minimal non-K\"ahler elliptic surfaces (see \cite[Lemmas~7.1 and~7.2]{wall1986geometric}), we have:
    \[
    \begin{cases}
    \kappa(X)=1 &\Longleftrightarrow \chi_{\mathrm{orb}}(B,\Delta)<0,\\
    \kappa(X)=0 &\Longleftrightarrow \chi_{\mathrm{orb}}(B,\Delta)=0,\\
    \kappa(X)=-\infty &\Longleftrightarrow \chi_{\mathrm{orb}}(B,\Delta)>0.
    \end{cases}
    \]
    Thus, although the underlying Riemann surface $B$ need not be hyperbolic when $\kappa(X)=1$, the associated orbifold $(B,\Delta)$ is necessarily hyperbolic. The following proposition applies more generally to arbitrary compact elliptic surfaces, without any non-K\"ahler or relative minimality assumption.
    \begin{prop}
    Let $X$ be a compact complex surface admitting an elliptic fibration $\pi:X\longrightarrow B$, and let $\Delta$ be the orbifold divisor on $B$ associated with the multiple fibers of $\pi$. If $\chi_{\mathrm{orb}}(B,\Delta)<0$, then $X$ is $2$-cyclically hyperbolic. More precisely, every holomorphic map $f:\C^2\longrightarrow X$ has rank at most one everywhere.
    \end{prop}
    \begin{proof}
    Let $f:\C^2\longrightarrow X$ be a holomorphic map. Since $\chi_{\mathrm{orb}}(B,\Delta)<0$, the orbifold $(B,\Delta)$ is hyperbolic. By the uniformization theorem for compact orbifold curves (see \cite{bundgaard1951normal,fox1952fenchel}), there exists an orbifold universal covering $\rho:\D\longrightarrow(B,\Delta)$, whose underlying holomorphic map is ramified precisely over the points $b_i$, with ramification index $m_i$ at every point lying above $b_i$. We claim that $\pi\circ f$ is constant. To this end, let $\ell:\C\longrightarrow\C^2$ be an arbitrary complex affine embedding and put $h:=\pi\circ f\circ\ell:\C\longrightarrow B$. Suppose that $h$ is non-constant. For every $i\in\{1,\ldots,k\}$, the fiber over $b_i$ can be written as $\pi^*(b_i)=m_iD_i$, where $D_i$ is an effective divisor on $X$. Consequently, if $t$ is a local coordinate on $B$ centred at $b_i$, then, locally near any point of $\pi^{-1}(b_i)$, we may write $t\circ\pi=u^{m_i}$ for some holomorphic function $u$. Indeed, if $a$ is a local defining function of $D_i$, then $t\circ\pi=\varepsilon a^{m_i}$ for some nowhere-vanishing holomorphic function $\varepsilon$, which admits a holomorphic $m_i$-th root after shrinking the neighbourhood. It follows that, locally near every point of $h^{-1}(b_i)$, we have $t\circ h=(u\circ f\circ\ell)^{m_i}$. In particular, the vanishing order of $t\circ h$ at every such point is divisible by $m_i$. Put $S:=h^{-1}(\{b_1,\ldots,b_k\})$, which is a discrete subset of $\C$. The restriction of $\rho$ over $B\setminus\{b_1,\ldots,b_k\}$ is an ordinary unramified covering. The fundamental group of $\C\setminus S$ is generated by loops around the points of $S$. By the preceding divisibility property, the image under $h$ of every such loop has trivial monodromy with respect to $\rho$. Hence, by the covering-space lifting criterion, $h_{|\C\setminus S}$ admits a holomorphic lift $\widetilde h:\C\setminus S\longrightarrow\D$. Since $\widetilde h$ is bounded, the removable singularity theorem implies that it extends holomorphically across $S$. By Liouville's theorem, this extension is constant, and hence so is $h$, contradicting our assumption. Thus, the restriction of $\pi\circ f$ to every complex affine line in $\C^2$ is constant. Consequently, $\pi\circ f$ is constant on $\C^2$. The image of $f$ is therefore contained in a fiber of $\pi$, which has complex dimension one. It follows that $\operatorname{rank}_{\C}(df)\leq1$ everywhere on $\C^2$. In particular, $X$ is $2$-cyclically hyperbolic.
    \end{proof}
    As an immediate consequence, we obtain:
    \begin{cor}
    Every compact non-K\"ahler surface of Kodaira dimension one is $2$-cyclically hyperbolic.
    \end{cor}
    \begin{proof}
    Let $X$ be a compact non-K\"ahler surface of Kodaira dimension one, and let $\mu:X\longrightarrow X_{\min}$ be a minimal model of $X$. By the Enriques--Kodaira classification, $X_{\min}$ admits a relatively minimal elliptic fibration whose associated orbifold base has negative Euler characteristic. By the preceding proposition, every holomorphic map from $\C^2$ to $X_{\min}$ has rank at most one everywhere. If there existed a holomorphic map $f:\C^2\longrightarrow X$ which is non-degenerate at some point, its image would contain a non-empty open subset of $X$. Since $\mu$ is a biholomorphism outside a proper analytic subset of $X$, the composition $\mu\circ f:\C^2\longrightarrow X_{\min}$ would also be non-degenerate at some point, yielding a contradiction.
    \end{proof}
    We now examine the remaining cases in the classification of relatively minimal non-K\"ahler elliptic surfaces.
    \begin{itemize}
    \item If $\chi_{\mathrm{orb}}(B,\Delta)=0$, then $(B,\Delta)$ is a Euclidean orbifold and $\kappa(X)=0$. There are two possibilities. If $g(B)=1$, the elliptic fibration has no multiple fibers, so $X$ is a primary Kodaira surface. If $g(B)=0$, the possible multiplicity data are $(2,2,2,2)$, $(2,3,6)$, $(2,4,4)$ and $(3,3,3)$. In each case, there exists a finite orbifold covering $\rho:E\longrightarrow(B,\Delta)$, where $E$ is an elliptic curve. Let $X'$ be the normalization of the fiber product $X\times_B E$. The induced map $X'\longrightarrow X$ is a finite unramified covering, and the induced elliptic fibration $X'\longrightarrow E$ has no multiple fibers (see \cite[Proposition~III.9.1]{barth2004compact}). Indeed, locally near a multiple fiber of multiplicity $m$, the elliptic fibration is given by $t=u^m$, while the orbifold covering is locally given by $t=v^m$. Thus, the fiber product is locally defined by $u^m=v^m$, and its normalization separates the $m$ branches $u=\xi v$, where $\xi^m=1$. On each branch, the projection onto $X$ is a local biholomorphism and the induced elliptic fibration has a reduced smooth fiber. Moreover, $X'$ is non-K\"ahler, since otherwise a K\"ahler metric on $X'$ would induce a K\"ahler metric on $X$ by taking its trace under the finite unramified covering. Consequently, $X'$ is a primary Kodaira surface, and $X$ is a secondary Kodaira surface. Both classes are treated separately in the discussion of Kodaira surfaces.

    \item If $\chi_{\mathrm{orb}}(B,\Delta)>0$, then necessarily $g(B)=0$ and $\kappa(X)=-\infty$. By the Enriques--Kodaira classification, $X$ is an elliptic Hopf surface. Notice that an orbifold over $\CP^1$ with positive orbifold Euler characteristic need not admit a spherical orbifold universal covering: this fails, for instance, for an orbifold with exactly two cone points of distinct orders. Nevertheless, the identification of $X$ with an elliptic Hopf surface follows directly from its Kodaira dimension and does not require the orbifold to be uniformizable. These surfaces are treated separately in the discussion of Hopf surfaces.
    \end{itemize}
    \hspace{2pt} The discussion can therefore be summarized as follows:
    \begin{table}[ht]
    \centering
    \[
    \begin{array}{c|c|c}
    \text{base }B & \text{orbifold Euler characteristic} & \text{resulting class}\\ \hline
    g(B)\geq2 & \chi_{\mathrm{orb}}<0 & \text{properly elliptic surfaces}\\
    g(B)=1,\ \Delta\neq0 & \chi_{\mathrm{orb}}<0 & \text{properly elliptic surfaces}\\
    g(B)=1,\ \Delta=0 & \chi_{\mathrm{orb}}=0 & \text{primary Kodaira surfaces}\\
    g(B)=0,\ \chi_{\mathrm{orb}}<0 & \chi_{\mathrm{orb}}<0 & \text{properly elliptic surfaces}\\
    g(B)=0,\ \chi_{\mathrm{orb}}=0 & \chi_{\mathrm{orb}}=0 & \text{secondary Kodaira surfaces}\\
    g(B)=0,\ \chi_{\mathrm{orb}}>0 & \chi_{\mathrm{orb}}>0 & \text{elliptic Hopf surfaces}
    \end{array}
    \]
    \caption{Classification of relatively minimal non-K\"ahler elliptic surfaces according to their orbifold bases.}
    \label{tab:surface-classification}
    \end{table}
    
    Thus, the preceding proposition settles the $2$-cyclic hyperbolicity of all relatively minimal non-K\"ahler elliptic surfaces with hyperbolic orbifold base. The remaining cases, corresponding to primary and secondary Kodaira surfaces and elliptic Hopf surfaces, will be examined separately below.
    \item \textbf{Kodaira surfaces.} A \textit{Kodaira surface} is a minimal non-K\"ahler compact complex surface of Kodaira dimension zero. There are two types: a \textit{primary Kodaira surface}, which has trivial canonical bundle and $b_1=3$ and is a holomorphic principal elliptic bundle over an elliptic curve, and a \textit{secondary Kodaira surface}, which is a finite unramified quotient of a primary Kodaira surface and has $b_1=1$. As a smooth manifold, a primary Kodaira surface is a nontrivial principal circle bundle over the three-dimensional torus $\T^3$, with nonzero Euler class. In particular, its universal cover is diffeomorphic to $\R^4$, and its fundamental group is a non-abelian nilpotent group. Both primary and secondary Kodaira surfaces are \textbf{Oka manifolds} \cite[Theorem~5.6.5 and Proposition~5.6.3]{forstneric2017oka}; see also \cite[Section~8.2]{alarcon2025oka1}. Since every Oka manifold is strongly dominable \cite[Section~2]{forstneric2014holomorphic}, both admit non-degenerate holomorphic maps from $\C^2$. However, the Oka property does not directly provide the estimates required by the two subexponential growth conditions. Let $X$ be a primary Kodaira surface. Its universal cover is biholomorphic to $\C^2$, and $X$ can be represented as a quotient of $\C^2$, with coordinates $(z,w)$, by a discrete group of affine transformations of the form: $\displaystyle\gamma(z,w)=(z+a,w+\bar a z+b)$, $a,b\in\C$ (see \cite[Section~2]{brinzanescu2010generalized}). In particular, the $(1,0)$-forms $dz$ and $dw-\bar z\,dz$ are invariant under the deck transformations. Indeed, we have $\gamma^*dz=dz$ and:
    \[
    \gamma^*(dw-\bar z\,dz)=dw+\bar a\,dz-(\bar z+\bar a)\,dz=dw-\bar z\,dz.
    \]
    Consequently, the Hermitian form: $\displaystyle\widetilde\omega=\frac{i}{2}\left(dz\wedge d\bar z+(dw-\bar z\,dz)\wedge(d\bar w-z\,d\bar z)\right)$ descends to a Hermitian metric $\omega$ on $X$. Let $\pi:\C^2\longrightarrow X$ denote the universal covering map, so that $\pi^*\omega=\widetilde\omega$. We first observe that the universal covering map $\pi$ itself does not satisfy condition~(\textit{i}) of subexponential growth. Indeed, a direct computation using the cofactor formula established above gives:
    \[
    V_{\omega,\pi}(r)=\frac{\pi^2}{2}r^4,\qquad I_{\omega,\pi}(r)=4\pi^2r^4+\frac{2\pi^2}{3}r^6.
    \]
    Although $\pi$ satisfies condition~(\textit{ii}), it fails to satisfy condition~(\textit{i}). Nevertheless, a suitable polynomial reparametrization of $\pi$ provides the required holomorphic map of subexponential growth. Consider the polynomial map $F:\C^2\longrightarrow\C^2$ defined by $F(z,u)=(z,u+u^2)$, and put $f:=\pi\circ F$. Since:
    \[
    dF=\begin{pmatrix}
    1&0\\
    0&1+2u
    \end{pmatrix},
    \]
    the map $f$ is non-degenerate outside the analytic subset $\{u=-1/2\}$, and in particular at the origin. Moreover, since $F^*(dw-\bar z\,dz)=(1+2u)\,du-\bar z\,dz$, we have:
    \[
    f^*\omega=\frac{i}{2}\left(dz\wedge d\bar z+\bigl((1+2u)\,du-\bar z\,dz\bigr)\wedge\bigl((1+2\bar u)\,d\bar u-z\,d\bar z\bigr)\right).
    \]
    Thus, the Hermitian matrix of $f^*\omega$ is given by:
    \[
    h_f=
    \begin{pmatrix}
    1+|z|^2&-z(1+2u)\\
    -\bar z(1+2\bar u)&|1+2u|^2
    \end{pmatrix},\qquad\det h_f=|1+2u|^2.
    \]
    Consequently: $\displaystyle V_{\omega,f}(r)=\int_{\B_r}|1+2u|^2\,dV_{\mathrm{eucl}}=\int_{\B_r}(1+4|u|^2)\,dV_{\mathrm{eucl}}=\frac{\pi^2}{2}r^4+\frac{2\pi^2}{3}r^6$. In particular, $f$ has polynomial volume growth and hence satisfies condition~(\textit{ii}). It remains to verify condition~(\textit{i}). Since $h_f$ is a positive semidefinite Hermitian matrix of size two, its cofactor matrix is also positive semidefinite and satisfies $\operatorname{tr}(\operatorname{cof}(h_f))=\operatorname{tr}(h_f)$. Denoting by $\displaystyle\nu=\frac{1}{r}(z,u)$ the outward Euclidean unit normal to $\Sp_r$, we obtain: $\displaystyle\operatorname{cof}(h_f)(\nu,\nu)\leq\operatorname{tr}(h_f)=1+|z|^2+|1+2u|^2$. Since $|z|\leq r$ and $|u|\leq r$ on $\Sp_r$, it follows that $\operatorname{cof}(h_f)(\nu,\nu)\leq1+r^2+(1+2r)^2\leq Cr^2$ for some constant $C>0$ and every $r\geq1$. Applying the cofactor formula, we obtain: $\displaystyle I_{\omega,f}(r)=2r\int_{\Sp_r}\operatorname{cof}(h_f)(\nu,\nu)\,dS_{\mathrm{eucl}}\leq2Cr^3\operatorname{A}_{\mathrm{eucl}}(\Sp_r)=4\pi^2Cr^6$. On the other hand, the preceding volume computation yields $\displaystyle V_{\omega,f}(r)\geq\frac{2\pi^2}{3}r^6$. Thus, condition~(\textit{i}) is also satisfied. Consequently, every primary Kodaira surface is not $2$-cyclically hyperbolic. The case of secondary Kodaira surfaces will be treated below.
    \item \textbf{Surfaces of class VII.} A compact complex surface $X$ belongs to \textit{class~\rm VII} if $b_1(X)=1$, and $\kappa(X)=-\infty$. If $X$ is minimal, it is usually denoted by a \textit{class~\rm VII$_0$} surface. Its second Betti number satisfies $b_2(X)\geq0$. When $b_2(X)=0$, the surface is either a \textit{Hopf surface} or an \textit{Inoue surface}. When $b_2(X)>0$, the \textbf{Global Spherical Shell conjecture} asserts that $X$ contains a global spherical shell. In this case, $X$ is a Kato surface. We use the announced proof of this conjecture in \cite{OpenAI2026GSS}; accordingly, the discussion of the positive-$b_2$ case is conditional on the validity of that proof.
    \begin{enumerate}[label=\textbf{(\textit{\roman*})}]
    \item \textbf{Hopf surfaces.} A \textit{\textbf{primary} Hopf surface} is a compact complex surface of the form $X=(\C^2\setminus\{0\})/\langle F\rangle$, where $F:\C^2\longrightarrow\C^2$ is a holomorphic contraction fixing the origin. More precisely, after a biholomorphic change of coordinates, $F$ can be written as $F(z,w)=(az+\lambda w^m,bw)$, where $0<|a|\leq|b|<1$, $m\geq1$ is an integer and $\lambda(a-b^m)=0$. The infinite cyclic group generated by $F$ acts freely and properly discontinuously on $\C^2\setminus\{0\}$, and the quotient is compact. Every primary Hopf surface is diffeomorphic to $\Sp^1\times\Sp^3$. A primary Hopf surface is called \textbf{diagonal} if $\lambda=0$. We first consider the diagonal case, so that $F(z_1,z_2)=(az_1,bz_2)$, with $0<|a|\leq|b|<1$. Recall that Amemiya proved that every diagonal primary Hopf surface admits a differentiably non-degenerate holomorphic map from $\C^2$ of order at most one in the sense of Nevanlinna theory; see \cite[Main Theorem~1.1]{amemiya2015orders}. His construction is formulated using expanding generators, i.e.\ the inverses of the contractions used here. In the first step of his proof, under the assumption $1<|b|^{-1}\leq|a|^{-1}\leq|b|^{-3/2}$ in our notation, he considers the map induced by $\widetilde{g}:\C^2\longrightarrow\C^2\setminus\{0\}$, $\widetilde{g}(z,w)=(z,1+zw)$, and subsequently treats the general case by a branched covering argument; see \cite[Sections~3.1 and~3.2]{amemiya2015orders}. However, the estimate on the Nevanlinna order does not directly imply the two conditions defining subexponential growth that we consider here. We therefore give a different construction allowing us to verify both conditions explicitly. Let $\widetilde{f}:\C^2\longrightarrow\C^2\setminus\{0\}$ be the holomorphic map defined by $\widetilde{f}(z,w)=(e^z,e^w)$. Since $\det d\widetilde{f}(z,w)=e^{z+w}\neq0$, the map $\widetilde{f}$ is everywhere non-degenerate. Composing it with the quotient projection, we obtain an everywhere non-degenerate holomorphic map $f:\C^2\longrightarrow X$. We first construct a Hermitian metric on $X$ adapted to this map. Put $\displaystyle s:=\frac{\log|a|}{\log|b|}\geq1$, and choose a smooth function $q:\R\longrightarrow(0,+\infty)$ satisfying:
    \[
    q(t)=2e^{2t}\quad(t\ll0),\qquad q(t)=\frac{2}{s}e^{-2t/s}\quad(t\gg0),\qquad \int_{\R}q(t)\,dt=1.
    \]
    Such a function can be constructed by choosing the prescribed exponential tails sufficiently far from the origin, joining them by a smooth positive interpolation of sufficiently small integral, and then adding a suitable non-negative smooth function with compact support to ensure that the total integral equals $1$. Define $\displaystyle A(t):=\int_{-\infty}^tq(u)\,du$ and $B(t):=1-A(t)$. The functions $A$ and $B$ are smooth and strictly positive, and satisfy: $\displaystyle A(t)=e^{2t}$, $t\ll0$ and $\displaystyle B(t)=e^{-2t/s}$, $t\gg0$. In particular, $\displaystyle\int_{\R}A(t)B(t)\,dt<+\infty$. On $(\C^*)^2$, with coordinates $(x,y)$, consider the Hermitian form: $\displaystyle\widetilde{\omega}=\frac{i}{2\pi}\left(\frac{A(t)}{|x|^2}\,dx\wedge d\bar x+\frac{B(t)}{|y|^2}\,dy\wedge d\bar y\right)$, $\displaystyle t=\log|x|-s\log|y|$. We claim that $\widetilde{\omega}$ extends smoothly and positively across both coordinate axes in $\C^2\setminus\{0\}$. Indeed, in a sufficiently small neighbourhood of any point of the axis $x=0$, we have $t\ll0$, and hence $A(t)=e^{2t}=|x|^2|y|^{-2s}$. Consequently: $\dfrac{A(t)}{|x|^2}=|y|^{-2s}$, $\dfrac{B(t)}{|y|^2}=|y|^{-2}-|x|^2|y|^{-2s-2}$. Both coefficients extend smoothly across $x=0$, where they are strictly positive. Similarly, in a sufficiently small neighbourhood of any point of the axis $y=0$, we have $t\gg0$, so $B(t)=e^{-2t/s}=|y|^2|x|^{-2/s}$. Hence: $\dfrac{B(t)}{|y|^2}=|x|^{-2/s}$, $\dfrac{A(t)}{|x|^2}=|x|^{-2}-|y|^2|x|^{-2-2/s}$. Thus, $\widetilde{\omega}$ also extends smoothly and positively across $y=0$. Moreover, since $\log|a|-s\log|b|=0$, the function $t$ is invariant under the diagonal action $(x,y)\longmapsto(ax,by)$. The form $\widetilde{\omega}$ is therefore invariant under this action and descends to a smooth Hermitian metric $\omega$ on $X$. Pulling it back by $f$, we obtain: $\displaystyle f^*\omega=\frac{i}{2\pi}\left(A(t)\,dz\wedge d\bar z+B(t)\,dw\wedge d\bar w\right)$, $\displaystyle t=\Re z-s\Re w$.
    \begin{prop}
    For the preceding map $f$ and Hermitian metric $\omega$, there exist constants $c,C>0$ such that: $\displaystyle V_{\omega,f}(r)\sim cr^3$, $\displaystyle I_{\omega,f}(r)\leq Cr^4$ for all sufficiently large $r$. In particular, $f$ has subexponential growth, so every diagonal primary Hopf surface is not $2$-cyclically hyperbolic.
    \end{prop}
    \begin{proof} 
    The volume form of $f^*\omega$ is given by $\displaystyle\frac{(f^*\omega)^2}{2}=\frac{1}{\pi^2}A(t)B(t)\,dV_{\mathrm{eucl}}$. Since $t=\Re z-s\Re w$ is a nonzero real linear functional on $\R^4$, its Euclidean gradient has constant norm $L:=|\nabla t|=\sqrt{1+s^2}$. For every $u\in[-Lr,Lr]$, the intersection of $\B_r$ with the affine hyperplane $\{t=u\}$ is a three-dimensional Euclidean ball of radius $\displaystyle\sqrt{r^2-\frac{u^2}{L^2}}$. Consequently: $\displaystyle V_{\omega,f}(r)=\frac{4}{3\pi L}\int_{-Lr}^{Lr}A(u)B(u)\left(r^2-\frac{u^2}{L^2}\right)^{3/2}\,du$, by the coarea formula. Since $AB\in L^1(\R)$ and $\displaystyle0\leq\left(1-\frac{u^2}{L^2r^2}\right)^{3/2}\leq1$ for every $|u|\leq Lr$, the dominated convergence theorem yields:
    \[
    \lim_{r\longrightarrow+\infty}\frac{V_{\omega,f}(r)}{r^3}=\frac{4}{3\pi L}\int_{\R}A(u)B(u)\,du>0.
    \]
    Thus, $V_{\omega,f}(r)\sim cr^3$, where $\displaystyle c:=\frac{4}{3\pi L}\int_{\R}A(u)B(u)\,du$. In particular, $f$ has polynomial volume growth and hence satisfies condition~(\textit{ii}). It remains to verify condition~(\textit{i}). The Hermitian matrix of $f^*\omega$, relative to the standard Euclidean metric, and its cofactor matrix are respectively given by:
    \[
    h=\frac{1}{\pi}
    \begin{pmatrix}
    A(t)&0\\
    0&B(t)
    \end{pmatrix},
    \qquad\operatorname{cof}(h)=\frac{1}{\pi}
    \begin{pmatrix}
    B(t)&0\\
    0&A(t)
    \end{pmatrix}.
    \]
    Since $A+B=1$ and both functions are positive, we have $0<A,B<1$. Consequently, denoting by $\displaystyle\nu=\frac{1}{r}(z,w)$ the outward Euclidean unit normal to $\Sp_r$, we obtain: $\displaystyle\operatorname{cof}(h)(\nu,\nu)=\frac{B(t)|z|^2+A(t)|w|^2}{\pi r^2}\leq\frac{1}{\pi}$. Hence, by the cofactor formula: $\displaystyle I_{\omega,f}(r)=2r\int_{\Sp_r}\operatorname{cof}(h)(\nu,\nu)\,dS_{\mathrm{eucl}}\leq\frac{2r}{\pi}\operatorname{A}_{\mathrm{eucl}}(\Sp_r)=4\pi r^4$. On the other hand, since $V_{\omega,f}(r)\sim cr^3$, there exists $r_0>0$ such that $\displaystyle V_{\omega,f}(r)\geq\frac{c}{2}r^3$ for every $r\geq r_0$. Thus, condition~(\textit{i}) is also satisfied. Since $f$ is everywhere non-degenerate, we conclude that $X$ is not $2$-cyclically hyperbolic.
    \end{proof}
    We now consider non-diagonal primary Hopf surfaces. Such a surface is a quotient $X=(\C^2\setminus\{0\})/\langle F\rangle$, where, after a linear change of coordinates, the contraction is of the form $F(z,w)=(b^m(z+w^m),bw)$, with $0<|b|<1$ and $m\geq1$. Indeed, starting from the usual normal form $F(z,w)=(b^mz+\lambda w^m,bw)$, with $\lambda\neq0$, one obtains the above expression by introducing the new coordinate $\displaystyle\frac{b^m}{\lambda}z$. Set $L:=-\log|b|>0$, then $F^k(z,w)=(b^{mk}(z+kw^m),b^kw)$ for every $k\in\Z$. Consider the holomorphic map $\widetilde{g}:\C^2\longrightarrow\C^2\setminus\{0\}$ defined by $\widetilde{g}(\zeta,\eta)=(e^{i\zeta+m\eta},e^\eta)$. Since $\det_{\C}d\widetilde{g}=ie^{i\zeta+(m+1)\eta}\neq0$, the map $\widetilde{g}$ is everywhere non-degenerate. Let $g:=\pi\circ\widetilde{g}:\C^2\longrightarrow X$ be the induced holomorphic map, where $\pi$ denotes the quotient map. Writing $q=e^{i\zeta}$, we have:
    \[
    F^k\circ\widetilde{g}(\zeta,\eta)=\bigl(b^{mk}e^{m\eta}(q+k),b^ke^\eta\bigr).
    \]
    For $t=\Re\eta$, put $P_k:=e^{m(t-kL)}$ and $N_k:=P_k(1+|q+k|)$. We choose $k=k(\zeta,\eta)$ to be the smallest integer such that $N_k\leq1$. Such an integer exists because $N_k\longrightarrow+\infty$ as $k\longrightarrow-\infty$ and $N_k\longrightarrow0$ as $k\longrightarrow+\infty$. By the minimality of $k$, we have $N_{k-1}>1$. Since: $\displaystyle\frac{N_k}{N_{k-1}}=|b|^m\frac{1+|q+k|}{1+|q+k-1|}\geq\frac{|b|^m}{2}$, we obtain:
    \begin{equation}
    \frac{|b|^m}{2}\leq P_k(1+|q+k|)\leq1. \label{12}
    \end{equation}
    In particular, the selected representatives $F^k\circ\widetilde{g}(\zeta,\eta)$ all belong to the compact subset: $\displaystyle\mathcal{K}:=\left\{(z,w)\in\C^2:\frac{|b|^m}{2}\leq |z|+|w|^m\leq1\right\}\subset\C^2\setminus\{0\}$. Consequently, for any fixed Hermitian metric $\omega$ on $X$, its pullback $\pi^*\omega$ is uniformly equivalent to the Euclidean metric on $\mathcal{K}$. Taking logarithms in \eqref{12}, we obtain, for some constant $C>0$:
    \begin{equation}
    \left|kL-t-\frac1m\log(1+|q+k|)\right|\leq C. \label{18}
    \end{equation}
    On $\overline{\B}_r\subset\C^2$, we have $|t|\leq r$ and $|q|=e^{-\Im\zeta}\leq e^r$. Consequently, \eqref{18} yields:
    \[
    L|k|\leq r+\frac1m\log(1+e^r+|k|)+C\leq\left(1+\frac1m\right)r+\frac1m\log(2+|k|)+C.
    \]
    Since $\displaystyle\frac{\log(2+|k|)}{|k|}\longrightarrow0$ as $|k|\longrightarrow+\infty$, the logarithmic term can be absorbed into the left-hand side, after increasing the constant. Thus, $|k|\leq C(1+r)$ on $\overline{\B}_r$. We shall repeatedly use the following observation. For fixed $\eta$ and every integer $j\geq0$, only a uniformly bounded number of selected indices $k$ can occur on the dyadic region $2^j\leq1+|q+k|<2^{j+1}$. Indeed, by \eqref{18}, every such index belongs to an interval determined by:
    \[
    t+\frac{j\log2}{m}-C\leq kL\leq t+\frac{(j+1)\log2}{m}+C,
    \]
    whose length is independent of $\eta$, $j$ and $r$.
    \begin{prop}
    For the preceding map $g:\C^2\longrightarrow X$ and any Hermitian metric $\omega$ on $X$, there exist constants $c,C>0$ such that: $\displaystyle cr^3\leq V_{\omega,g}(r)\leq Cr^3$, $\displaystyle I_{\omega,g}(r)\leq Cr^4$, $\forall r\gg1$. In particular, $g$ has subexponential growth, so every non-diagonal primary Hopf surface is not $2$-cyclically hyperbolic.
    \end{prop}
    \begin{proof}
    By the independence of the subexponential growth conditions from the choice of Hermitian metric on the compact target, we may choose a Gauduchon metric $\omega$ on $X$. Since $X$ is a complex surface, we have $i\partial\bar\partial\omega=0$. Put $T:=g^*\omega$, and let $h$ denote its Hermitian matrix relative to the standard Euclidean metric on $\C^2$. For the selected index $k$, put $z_k=b^{mk}e^{m\eta}(q+k)$, $w_k=b^ke^\eta$ and $a_k=ib^{mk}e^{m\eta}q$. Differentiating $F^k\circ\widetilde{g}$ with $k$ held fixed, we obtain:
    \[
    d(F^k\circ\widetilde{g})=\begin{pmatrix}a_k&mz_k\\0&w_k\end{pmatrix}.
    \]
    Let $H_k$ denote the Hermitian matrix of $(F^k\circ\widetilde{g})^*\omega_{\mathrm{eucl}}$. By the uniform equivalence of $\pi^*\omega$ and the Euclidean metric on $\mathcal{K}$, there exist constants $c,C>0$ such that $cH_k\leq h\leq CH_k$, where $k$ is the selected index. Taking determinants and traces, and adjusting the constants if necessary, we get: $\displaystyle c\det H_k\leq\det h\leq C\det H_k$, $\displaystyle\operatorname{tr}(h)\leq C\operatorname{tr}(H_k)$. Setting $\delta:=2+2/m>2$, a direct computation gives $\det H_k=|a_k|^2|w_k|^2=P_k^\delta|q|^2$ and $\operatorname{tr}(H_k)=|a_k|^2+m^2|z_k|^2+|w_k|^2$. Since $|z_k|\leq1$ and $|w_k|\leq1$ by \eqref{12}, and $|a_k|=P_k|q|$, we consequently obtain:
    \[
    c\int_{\B_r}P_k^\delta|q|^2\,dV_{\mathrm{eucl}}\leq V_{\omega,g}(r)\leq C\int_{\B_r}P_k^\delta|q|^2\,dV_{\mathrm{eucl}},\qquad \operatorname{tr}(h)\leq C(1+P_k^2|q|^2).
    \]
    Thus, the estimates required for both growth conditions reduce to controlling integrals of the form $\displaystyle\int_{\B_r}P_k^\gamma|q|^2\,dV_{\mathrm{eucl}}$, with $\gamma=\delta$ and $\gamma=2$, respectively. For fixed $\eta$ with $|\eta|<r$, let $D_{r,\eta}:=\{\zeta\in\C:|\zeta|^2<r^2-|\eta|^2\}$ be the corresponding $\zeta$-slice of $\B_r$, and let $Q_{r,\eta}$ be its image under the map $\zeta\longmapsto q=e^{i\zeta}$. Recall that both the selected index $k$ and the function $P_k$ depend only on $q$ and $t=\Re\eta$. The map $\zeta\longmapsto e^{i\zeta}$ is injective on the interior of each vertical strip of width $2\pi$, and its real Jacobian is $|q|^2$. Since $D_{r,\eta}$ intersects at most $C(1+r)$ such strips, applying the change-of-variables formula on each of them yields, for every $\gamma>0$: $\displaystyle\int_{D_{r,\eta}}P_k^\gamma|q|^2\,dA_\zeta\leq C(1+r)\int_{Q_{r,\eta}}P_k^\gamma\,dA_q$. For fixed $\eta$, decompose the $q$-plane into the dyadic regions $E_j:=\{q\in\C:2^j\leq1+|q+k|<2^{j+1}\}$, where $j\geq0$ and $k$ is the selected index associated with $(q,t)$. On $E_j$, inequality \eqref{12} gives $P_k\leq2^{-j}$. Moreover, as observed above, only a uniformly bounded number of indices $k$ can occur on each such region. Consequently, for every $\gamma>0$:
    \[
    \int_{E_j\cap Q_{r,\eta}}P_k^\gamma\,dA_q\leq C2^{-\gamma j}\sum_{k\in\mathcal{I}_j}\operatorname{Area}\{q\in\C:|q+k|<2^{j+1}\}\leq C2^{(2-\gamma)j},
    \]
    where $\mathcal{I}_j$ denotes the set of selected indices occurring on $E_j\cap Q_{r,\eta}$, whose cardinality is uniformly bounded. Taking $\gamma=\delta>2$ and summing over $j\geq0$, we obtain $\displaystyle\int_{Q_{r,\eta}}P_k^\delta\,dA_q\leq C$. Hence, for $r\geq1$: $\displaystyle\int_{D_{r,\eta}}P_k^\delta|q|^2\,dA_\zeta\leq Cr$. Integrating with respect to $\eta$ over the disc $|\eta|<r$, we conclude that:
    \[
    V_{\omega,g}(r)\leq C\int_{|\eta|<r}\int_{D_{r,\eta}}P_k^\delta|q|^2\,dA_\zeta\,dA_\eta\leq Cr^3.
    \]
    Hence, $g$ satisfies condition~(\textit{ii}). Taking now $\gamma=2$, the contribution of each dyadic region is uniformly bounded. Furthermore, on $\B_r$, we have $|q|\leq e^r$ and $|k|\leq C(1+r)$, so: $\displaystyle 1+|q+k|\leq1+e^r+C(1+r)\leq C'e^r$, $\forall r\geq1$. Consequently, if $E_j\cap Q_{r,\eta}\neq\varnothing$, then $2^j\leq C'e^r$, which implies $j\leq C(1+r)$. Thus, only $O(r)$ dyadic regions can contribute, and $\displaystyle\int_{Q_{r,\eta}}P_k^2\,dA_q\leq C\sum_{j=0}^{\lfloor C(1+r)\rfloor}1\leq C'r$. It follows from the preceding change-of-variables estimate that $\displaystyle\int_{D_{r,\eta}}P_k^2|q|^2\,dA_\zeta\leq Cr^2$. Integrating with respect to $\eta$, we obtain: $\displaystyle\int_{\B_r}P_k^2|q|^2\,dV_{\mathrm{eucl}}\leq Cr^4$. Combining this inequality with the upper bound for $\operatorname{tr}(h)$ established above gives:
    \[
    \int_{\B_r}\operatorname{tr}(h)\,dV_{\mathrm{eucl}}\leq C\int_{\B_r}(1+P_k^2|q|^2)\,dV_{\mathrm{eucl}}\leq Cr^4.
    \]
    We next establish the lower bound for $V_{\omega,g}(r)$. Choose constants $a_0,a_1$ and $\varepsilon>0$ satisfying $|b|^m<a_0<a_1<1$ and $a_1(1+\varepsilon)<1$. For $t>0$, let $k_0:=\lceil t/L\rceil$. Since $0\leq k_0L-t<L$, the quantity $P_{k_0}=e^{m(t-k_0L)}$ belongs to $[|b|^m,1]$. Moreover, on each interval of length $L$, the condition $a_0\leq P_{k_0}\leq a_1$ is satisfied on a subset of fixed positive measure. Suppose that $t$ satisfies this condition and that $|q+k_0|<\varepsilon$. Then $N_{k_0}=P_{k_0}(1+|q+k_0|)\leq a_1(1+\varepsilon)<1$. On the other hand, $\displaystyle P_j=P_{k_0}|b|^{-m(k_0-j)}\geq a_0|b|^{-m}>1$ for every integer $j<k_0$. Consequently, $N_j\geq P_j>1$ for every $j<k_0$, so the selected index is exactly $k=k_0$ throughout the disc $|q+k_0|<\varepsilon$. Restrict $\eta=t+iv$ to the region defined by $r/8\leq t\leq r/4$ and $|v|\leq r/8$, with $t$ further restricted by the condition $a_0\leq P_{k_0}\leq a_1$. Denote this region by $U_r$. Since the admissible values of $t$ occupy a fixed positive proportion of each interval of length $L$, there exists a constant $c>0$ such that $\operatorname{Area}(U_r)\geq cr^2$ for all sufficiently large $r$. Moreover, $k_0$ is bounded above and below by positive multiples of $r$ on $U_r$.
    
    For each $\eta\in U_r$, consider the inverse image under $q=e^{i\zeta}$ of the disc $|q+k_0|<\varepsilon$. For all sufficiently large $r$, this disc avoids the origin and admits a holomorphic logarithm. Its inverse-image components are given by the inverse branches $\zeta=-i\log q+2\pi\ell$, where $\ell\in\Z$. Choosing the logarithm whose imaginary part is close to $\pi$, these components are centred at the points $(2\ell+1)\pi-i\log k_0$, and their diameters are bounded above by $C\varepsilon/k_0$. In particular, choosing the integers $\ell$ satisfying $|(2\ell+1)\pi|\leq r/4$, we obtain at least $cr$ pairwise disjoint inverse-image components, all contained in the region $|\Re\zeta|\leq r/3$, $|\Im\zeta|\leq C\log r$. Since $|\eta|\leq\sqrt5r/8$ on $U_r$, these components are contained in $D_{r,\eta}$ for all sufficiently large $r$. Indeed: $\displaystyle|\zeta|^2+|\eta|^2\leq\frac{r^2}{9}+C^2\log^2r+\frac{5r^2}{64}<r^2$. On each such component, the selected index is $k=k_0$, and the change of variables $q=e^{i\zeta}$ gives a contribution to the volume integral of: $\displaystyle\int_{|q+k_0|<\varepsilon}P_{k_0}^\delta\,dA_q\geq a_0^\delta\pi\varepsilon^2$. Since there are at least $cr$ such components, we obtain $\displaystyle\int_{D_{r,\eta}}P_k^\delta|q|^2\,dA_\zeta\geq cr$ for every $\eta\in U_r$. Recalling that $\operatorname{Area}(U_r)\geq cr^2$, the lower determinant comparison therefore yields:
    \[
    V_{\omega,g}(r)\geq c\int_{U_r}\int_{D_{r,\eta}}P_k^\delta|q|^2\,dA_\zeta\,dA_\eta\geq c'r^3.
    \]
    Combining this with the preceding upper bound gives $c'r^3\leq V_{\omega,g}(r)\leq Cr^3$ for all sufficiently large $r$. It remains to verify condition~(\textit{i}). Since $g$ is holomorphic, we have $i\partial\bar\partial T=g^*(i\partial\bar\partial\omega)=0$. We claim that: $\displaystyle I_{\omega,g}(r)=4\int_{\B_r}\operatorname{tr}(h)\,dV_{\mathrm{eucl}}$. To see this, put $\theta:=i(\bar\partial-\partial)\beta$ and $\xi:=i(\bar\partial-\partial)T$. Since $\displaystyle\omega_{\mathrm{eucl}}=\frac{i}{2}\partial\bar\partial\beta$, we have $d\theta=4\omega_{\mathrm{eucl}}$ and $d\xi=2i\partial\bar\partial T=0$. Moreover, by bidegree considerations on $\C^2$, we have $\theta\wedge dT=-d\beta\wedge\xi$. Consequently, using the differential-form expression for the weighted hypersurface measure and Stokes' theorem, we get: $\displaystyle I_{\omega,g}(r)=\int_{\Sp_r}\theta\wedge T=\int_{\B_r}d(\theta\wedge T)=4\int_{\B_r}\omega_{\mathrm{eucl}}\wedge T+\int_{\B_r}d\beta\wedge\xi$. Since $d\xi=0$ and $\beta=r^2$ on $\Sp_r$, then: $\displaystyle\int_{\B_r}d\beta\wedge\xi=\int_{\B_r}d(\beta\xi)=r^2\int_{\Sp_r}\xi=r^2\int_{\B_r}d\xi=0$. Thus, $\displaystyle I_{\omega,g}(r)=4\int_{\B_r}\omega_{\mathrm{eucl}}\wedge T$. Finally, since $\omega_{\mathrm{eucl}}\wedge T=\operatorname{tr}(h)\,dV_{\mathrm{eucl}}$ in complex dimension two, the claimed identity follows. By the trace estimate established above, we obtain: $\displaystyle I_{\omega,g}(r)\leq Cr^4$. On the other hand, the volume lower bound gives $V_{\omega,g}(r)\geq cr^3$, $\forall r\gg 1$. Thus, condition~(\textit{i}) is also satisfied, and $g$ has subexponential growth. We conclude that $X$ is not $2$-cyclically hyperbolic.
    \end{proof}
    \item \textbf{Inoue surfaces.} An \textit{Inoue surface} is a minimal class~VII surface with $b_2=0$ and no compact complex curves. Inoue constructed three families, usually denoted by $S_M$, $S^+_{N,p,q,r;t}$, and $S^-_{N,p,q,r}$. Each has universal covering biholomorphic to $\Hyp\times\C$. Their underlying smooth manifolds are solvmanifolds, with different structures according to the three families.
    \begin{prop}
    Every Inoue surface is $2$-cyclically hyperbolic. \label{5}
    \end{prop}
    \begin{proof}
    Let $f:\C^2\longrightarrow X$ be holomorphic. Since $\C^2$ is simply connected, $f$ lifts to a holomorphic map $\widetilde{f}=(g,h):\C^2\longrightarrow \Hyp\times\C$. The Cayley transform gives a biholomorphism from $\Hyp$ to the unit disc. Thus $g$, viewed as a bounded holomorphic function on $\C^2$, is constant by Liouville's theorem. It follows that $\operatorname{rank}_{\C}(d\widetilde{f})\leq1$ everywhere. Since the covering map is locally biholomorphic, the same holds for $f$.
    \end{proof}
    \item \textbf{Kato surfaces.} A \textit{Kato surface} is a minimal class~VII surface containing a global spherical shell. Equivalently, it can be constructed by Kato's procedure: one performs a finite sequence of blow-ups of a ball and then identifies suitable neighbourhoods of the resulting boundaries by a holomorphic embedding. If $b_2(X)=n$, it is diffeomorphic to $(\Sp^1\times\Sp^3)\#_n\overline{\CP}^{2}$ as oriented smooth manifolds. The configuration of rational curves distinguishes the main types of Kato surfaces. Namely, if $D$ denotes the maximal divisor of rational curves, then:
    \begin{itemize}
    \item An \textbf{Enoki surface} is characterized by the fact that $D$ is a cycle of rational curves which is homologically trivial.
    \item An \textbf{Inoue--Hirzebruch surface} has one or two cycles of rational curves, and $D$ is not homologically trivial.
    \item An \textbf{intermediate Kato surface} has a cycle of rational curves with at least one additional rational curve attached to it.
    \end{itemize}
    \textbf{Enoki surfaces.} Let $S$ be an Enoki surface with $b_2(S)=n\geq1$, and let $D$ denote its cycle of rational curves. Recall that Enoki's classification theorem characterizes Enoki surfaces among compact complex surfaces of class ${\rm VII}_0$ with positive second Betti number as those admitting a non-zero effective divisor with self-intersection zero. Moreover, the complement $A:=S\setminus D$ admits the structure of an affine line bundle over an elliptic curve (see \cite[Main Theorem]{enoki1981surfaces} and \cite[Theorem~4.1.1]{nakamura2008survey}). Note that $D$ need not coincide with the maximal reduced divisor of $S$, since a parabolic Inoue surface contains an additional elliptic curve. More precisely, Enoki surfaces are parametrized by triples $(n,\alpha,t)$, where $n\geq1$, $0<|\alpha|<1$, and $t$ is a polynomial of degree strictly less than $n$. The corresponding surface is denoted by $S_{n,\alpha,t}$, and the complement of its rational cycle is biholomorphic to: $A\simeq(\C\times\C^*)/\langle g\rangle$, $g(z,w)=\bigl(w^nz+t(w),\alpha w\bigr)$. Under this identification, the projection $(z,w)\longmapsto w$ descends to the affine line bundle projection $A\longrightarrow E_\alpha:=\C^*/\langle\alpha\rangle$. We refer to \cite[Section~3]{enoki1981surfaces} and \cite[Section~4, Theorem~4.3]{plechinger2015affine} for this description; see also the construction in the proof of \cite[Theorem~4]{forstneric2014holomorphic}.
    
    Let $\pi:\widetilde{S}\longrightarrow S$ be the universal covering map. By Enoki's construction \cite[Section~3, pp.~458--460]{enoki1981surfaces}, $\widetilde{S}$ is obtained as an inductive limit of successive blow-ups of $\CP^1\times\C$. Writing $t(w)=\sum_{\ell=0}^{n-1}t_\ell w^\ell$, the initial indeterminacy points of $g$ and $g^{-1}$ are respectively $(\infty,0)$ and $(t_0,0)$. In particular, there exists a holomorphic open embedding $\iota:\C^2\setminus\{(t_0,0)\}\longrightarrow\widetilde{S}$, whose restriction to $\C\times\C^*$ identifies the latter with $\pi^{-1}(A)$. Furthermore, $\pi^{-1}(D)$ is an infinite chain of rational curves $(C_j)_{j\in\Z}$, with consecutive components intersecting transversely and non-consecutive components being disjoint. The generator $g$ of the deck transformation group satisfies: $g(C_j)=C_{j-n}$, $\forall j\in\Z$. The second coordinate $w$ extends to a holomorphic function on $\widetilde{S}$ whose divisor is $\sum_{j\in\Z}C_j$, and satisfies $w\circ g=\alpha w$. We next introduce some notation adapted to the successive blow-ups in Enoki's construction. Let $h(w)=\sum_{\ell\geq0}h_\ell w^\ell$ be the unique formal power series satisfying: $h(\alpha w)=w^nh(w)+t(w)$. Comparing coefficients yields: $h_\ell=\alpha^{-\ell}t_\ell$, $0\leq\ell<n$, $h_\ell=\alpha^{-\ell}h_{\ell-n}$, $\ell\geq n$. In particular, $h_0=t_0$. More explicitly, we have: $\displaystyle h_{\ell+pn}=t_\ell\alpha^{-(p+1)\ell-\frac{np(p+1)}{2}}$, $0\leq\ell<n$, $p\geq0$. Putting $a:=-\log|\alpha|>0$, we infer that there exist constants $C_0,C_1>0$ such that: $\displaystyle|h_\ell|\leq C_0\exp\left(\frac{a}{2n}\ell^2+C_1\ell\right)$, $\forall\ell\geq0$. We emphasize that no convergence assumption on the formal power series $h$ is made. For every integer $d\geq0$, put: $\displaystyle P_d(w):=\sum_{\ell=0}^{d-1}h_\ell w^\ell$, $P_0:=0$. The functional equation satisfied by $h$ implies: $P_{d+n}(\alpha w)=w^nP_d(w)+t(w)$, $\forall d\geq0$. We now construct a non-degenerate holomorphic map from $\C^2$ to $S$. Fix $c\in\C$ such that $c\neq h_1$, and define $\Phi:\C^2\longrightarrow\C^2\setminus\{(t_0,0)\}$, $\Phi(u,v)=\bigl(t_0+cv+e^{u^2},v\bigr)$. The map $\Phi$ is well-defined, since $v=0$ implies that the first coordinate of $\Phi(u,v)$ differs from $t_0$ by the non-zero number $e^{u^2}$. Moreover:
    \[
    d\Phi=\begin{pmatrix}
    2ue^{u^2}&c\\ 0&1
    \end{pmatrix}, \qquad \det d\Phi=2ue^{u^2}.
    \]
    Consequently, the holomorphic map $f:=\pi\circ\iota\circ\Phi:\C^2\longrightarrow S$ is non-degenerate, with critical locus $\{u=0\}$. The following lemma provides the estimates on the deck transformations that will be used to control the volume growth of $f$ and the associated boundary integral.
    \begin{lem} 
    Write $g^k(z,w)=(Z_k(z,w),\alpha^kw)$ and put:
    \[
    R_k(z,w):=Z_k(z,w)-t_0-c\alpha^kw, \qquad k\in\Z. 
    \]
    There exists a finite covering of $S$ by relatively compact coordinate polydiscs, endowed with lifts to $\widetilde{S}$, such that the following properties hold$:$
    \begin{enumerate}
    \item[$($a$)$] The affine coordinate functions $z,w$ on the complement of the lifted rational cycle extend holomorphically to each of the chosen lifts. In the corresponding local coordinates, they are polynomial functions.
    \item[$($b$)$] $\forall k\gg1,$ $R_k(z,w)=\alpha^kwU_k(z,w)$, where $U_k$ converges uniformly, together with its first derivatives in the local coordinates to $h_1-c\neq0$.
    \item[$($c$)$] $\exists C>0$ such that $\forall r\gg1$, whenever a point $(z,w)$ in one of the chosen lifts, with $w\neq0$, satisfies$:$ $v=\alpha^kw$, $e^{u^2}=R_k(z,w)$ for some $(u,v)\in\B_r$, we have$:$ $-Cr\leq k\leq Cr^2$. Moreover, for each fixed $k$, the number of such solutions $(u,v)\in\B_r$ is bounded above by $Cr^2$.
    \end{enumerate} \label{8}
    \end{lem}
    \begin{proof}
    \textit{Step 1. Local coordinates near the rational cycle.} We first make explicit the affine-side blow-up coordinates arising from Enoki's construction. For every integer $d\geq0$, introduce the meromorphic coordinate: $\displaystyle\xi_d:=\frac{z-P_d(w)}{w^d}$. Thus $\xi_0=z$. We claim that the successive blow-ups on the finite affine side are centred at the points $(\xi_d,w)=(h_d,0)$. Indeed, the assertion holds for $d=0$, since the initial indeterminacy point of $g^{-1}$ is $(t_0,0)=(h_0,0)$. Suppose that, after $d$ successive blow-ups on the finite affine side, the terminal affine chart is endowed with coordinates $(\xi_d,w)$ satisfying: $z=P_d(w)+w^d\xi_d$. Writing $(Z,W)=g^{-1}(z,w)$, we have: $W=\alpha^{-1}w$, $Z=\alpha^nw^{-n}\bigl(z-P_n(w)\bigr)$. In the corresponding terminal affine chart of the target modification, the first coordinate of the lifted inverse transformation is:
    \[
    \begin{aligned}
    \frac{Z-P_d(W)}{W^d}&=\alpha^{n+d}w^{-n-d}\bigl(z-P_n(w)-\alpha^{-n}w^nP_d(\alpha^{-1}w)\bigr)\\
    &=\alpha^{n+d}w^{-n-d}\bigl(z-P_{d+n}(w)\bigr)\\
    &=\alpha^{n+d}w^{-n}\left(\xi_d-\sum_{\ell=d}^{d+n-1}h_\ell w^{\ell-d}\right).
    \end{aligned}
    \]
    Here we have used the identity: $P_{d+n}(w)=P_n(w)+\alpha^{-n}w^nP_d(\alpha^{-1}w)$, which follows from the recurrence relation satisfied by the coefficients of $h$. In order to identify the indeterminacy point of the lifted inverse transformation, put $\displaystyle Q_d(w):=\sum_{\ell=d}^{d+n-1}h_\ell w^{\ell-d}$, so that $Q_d(0)=h_d$. For any $\lambda\in\C$, consider the curve in the terminal affine chart defined by $\xi_d=Q_d(w)+\lambda w^n$. As $w\longrightarrow0$, this curve approaches the point $(h_d,0)$, while its image under the lifted inverse transformation has coordinates: $\dfrac{Z-P_d(W)}{W^d}=\alpha^{n+d}\lambda$, $\displaystyle W=\alpha^{-1}w$. Thus, its image converges to the point $(\alpha^{n+d}\lambda,0)$ in the terminal affine chart of the target modification. Distinct values of $\lambda$ yield distinct limiting points. Hence, the lifted inverse transformation cannot extend holomorphically across $(h_d,0)$. By Enoki's inductive construction, the lifted inverse transformation has a unique indeterminacy point on the finite affine side (see \cite[Section~3]{enoki1981surfaces}). Consequently, the next blow-up is centred precisely at $(h_d,0)$. The two standard coordinate systems of this blow-up are: $\xi_d=h_d+w\xi_{d+1}$ and: $\xi_d=h_d+x$, $w=xy$. In the first coordinate system, we obtain: $z=P_{d+1}(w)+w^{d+1}\xi_{d+1}$, whereas in the second coordinate system: $z=P_{d+1}(xy)+(xy)^dx$, $w=xy$. This proves the claimed description of the successive blow-ups by induction. Moreover, the polynomial identity $P_{d+n}(\alpha w)=w^nP_d(w)+t(w)$ gives: $\xi_{d+n}\circ g=\alpha^{-(d+n)}\xi_d$. Since $h_{d+n}=\alpha^{-(d+n)}h_d$, this coordinate change sends the blow-up centre $(h_d,0)$ to the blow-up centre $(h_{d+n},0)$. Similarly, in the intersection coordinates $x_d=\xi_d-h_d$ and $y_d=w/x_d$, we have: $x_{d+n}\circ g=\alpha^{-(d+n)}x_d$, $y_{d+n}\circ g=\alpha^{d+n+1}y_d$. Thus the preceding coordinate description is compatible with the action of the deck transformation group. The rational component obtained after $d$ successive blow-ups on the finite affine side has affine coordinate $\xi_d$, with its two intersection points with the neighboring components corresponding to $\xi_d=h_d$ and $\xi_d=\infty$. Since the deck transformation shifts the infinite chain by $n$ components, we may choose representatives of all components of $D$ sufficiently far on the finite affine side. Hence, a neighborhood of $D$ in $S$ admits a finite covering by relatively compact coordinate polydiscs whose lifts are of the following two types:
    
    \smallskip
    \noindent\textit{Type I: smooth divisor charts.} In local coordinates $(x,y)$, we have: $w=y$, $z=P_d(y)+y^dx$, $|x-h_d|\geq\varepsilon>0$.
    
    \smallskip
    \noindent\textit{Type II: intersection charts.} In local coordinates $(x,y)$ centred at the intersection point, we have: $w=xy$, $z=P_{d+1}(xy)+(xy)^dx$. 
    
    \smallskip
    The remaining compact subset of $S\setminus D$ can be covered by finitely many relatively compact coordinate polydiscs whose lifts are endowed with the original affine coordinates $(z,w)$, with $|w|$ bounded away from zero. We refer to these as charts of Type III. All these coordinate polydiscs may be chosen relatively compact in larger coordinate polydiscs of the same form. In particular, the affine coordinate functions $z,w$ are bounded on the chosen lifts and are polynomial functions of the local coordinates. This proves (a).
    
    \smallskip
    \noindent\textit{Step 2. Expressions for the deck transformations.} An induction using the recurrence relation satisfied by the coefficients of $h$ gives, for every $k\geq1$: $\displaystyle Z_k(z,w)=\alpha^{\frac{nk(k-1)}{2}}w^{nk}z+P_{nk}(\alpha^kw)$. Similarly, for every $j\geq1$, we have: $\displaystyle Z_{-j}(z,w)=\alpha^{\frac{nj(j+1)}{2}}w^{-nj}\bigl(z-P_{nj}(w)\bigr)$. The latter identity is understood on the complement of the lifted rational cycle. For every sufficiently large positive integer $k$, we can therefore write: $\displaystyle R_k(z,w)=\alpha^kwU_k(z,w)$, where: 
    \[
    U_k(z,w)=h_1-c+\sum_{\ell=2}^{nk-1}h_\ell(\alpha^kw)^{\ell-1}+\alpha^{\frac{nk(k-1)}{2}-k}w^{nk-1}z.
    \]
    Fix a common upper bound $M\geq1$ for $|z|$ and $|w|$ on the finitely many larger coordinate polydiscs. Using the coefficient estimate established above, we get:
    \[
    |h_\ell(\alpha^kw)^{\ell-1}|\leq C\exp\left(\frac{a}{2n}\ell^2-ak(\ell-1)+C'\ell\right).
    \]
    For $2\leq\ell<nk$, we have: $\displaystyle\frac{\ell^2}{\ell-1}\leq\ell+2\leq nk+2$. Consequently, after increasing the constants, we obtain: $\displaystyle|h_\ell(\alpha^kw)^{\ell-1}|\leq C\exp\left[-\left(\frac{ak}{2}-C''\right)(\ell-1)\right]$. Summing the resulting geometric series, we infer that: $\displaystyle\sum_{\ell=2}^{nk-1}h_\ell(\alpha^kw)^{\ell-1}\longrightarrow0$ uniformly on the larger coordinate polydiscs. Moreover:
    \[
    \left|\alpha^{\frac{nk(k-1)}{2}-k}w^{nk-1}z\right|\leq\exp\left(-\frac{na}{2}k^2+O(k)\right)\longrightarrow0.
    \]
    Thus $U_k\longrightarrow h_1-c$ uniformly. The convergence of the first derivatives on the smaller coordinate polydiscs follows from the Cauchy estimates. This proves (b). In particular, since $h_1-c\neq0$, there exist constants $C>0$ and $k_0\geq1$ such that: $\displaystyle C^{-1}|\alpha|^k|w|\leq |R_k(z,w)|\leq C|\alpha|^k|w|$, $\forall k\geq k_0$.
    
    \smallskip
    \noindent\textit{Step 3. Estimates for the positive deck indices.} Suppose that $(u,v)\in\B_r$ satisfies: $v=\alpha^kw$, $e^{u^2}=R_k(z,w)$. For $k\geq k_0$, the preceding estimate yields: $e^{-r^2}\leq |e^{u^2}|=|R_k(z,w)|\leq C|\alpha|^k|w|\leq C'e^{-ak}$. Hence $k\leq Cr^2$ for all sufficiently large $r$. After increasing the constant, this estimate holds for all non-negative deck indices contributing to the inverse images in $\B_r$.
    
    \smallskip
    \noindent\textit{Step 4. Estimates for the negative deck indices.} Suppose now that $k=-j$, where $j\geq1$. Since $|v|=|\alpha|^{-j}|w|\leq r$, we have: $\displaystyle|w|\leq re^{-aj}$. We first establish a uniform estimate for the remainder of the truncated formal series. Fix one of the finitely many integers $d$ appearing in the charts of Types I and II. For $nj\geq d+2$, write: $\displaystyle P_{nj}(w)=P_{d+1}(w)+w^{d+1}H_{j,d}(w)$, where: $\displaystyle H_{j,d}(w):=\sum_{\ell=d+1}^{nj-1}h_\ell w^{\ell-d-1}$. We claim that there exists a constant $C_d>0$ such that: $\displaystyle|H_{j,d}(w)|\leq C_d$ whenever $|w|\leq re^{-aj}$ and $j\geq K\log r$, for a sufficiently large constant $K>0$. Indeed, for $\ell\geq d+2$, put $q=\ell-d-1$. The coefficient estimate gives:
    \[
    |h_\ell w^q|\leq C\exp\left(\frac{a}{2n}\ell^2+C'\ell+q\log r-ajq\right).
    \]
    Since $d$ is fixed, there exists a constant $C_d'>0$ such that: $\displaystyle\frac{\ell^2}{\ell-d-1}\leq\ell+C_d'$, $\forall\ell\geq d+2$. Using $\ell<nj$, we consequently obtain:
    \[
    |h_\ell w^q|\leq C\exp\left[-q\left(\frac{aj}{2}-\log r-C_d''\right)\right].
    \]
    Choosing $K$ sufficiently large, we may assume that: $\displaystyle\frac{aj}{2}-\log r-C_d''\geq1$ whenever $j\geq K\log r$ and $r$ is sufficiently large. It follows that:
    \[
    |H_{j,d}(w)|\leq |h_{d+1}|+C\sum_{q=1}^{+\infty}e^{-q}\leq C_d.
    \]
    This proves the claim. In a chart of Type I, we have:
    \[
    z-P_{nj}(w)=P_d(w)+w^dx-P_{nj}(w)=w^d\bigl(x-h_d-wH_{j,d}(w)\bigr).
    \]
    Since $|x-h_d|\geq\varepsilon>0$, and since $|w|\leq re^{-aj}$ tends uniformly to zero as $r\longrightarrow+\infty$ under the restriction $j\geq K\log r$, we obtain: $\displaystyle|z-P_{nj}(w)|\geq\frac{\varepsilon}{2}|w|^d$ for all sufficiently large $r$. In a chart of Type II, we have $w=xy$ and:
    \[
    z-P_{nj}(w)=w^dx-w^{d+1}H_{j,d}(w)=w^dx\bigl(1-yH_{j,d}(w)\bigr).
    \]
    Notice that the constant $C_d$ obtained in the preceding remainder estimate depends only on the fixed integer $d$ and the coefficients of the formal series, and is independent of the size of the coordinate polydisc. Consequently, we may choose each intersection chart sufficiently small in the $y$-direction to ensure that $|y|C_d\leq1/2$ throughout the chart. This choice entails no loss of generality: we first fix such neighbourhoods of the finitely many intersection points of the rational cycle, and then cover the remaining compact portions of its components by finitely many smooth divisor charts of Type I. These latter charts may be chosen so that their closures avoid the intersection points. In particular, the corresponding quantities $|x-h_d|$ are bounded below by a uniform positive constant. On a chart of Type II, we therefore have:
    \[
    |z-P_{nj}(w)|=|w|^d|x||1-yH_{j,d}(w)|\geq\frac12|w|^d|x|.
    \]
    Since $w=xy\neq0$ and $|y|$ is uniformly bounded above on the chosen intersection charts, there exists a constant $C>0$ such that $\displaystyle|x|=\frac{|w|}{|y|}\geq C^{-1}|w|$. Consequently: $\displaystyle|z-P_{nj}(w)|\geq C^{-1}|w|^{d+1}$. Combining this estimate with the corresponding lower bound on the charts of Type I, and recalling that only finitely many integers $d$ occur, we may choose an integer $L\geq1$ greater than or equal to all the exponents $d$ and $d+1$ appearing in these estimates. Since $|w|\leq re^{-aj}\leq1$ for all sufficiently large $r$ under the restriction $j\geq K\log r$, after increasing $K$ if necessary, we obtain the uniform estimate: $\displaystyle |z-P_{nj}(w)|\geq C^{-1}|w|^L$ on all the chosen divisor charts, whenever $w\neq0$, $|w|\leq re^{-aj}$, $j\geq K\log r$, and $r$ is sufficiently large. On the other hand, in a chart of Type III, $|w|$ is bounded away from zero, so the restriction $|w|\leq re^{-aj}$ immediately implies $j=O(\log r)$. It remains to consider the charts of Types I and II with $j\geq K\log r$. Putting $s:=-\log|w|$, we have: $s\geq aj-\log r$. The expression for $Z_{-j}$ and the preceding lower bound yield:
    \[
    \begin{aligned}
    \log|Z_{-j}(z,w)|&\geq-\frac{na}{2}j(j+1)+(nj-L)s-C\\
    &\geq-\frac{na}{2}j(j+1)+(nj-L)(aj-\log r)-C\\
    &=\frac{na}{2}j^2-nj\log r-\left(\frac{na}{2}+La\right)j+L\log r-C.
    \end{aligned}
    \]
    Here $nj-L>0$ for all sufficiently large $r$ under the restriction $j\geq K\log r$. Increasing $K$ if necessary, we infer that there exists a constant $c_0>0$ such that: $\displaystyle\log|Z_{-j}(z,w)|\geq c_0j^2$ for all sufficiently large $r$ and $j\geq K\log r$. However, the existence of an inverse image $(u,v)\in\B_r$ implies: $\displaystyle Z_{-j}(z,w)=t_0+cv+e^{u^2}$, and hence: $\displaystyle|Z_{-j}(z,w)|\leq |t_0|+|c|r+e^{r^2}\leq Ce^{r^2}$.Combining the last two estimates gives: $c_0j^2\leq r^2+C$, so that $j\leq Cr$. Together with the positive deck-index estimate, this proves: $-Cr\leq k\leq Cr^2$.
    
    \smallskip
    \noindent\textit{Step 5. Multiplicity for a fixed deck index.} For a fixed $k$, the second coordinate of an inverse image is uniquely determined by $v=\alpha^kw$. If $R_k(z,w)=0$, there is no inverse image corresponding to this deck index. Otherwise, the first coordinate satisfies: $u^2=\log R_k(z,w)+2\pi im$, $m\in\Z$, where an arbitrary determination of the logarithm can be used. Since $|u|<r$ implies $|u^2|<r^2$, there are at most $Cr^2$ possible integers $m$. Each such integer gives at most two values of $u$, counted with multiplicity. This completes the proof of (c), and hence of the lemma.
    \end{proof}
    \begin{prop}
    Every Enoki surface $S$ is not $2$-cyclically hyperbolic. \label{9}
    \end{prop}
    \begin{proof}
    Let $f:\C^2\longrightarrow S$ be the non-degenerate holomorphic map constructed above, and fix a Gauduchon metric $\omega$ on $S$, i.e. $i\partial\bar\partial\omega=0$. 
    
    \smallskip
    \noindent\textit{Step 1. Upper bound for the volume.} Let $N_r(p)$ denote the number of inverse images of $p$ under $f$ in $\B_r$, counted with multiplicity. By the area formula, we have: $\displaystyle V_{\omega,f}(r)=\int_S N_r(p)\,\omega_2(p)$. For a point $p\in S\setminus D$, choose a lift $(z,w)$ in one of the coordinate polydiscs of Lemma~\ref{8}. The inverse images of $p$ under $f$ are precisely the solutions of: $v=\alpha^kw$, $e^{u^2}=R_k(z,w)$, $k\in\Z$. By Lemma~\ref{8}, the number of admissible non-negative deck indices is bounded above by $Cr^2$, whereas the number of admissible negative deck indices is bounded above by $Cr$. Moreover, each deck index contributes at most $Cr^2$ inverse images in $\B_r$. Consequently: $\displaystyle N_r(p)\leq C(r^2+r)r^2\leq C'r^4$, $\forall r\gg1$. Since $D$ has measure zero with respect to $\omega_2$, integration over $S$ gives: $\displaystyle V_{\omega,f}(r)\leq Cr^4$, $\forall r\gg1$.
    
    \smallskip
    \noindent\textit{Step 2. Lower bound for the volume.} Fix a non-empty relatively compact coordinate polydisc $Q\subset S\setminus D$, endowed with a lift on which: $\displaystyle 0<\varepsilon\leq |w|\leq M$. By Lemma~\ref{8}, for all sufficiently large positive integers $k$, we have uniformly on $Q$: $\displaystyle\log|R_k(z,w)|=-ak+O(1)$. For each $k$, choose the determination of $\log R_k(z,w)$ whose imaginary part belongs to $(-\pi,\pi]$. Consider the solutions of: $\displaystyle u^2=\log R_k(z,w)+2\pi im$, $v=\alpha^kw$, where: $k_0\leq k\leq\delta r^2$, $|m|\leq\delta r^2$, and $\delta>0$ is chosen sufficiently small. For these solutions, we have:
    \[
    |u|^2=|\log R_k(z,w)+2\pi im|\leq ak+2\pi|m|+C\leq(a+2\pi)\delta r^2+C.
    \]
    Choosing $\delta$ such that $(a+2\pi)\delta<1/2$, and using the uniform boundedness of $|v|=|\alpha|^k|w|$, we infer that $|u|^2+|v|^2<r^2$ for all sufficiently large $r$. There are at least $c'r^2$ admissible choices of $k$ and at least $c''r^2$ admissible choices of $m$. Distinct deck indices give distinct values of $v$, whereas distinct integers $m$ give distinct values of $u^2$. Consequently: $\displaystyle N_r(p)\geq cr^4$, $\forall p\in Q$, $\forall r\gg1$. It follows that: $\displaystyle V_{\omega,f}(r)\geq\int_Q N_r(p)\,\omega_2(p)\geq c_1r^4$. Combining the upper and lower bounds, we obtain: $\displaystyle c_1r^4\leq V_{\omega,f}(r)\leq C_1r^4$, $\forall r\gg1$.
    
    \smallskip
    \noindent\textit{Step 3. Reduction of the boundary estimate to an energy estimate.} We set: $\displaystyle E_{\omega,f}(r):=\int_{\B_r}T\wedge i\partial\bar\partial\beta$, where $T:=f^*\omega$. On each of the finitely many coordinate polydiscs of Lemma~\ref{8}, the metric $\omega$ is uniformly equivalent to the Euclidean metric. Applying the change-of-variables formula on the regular locus of $f$, and writing $H=(u,v)$ for a local inverse branch of $f$, we obtain: $\displaystyle E_{\omega,f}(r)\leq C\sum_Q\int_Q\sum_{{H\hspace{1pt}:\hspace{1pt}H(p)\in\B_r}}\bigl(|du|^2+|dv|^2\bigr)\,d\lambda(p)$, where the first sum is taken over the finitely many coordinate polydiscs, and $d\lambda$ denotes the Euclidean volume form in the local coordinates. Indeed, on a domain where $f$ is biholomorphic, the change-of-variables formula transforms $f^*\omega\wedge i\partial\bar\partial\beta$ into $\omega\wedge H^*(i\partial\bar\partial\beta)$. The latter is uniformly comparable to: $\displaystyle\bigl(|du|^2+|dv|^2\bigr)d\lambda$. The critical locus of $f$ and its image have measure zero and therefore do not affect these integrals. 
    
    \smallskip
    \noindent\textit{Step 4. A one-dimensional area estimate.} Let $\Delta\subset\C$ be a bounded disc and let $R$ be a nonconstant rational function of degree at most $D_0$. Consider the local branches of the relation: $\displaystyle e^{u^2}=R(x)$. The one-dimensional area formula, applied to the projection onto the $u$-coordinate of this relation, gives:
    \[
    \int_\Delta\sum_{\substack{u:\ e^{u^2}=R(x)\\|u|<r}}\left|\frac{du}{dx}\right|^2dA(x)\leq\int_{|u|<r}\#\{x\in\Delta:R(x)=e^{u^2}\}\,dA(u)\leq D_0\pi r^2.
    \]
    Here the branches are considered away from the discrete critical and indeterminacy sets, which do not affect the integrals. The same estimate holds with $D_0=1$ whenever $R$ is univalent on $\Delta$. If $R$ is constant, all local branches in the $u$-coordinate are constant, and their derivatives contribute zero to the corresponding energy.
    
    \smallskip
    \noindent\textit{Step 5. Energy of the first inverse coordinate for negative deck indices.} Fix one of the coordinate polydiscs $Q$ of Lemma~\ref{8}, with local coordinates $(x,y)$. For every $k\in\Z$, $r>0$ and almost every $p\in Q$, let $\mathcal{H}_{k,r}(p)$ denote the set of germs at $p$ of local inverse branches $H=(u,v)$ of $f$ associated with the deck index $k$ and satisfying $H(p)\in\B_r$. For $k=-j$, $j\geq1$, the first inverse coordinate satisfies: $\displaystyle e^{u^2}=\alpha^{\frac{nj(j+1)}{2}}w^{-nj}\bigl(z-P_{nj}(w)\bigr)-t_0-c\alpha^{-j}w$. Since $z$ and $w$ are polynomial functions of $(x,y)$ of fixed degrees, the right-hand side, upon fixing either $x$ or $y$, is a rational function of the remaining coordinate of degree bounded above by $C(1+j)$. Applying the one-dimensional area estimate of Step~4 to each coordinate direction and then using Fubini's theorem, we obtain: $\displaystyle\int_Q\sum_{H\in\mathcal{H}_{-j,r}(p)}|du|^2\,d\lambda(p)\leq C(1+j)r^2$. By Lemma~\ref{8}, only negative deck indices satisfying $j\leq Cr$ matter. Summing over these indices and over the finitely many coordinate polydiscs gives: $\displaystyle E_u^-(r)\leq Cr^2\sum_{j=1}^{\lfloor Cr\rfloor}(1+j)\leq C'r^4$, where $E_u^-(r)$ denotes the total contribution of the first inverse coordinate associated with the negative deck indices.
    
    \smallskip
    \noindent\textit{Step 6. Energy of the first inverse coordinate for non-negative deck indices.} By Lemma~\ref{8}, for all sufficiently large $k$, we have: $\displaystyle R_k(z,w)=\alpha^kwU_k(z,w)$, $U_k\longrightarrow h_1-c$ uniformly together with the first derivatives in the local coordinates. In a chart of Type I, where $w=y$ and $z=P_d(y)+y^dx$, we have: $\displaystyle R_k(x,y)=\alpha^kyU_k(x,y)$. For fixed $y\neq0$, the function $x\longmapsto R_k(x,y)$ is affine with non-zero linear coefficient, since $Z_k$ is affine in $z$. Hence it is univalent. For fixed $x$, we have: $\displaystyle\frac{\partial}{\partial y}\bigl(yU_k(x,y)\bigr)=U_k(x,y)+y\frac{\partial U_k}{\partial y}(x,y)\longrightarrow h_1-c$ uniformly. Since $h_1-c\neq0$, the function $y\longmapsto yU_k(x,y)$ is univalent on the coordinate disc for all sufficiently large $k$. Indeed, for such $k$, its derivative differs from $h_1-c$ by at most $|h_1-c|/2$. Integrating along the segment joining two points $y_1,y_2$ in the coordinate disc gives: $\displaystyle|y_1U_k(x,y_1)-y_2U_k(x,y_2)|\geq\frac{|h_1-c|}{2}|y_1-y_2|$. Similarly, in a chart of Type II, where $w=xy$, we have: $\displaystyle R_k(x,y)=\alpha^kxyU_k(x,y)$. For fixed $y\neq0$, the function $x\longmapsto xU_k(x,y)$ is univalent for all sufficiently large $k$, since: $\displaystyle\frac{\partial}{\partial x}\bigl(xU_k(x,y)\bigr)\longrightarrow h_1-c$ uniformly. The same argument applies to $y\longmapsto yU_k(x,y)$ for fixed $x\neq0$. The exceptional slices $x=0$ or $y=0$ have measure zero and do not affect the energy estimates. In a chart of Type III, endowed with the original affine coordinates $(z,w)$, the argument is identical to that for a chart of Type I. Consequently, for all sufficiently large positive integers $k$, the one-dimensional area estimate of Step~4 applies with $D_0=1$ in both coordinate directions. Hence $\displaystyle\int_Q\sum_{H\in\mathcal{H}_{k,r}(p)}|du|^2\,d\lambda(p)\leq Cr^2$, by Fubini's theorem. The finitely many remaining non-negative values of $k$ satisfy the same estimate, after increasing the constant, since the corresponding functions $R_k$ are polynomial functions of the local coordinates of bounded degrees. By Lemma~\ref{8}, only non-negative deck indices satisfying $k\leq Cr^2$ can contribute. Hence: $\displaystyle E_u^+(r)\leq Cr^2\sum_{k=0}^{\lfloor Cr^2\rfloor}1\leq C'r^4$, where $E_u^+(r)$ denotes the total contribution of the first inverse coordinate associated with the non-negative deck indices.
    
    \smallskip
    \noindent\textit{Step 7. Energy of the second inverse coordinate for non-negative deck indices.} For every deck index $k$, the second inverse coordinate is given by: $v=\alpha^kw$, $dv=\alpha^k\,dw$. By Lemma~\ref{8}, we have $\#\mathcal{H}_{k,r}(p)\leq Cr^2$. Since $dw$ is uniformly bounded on the finitely many coordinate polydiscs, the total contribution of the second inverse coordinate associated with the non-negative deck indices $E_v^+(r)$ satisfies: $\displaystyle E_v^+(r)\leq Cr^2\sum_{k=0}^{+\infty}|\alpha|^{2k}\leq C'r^2$. 
    
    \smallskip
    \noindent\textit{Step 8. Energy of the second inverse coordinate for negative deck indices.} For $k=-j$, $j\geq1$, we have: $v=\alpha^{-j}w$, $dv=\alpha^{-j}dw$. In particular, $\mathcal{H}_{-j,r}(p)=\emptyset$ whenever $|w(p)|>r|\alpha|^j$. Put $\rho_j:=r|\alpha|^j$. We claim that, on each of the chosen coordinate polydiscs $Q$, there exists a constant $C>0$ such that:
    \[
    \int_{Q\cap\{|w|\leq\rho_j\}}|dw|^2\,d\lambda\leq C\rho_j^2.
    \]
    In a chart of Type I, we have $w=y$, so the claim follows immediately by integrating over the disc $|y|\leq\rho_j$. The same argument applies to charts of Type III. In a chart of Type II, we have $w=xy$, and hence: $\displaystyle|dw|^2=|x|^2+|y|^2$. Let $M>0$ be a common upper bound for the absolute values of the local coordinates. For fixed $y\neq0$, we have: $\displaystyle\int_{\{|x|\leq M,\,|xy|\leq\rho_j\}}|y|^2\,dA(x)\leq\pi\rho_j^2$. Integrating with respect to $y$ gives: $\displaystyle\int_{Q\cap\{|xy|\leq\rho_j\}}|y|^2\,d\lambda\leq C\rho_j^2$. Interchanging $x$ and $y$, we similarly obtain: $\displaystyle\int_{Q\cap\{|xy|\leq\rho_j\}}|x|^2\,d\lambda\leq C\rho_j^2$. This proves the claim. Consequently: $\displaystyle\int_{Q\cap\{|w|\leq\rho_j\}}|\alpha|^{-2j}|dw|^2\,d\lambda\leq C|\alpha|^{-2j}\rho_j^2=Cr^2$. Taking into account the estimate $\#\mathcal{H}_{-j,r}(p)\leq Cr^2$, we obtain: $\displaystyle\int_Q\sum_{H\in\mathcal{H}_{-j,r}(p)}|dv|^2\,d\lambda(p)\leq Cr^4$. By Lemma~\ref{8}, only negative deck indices satisfying $j\leq Cr$ can contribute. Summing over these indices and over the finitely many coordinate polydiscs gives: $\displaystyle E_v^-(r)\leq Cr^4\sum_{j=1}^{\lfloor Cr\rfloor}1\leq C'r^5$, where $E_v^-(r)$ denotes the total contribution of the second inverse coordinate associated with the negative deck indices. Combining the four energy estimates established above, we obtain for all $r\gg1$:
    \[
    E_{\omega,f}(r)\leq C\bigl(E_u^+(r)+E_u^-(r)+E_v^+(r)+E_v^-(r)\bigr)\leq C'(r^4+r^4+r^2+r^5)\leq C''r^5
    \]
    \noindent\textit{Step 9. Subexponential growth.} We have: $\displaystyle i\partial\bar\partial T=f^*(i\partial\bar\partial\omega)=0$. Consider the compactly supported function $\varphi_r:=(r^2-\beta)_+$. In the sense of distributions, we have: $\displaystyle i\partial\bar\partial\varphi_r=-\mathbf{1}_{\B_r}\,i\partial\bar\partial\beta+\delta(\beta-r^2)i\partial\beta\wedge\bar\partial\beta.$ Since $i\partial\bar\partial T=0$, integration by parts yields: $\displaystyle 0=\int_{\C^2}T\wedge i\partial\bar\partial\varphi_r=-\int_{\B_r}T\wedge i\partial\bar\partial\beta+\int_{\C^2}\delta(\beta-r^2)T\wedge i\partial\beta\wedge\bar\partial\beta$. Consequently: $\displaystyle E_{\omega,f}(r)=\int_{\C^2}\delta(\beta-r^2)T\wedge i\partial\beta\wedge\bar\partial\beta$. On the regular locus of $f$, the standard Hermitian linear-algebra identity gives: $\displaystyle T\wedge i\partial\beta\wedge\bar\partial\beta=\frac12|d\beta|_T^2\frac{T^2}{2}$, where the norm is taken with respect to the Riemannian metric associated with $T$. Applying the coarea formula on the regular locus of $f$, we obtain:
    \[
    E_{\omega,f}(r)=\frac12\int_{\C^2}\delta(\beta-r^2)|d\beta|_T^2\frac{T^2}{2}=\frac12\int_{\Sp_r}|d\beta|_T\,d\sigma_T=\frac12I_{\omega,f}(r).
    \]
    The critical locus $\{u=0\}$ of $f$ causes no difficulty in this computation. Indeed, its intersection with $\Sp_r$ has real dimension one and hence has hypersurface measure zero. Moreover, the differential-form expression $T\wedge i\partial\beta\wedge\bar\partial\beta$ extends smoothly across the critical locus. It follows from the energy estimate established above that: $\displaystyle I_{\omega,f}(r)=2E_{\omega,f}(r)\leq C_2r^5$, $\forall r\gg1$. Since we have already proved that $V_{\omega,f}(r)\geq c_1r^4$, we have: $\displaystyle I_{\omega,f}(r)\leq\frac{C_2}{c_1}rV_{\omega,f}(r)$, $\forall r\gg1$. Thus condition~(\textit{i}) holds. The volume estimates established in Step~1 yields condition~(\textit{ii}). We have therefore constructed a non-degenerate holomorphic map $f:\C^2\longrightarrow S$ with subexponential growth. Hence $S$ is not $2$-cyclically hyperbolic.
    \end{proof}
    \textbf{Inoue--Hirzebruch surfaces.} Let $X$ be an Inoue--Hirzebruch surface, let $D\subset X$ be the union of its rational curves, and let $\pi:\widetilde{X}\longrightarrow X$ be the universal covering. Set $\widetilde{D}:=\pi^{-1}(D)$. By the description of the universal covering of an Inoue--Hirzebruch surface in \cite[Section~4]{forstneric2014holomorphic}, based on \cite[Proof of Theorem~2.16]{dloussky2006structure} and \cite[pp.~400--401]{teleman1996toward}, the complement $\widetilde{X}\setminus\widetilde{D}$ is identified, through the map $(\zeta_1,\zeta_2)\mapsto(e^{\zeta_1},e^{\zeta_2})$, with the image of the half-space:
    \[
    \left\{(\zeta_1,\zeta_2)\in\C^2:-d\Re\zeta_1+c\Re\zeta_2<0\right\},
    \]
    where $d<0<c$. In particular, the function $\varphi=-d\log|z_1|+c\log|z_2|$ is a well-defined, nonconstant negative pluriharmonic function on $\widetilde{X}\setminus\widetilde{D}$. Moreover, as observed in \cite[Section~4]{forstneric2014holomorphic}, it extends across $\widetilde{D}$ to a negative plurisubharmonic function on all of $\widetilde{X}$. The following general criterion will allow us to establish the desired hyperbolicity property without repeating the same argument for each class of surfaces:
    \begin{lem}
    Let $X$ be a compact complex surface, let $\pi:\widetilde{X}\longrightarrow X$ be a covering, and suppose that there exists a negative plurisubharmonic function $\varphi:\widetilde{X}\longrightarrow[-\infty,0)$ whose polar set $Z:=\{\varphi=-\infty\}$ is a proper analytic subset of $\widetilde{X}$. Assume moreover that $\widetilde{X}\setminus Z$ is connected and that $\varphi$ is nonconstant and pluriharmonic on $\widetilde{X}\setminus Z$. Then there is no non-degenerate holomorphic map $f:\C^2\longrightarrow X$. \label{11}
    \end{lem}
    \begin{proof}
    Suppose, to the contrary, that there exists a non-degenerate holomorphic map $f:\C^2\longrightarrow X$. Since $\C^2$ is simply connected, $f$ lifts to a holomorphic map $\widetilde{f}:\C^2\longrightarrow\widetilde{X}$. The composition $u:=\varphi\circ\widetilde{f}$ is a negative plurisubharmonic function on $\C^2$, unless it is identically equal to $-\infty$. The latter possibility would imply $\widetilde{f}(\C^2)\subset Z$, which is impossible because $Z$ is a proper analytic subset and $\widetilde{f}$ has rank $2$ at some point. Thus $u$ is a genuine plurisubharmonic function bounded above on $\C^2$, and the Liouville theorem for plurisubharmonic functions implies that $u$ is constant. Choose $p\in\C^2$ such that $\operatorname{rank}_\C(d_p\widetilde{f})=2$. By the holomorphic inverse function theorem, there exist neighbourhoods $U$ of $p$ and $V$ of $\widetilde{f}(p)$ such that $\widetilde{f}|_U:U\longrightarrow V$ is biholomorphic. Since $Z$ is a proper analytic subset, $V\setminus Z$ is a nonempty open subset of $\widetilde{X}\setminus Z$. As $u$ is constant on $U$, it follows that $\varphi$ is constant on $V\setminus Z$. Since $\varphi$ is pluriharmonic on the connected manifold $\widetilde{X}\setminus Z$, the unique continuation principle implies that it is constant throughout $\widetilde{X}\setminus Z$. This contradicts the nonconstancy hypothesis on $\varphi$. Hence, no such map $f$ exists.
    \end{proof}
    For an Inoue--Hirzebruch surface, the function constructed above satisfies the hypotheses of Lemma~\ref{11}: its polar set is precisely $\widetilde{D}$, which is a divisor, and the connectedness of $\widetilde{X}\setminus\widetilde{D}$ follows from its description as the image of a connected half-space. We therefore obtain the following.
    \begin{prop}
    Every Inoue--Hirzebruch surface is $2$-cyclically hyperbolic. \label{10}
    \end{prop}
    \begin{proof}
    The conclusion follows immediately from Lemma~\ref{11}, applied to the negative plurisubharmonic extension of $\varphi$ constructed above.
    \end{proof}
    \textbf{Intermediate Kato surfaces.} The same criterion applies to intermediate Kato surfaces. Indeed, a fundamental result of Dloussky--Oeljeklaus asserts that every intermediate Kato surface admits a Green function \cite[Section~§.2]{dloussky1999vector}. More precisely, if $X$ is an intermediate Kato surface, its universal covering $\widetilde{X}$ admits a negative plurisubharmonic Green function whose polar set is a nonempty divisor and which is pluriharmonic away from that divisor. The complement of the polar divisor is connected, and the Green function is nonconstant on this complement by upper semicontinuity and the nonemptiness of its polar set. Thus, all the hypotheses of Lemma~\ref{11} are satisfied, yielding the following result.
    \begin{prop}
    Every intermediate Kato surface is $2$-cyclically hyperbolic.
    \end{prop}
    \begin{proof}
    Apply Lemma~\ref{11} to the Green function on $\widetilde{X}$.
    \end{proof}
    \end{enumerate}
    \end{enumerate}
    \item We now turn to examples of compact complex threefolds, where we consider several rather different classes of manifolds. Our aim is to determine, whenever possible, which of the notions of $p$-cyclic hyperbolicity introduced above these examples satisfy.
    \begin{enumerate}
        \item \textbf{The connected sums of $\Sp^3\times\Sp^3$.} For every $k\geq2$, the smooth manifold $X_k:=\#_k(\Sp^3\times\Sp^3)$ admits a complex structure $J_k$ with holomorphically trivial canonical bundle, constructed by P. Lu and G. Tian \cite{lu1996complex}, building on the work of R. Friedman on conifold transitions and threefolds with trivial canonical bundle \cite{friedman1986simultaneous,friedman1991threefolds}. These complex structures are obtained by smoothing singular threefolds with ordinary double points arising from the contraction of pairwise disjoint smooth rational curves with normal bundle $\mathcal{O}_{\CP^1}(-1)^{\oplus2}$. The resulting complex manifolds $(X_k,J_k)$ are simply connected Calabi--Yau threefolds satisfying $b_2(X_k)=b_4(X_k)=0$ and $K_{(X_k,J_k)}\simeq\mathcal{O}_{(X_k,J_k)}$. In particular, they are non-K\"ahler, since the vanishing of the second Betti number precludes the existence of a K\"ahler metric. J. Fu, J. Li and S.-T. Yau proved the existence of balanced metrics on sufficiently small conifold smoothings of compact K\"ahler Calabi--Yau threefolds, thereby establishing, in particular, the existence of balanced metrics on the complex manifolds constructed by Lu and Tian \cite{fu2012balanced}. These manifolds were subsequently identified by D. Popovici as examples of degenerate balanced manifolds \cite[Proposition~5.4]{popovici2015aeppli}. Moreover, $(X_k,J_k)$ is balanced hyperbolic with respect to every balanced metric it admits. Indeed, if $\omega$ is such a metric, then $d\omega^2=0$, and the vanishing of $H^4_{\mathrm{dR}}(X_k,\R)$ implies that $\omega^2$ is exact. Since $X_k$ is simply connected and compact, its universal cover coincides with $X_k$ itself, and every smooth primitive of $\omega^2$ is bounded. It follows from \cite[Theorem~2.8]{marouani2023balanced} that $(X_k,J_k)$ is divisorially hyperbolic, or, equivalently in complex dimension three, $2$-cyclically hyperbolic.
        
        The question of Kobayashi hyperbolicity is more subtle. Although the rational curves contracted in a conifold transition disappear in the smoothing, other rational curves may persist. In Appendix~\ref{app:connected-sums}, we study this phenomenon in the conifold-transition constructions of J. Xu and R. Friedman. More precisely, we establish the existence of Kobayashi non-hyperbolic complex structures with $K_{X_k}\simeq\mathcal{O}_{X_k}$ on the smooth manifolds $X_k$ for: $k\in\{70,85,88,92,97\}\cup\{k\in\N:k\geq103\}$. For $k=70$, the relevant rational curves arise from the four natural projections of the tetra-quadric in $(\CP^1)^4$, while for $k\in\{85,88,92,97\}$ they are obtained from families of lines contained in the fibers of certain toric projective bundles appearing in Xu's constructions \cite{xu2012new,xu2013conifold}. The essential point is to exhibit, on the initial Calabi--Yau threefold, a smooth rational curve $C$ disjoint from all the curves being contracted and satisfying $N_{C/Y}\simeq\mathcal{O}_{\CP^1}(-1)^{\oplus2}$, where $Y$ denotes the initial threefold. Since $H^1(C,N_{C/Y})=0$, Kodaira's stability theorem ensures the persistence of $C$ under sufficiently small smoothings of the contracted threefold. For $k\geq103$, the same argument applies to Friedman's construction starting from a smooth quintic threefold containing infinitely many pairwise disjoint smooth rational curves with normal bundle $\mathcal{O}_{\CP^1}(-1)^{\oplus2}$, only finitely many of which are contracted. We refer to Appendix~\ref{app:connected-sums} for the enumerative and deformation-theoretic details. We emphasize that these constructions establish the existence of Kobayashi non-hyperbolic complex structures on the indicated smooth manifolds $X_k$, rather than the non-Kobayashi hyperbolicity of the particular complex structures $J_k$ constructed by Lu and Tian. Nevertheless, since the former complex structures are also obtained by conifold transitions, their sufficiently small smoothings admit balanced metrics by \cite{fu2012balanced} and are therefore $2$-cyclically hyperbolic by the preceding argument.
        
        Finally, the complex manifolds $(X_k,J_k)$ are particularly interesting in connection with the study of $3$-cyclic hyperbolicity. Fix $k\geq2$ and a complex structure $J_k$ obtained as above. If $(X_k,J_k)$ is $3$-cyclically hyperbolic, then it provides an example of a Calabi--Yau threefold which is $3$-cyclically hyperbolic but not Calabi--Yau hyperbolic. Indeed, its fundamental group is trivial, hence amenable, whereas Calabi--Yau hyperbolicity is characterized by the non-amenability of the fundamental group \cite[Proposition~3.10]{khelifati2026calabi}. On the other hand, if $(X_k,J_k)$ is not $3$-cyclically hyperbolic, then it provides a counterexample to the monotonicity conjecture formulated in \cite[Problem~2]{khelifati2026deformations}, since it is already known to be $2$-cyclically hyperbolic.
        \item \textbf{Complex structures on $\Sp^6$.} The long-standing Hopf problem concerning the existence of an integrable complex structure on the six-sphere (see \cite{agricola2018history} for a historical account) received a positive solution in 2026 through a construction developed by Claude under the direction of L. Alp\"oge \cite{alpoege2026modular}. A self-contained geometric proof of this construction was subsequently given by P. Engel \cite{engel2026complexs6}. Further families of complex structures on $\Sp^6$ have since been constructed by J. Viaclovsky \cite{viaclovsky2026twoparameter,viaclovsky2026combs,viaclovsky2026logarithmic}. The geometric feature of these constructions relevant to our discussion is the existence of compact complex threefolds $X$, diffeomorphic to $\Sp^6$, admitting a surjective holomorphic map $\pi:X\longrightarrow\CP^1$ whose general fiber is a complex $2$-torus. Let $\T=\pi^{-1}(t)$ be a smooth torus fiber, let $q:\C^2\longrightarrow\T$ be its universal covering map, and denote by $\iota:\T\hookrightarrow X$ the inclusion. Consider the holomorphic map $f:=\iota\circ q:\C^2\longrightarrow X$. Since $\iota$ is an embedding and $q$ is a local biholomorphism, $f$ is non-degenerate everywhere. In particular, its restriction to any complex line in $\C^2$ yields a non-constant entire curve in $X$, so that $X$ is not Kobayashi hyperbolic. 
        
        We now verify that $f$ has subexponential growth. Let $\omega$ be a Hermitian metric on $X$. By compactness of $\T$, the induced Hermitian metric $\iota^*\omega$ is uniformly equivalent to a flat Hermitian metric on $\T$. Consequently, its pullback $f^*\omega=q^*\iota^*\omega$ is uniformly equivalent to the Euclidean metric on $\C^2$. Denoting by $h$ the Hermitian matrix of $f^*\omega$, there exist constants $c,C>0$ such that $cI_2\leq h\leq CI_2$. In particular, there exist constants $c_1,C_1>0$ such that: $\displaystyle c_1r^4\leq V_{\omega,f}(r)\leq C_1r^4$, $\forall r>0$. Thus condition~(\textit{ii}) holds. Moreover, since $\operatorname{cof}(h)\leq CI_2$, the cofactor formula established above yields: $\displaystyle I_{\omega,f}(r)=2r\int_{\Sp_r}\operatorname{cof}(h)(\nu,\nu)\,dS_{\mathrm{eucl}}\leq 4\pi^2Cr^4$. Combining this estimate with the lower bound for $V_{\omega,f}(r)$, we obtain $I_{\omega,f}(r)\leq C_2rV_{\omega,f}(r)$ for some constant $C_2>0$ and every $r\geq1$. Hence condition~(\textit{i}) also holds. Consequently, every complex structure on $\Sp^6$ admitting a smooth complex $2$-torus as a fiber of a holomorphic fibration is neither Kobayashi hyperbolic nor $2$-cyclically hyperbolic.
        
        The question of $3$-cyclic hyperbolicity remains more delicate. Every member of the original admissible period family is an Oka manifold, as proved independently by Z. Chen \cite{chen2026conditional} and by Y.-H. Du, B. Guo, Y. Kusakabe and S.-Y. Xie \cite{du2026oka}. In particular, these manifolds admit holomorphic maps from $\C^3$ which are non-degenerate at some point. However, the Oka property does not provide the quantitative estimates required by the two conditions of subexponential growth. To the best of our knowledge, the question of whether these complex structures on $\Sp^6$ are $3$-cyclically hyperbolic remains open.
        \item \textbf{Compact quotients of $\mathrm{SL}_2(\C)$.} Let $X=\mathrm{SL}_2(\C)/\Gamma$ be a compact quotient, where $\Gamma\subset\mathrm{SL}_2(\C)$ is a cocompact lattice. Since $\mathrm{SL}_2(\C)$ is a complex Lie group, $X$ is complex parallelizable. In particular, it is Kobayashi non-hyperbolic: complex parallelizable manifolds admit non-constant entire curves, obtained by projecting complex one-parameter subgroups of the covering Lie group. More is known in this particular case. Every compact quotient of $\mathrm{SL}_2(\C)$ contains an elliptic curve \cite{huckleberry1998complex}, while a recent result of Y. Lin and V. Marković shows that every such quotient contains a holomorphic curve of genus at least $2$ \cite{lin2026holomorphic}. 
        
        These quotients are also examples of \textit{Yachou manifolds}, i.e. compact quotients $G/\Gamma$ of a semisimple complex Lie group $G$ by a cocompact lattice $\Gamma$. A. Yachou proved that every left-invariant Hermitian metric on $G$ induces a degenerate balanced metric on the quotient \cite[Proposition 18]{yachou1998varietes}. Hence compact quotients of $\mathrm{SL}_2(\C)$ are degenerate balanced. Since every degenerate balanced compact complex manifold is balanced hyperbolic and therefore divisorially hyperbolic \cite[Theorem 2.8]{marouani2023balanced}, $X$ is divisorially hyperbolic.
        
        Finally, $X$ is $3$-cyclically hyperbolic. Indeed, $X$ is a Calabi--Yau hyperbolic manifold, and hence $3$-cyclically hyperbolic by \cite[Theorem 3.23]{khelifati2026calabi}. 
        \item \textbf{The Iwasawa manifold.} Let $G$ be the complex Heisenberg group
        \[
        G=\left\{\begin{pmatrix}1&z_1&z_3\\0&1&z_2\\0&0&1
        \end{pmatrix}:\ z_1,z_2,z_3\in\C\right\}\simeq\C^3,
        \]
        with group law $(\zeta_1,\zeta_2,\zeta_3)\cdot(z_1,z_2,z_3)=(\zeta_1+z_1,\zeta_2+z_2,\zeta_3+z_3+\zeta_1z_2)$, and let $\Gamma=\left\{(z_1,z_2,z_3)\in G:\ z_1,z_2,z_3\in\Z[i]\right\}$ be the standard cocompact lattice. The quotient $I:=G/\Gamma$ is the \textit{Iwasawa manifold}. In the standard coordinates $(z_1,z_2,z_3)$ on $G\simeq\C^3$, $\alpha_1=dz_1$, $\alpha_2=dz_2$, and $\alpha_3=dz_3-z_1\,dz_2$ form an invariant holomorphic coframe, with $d\alpha_1=d\alpha_2=0$ and $d\alpha_3=-\alpha_1\wedge\alpha_2$ (see \cite{nakamura1975complex}). Since $I$ is complex parallelizable, $I$ is Kobayashi non-hyperbolic.

        S. Marouani and D. Popovici proved that $I$ is not divisorially hyperbolic
        \cite[Example (b), pp.~1842--1843]{marouani2023balanced}. We finally consider $3$-cyclic hyperbolicity. Let:
        \[
        \omega_0=\dfrac{i}{2}\left(\alpha_1\wedge\overline{\alpha}_1+\alpha_2\wedge\overline{\alpha}_2+\alpha_3\wedge\overline{\alpha}_3\right).
        \]
        Define $F:\C^3\longrightarrow G$ by $F(u,v,w)=(u^2,v^2,w^4)$. Then $F^*\alpha_1=2u\,du$, and $F^*\alpha_2=2v\,dv$, while $F^*\alpha_3=4w^3\,dw-2u^2v\,dv$. Let $f=\pi\circ F$, then the Hermitian matrix of $f^*\omega_0$ with respect to $(du,dv,dw)$ is:
        \[
        h=
        \begin{pmatrix}
        4|u|^2&0&0\\
        0&4|v|^2(1+|u|^4)&-8u^2v\overline w^{\,3}\\
        0&-8\overline u^{\,2}\overline v w^3&16|w|^6
        \end{pmatrix},\qquad \det h=256|u|^2|v|^2|w|^6.
        \]
        By the Dirichlet integral formula:
        \[
        V_{\omega_0,f}(r)=256\int_{\B_r}|u|^2|v|^2|w|^6\,dV_{\R^6}=\frac{4\pi^3}{105}r^{16}.
        \]
        Thus condition (\textit{ii}) holds. For condition (\textit{i}), we have:
        \[
        \operatorname{cof}(h)=
        \begin{pmatrix}
        64|v|^2|w|^6&0&0\\
        0&64|u|^2|w|^6&
        32|u|^2u^2v\overline w^{\,3}\\
        0&32|u|^2\overline u^{\,2}\overline v w^3&
        16|u|^2|v|^2(1+|u|^4)
        \end{pmatrix}.
        \]
        On $\Sp_r$, each coefficient of $\operatorname{cof}(h)$ is bounded by a constant multiple of $r^8$. Hence, for the Euclidean unit normal $\nu=\dfrac{(u,v,w)}{r}$, $\operatorname{cof}(h)(\nu,\nu)=O(r^8)$. Since $\operatorname{A}(\Sp_r)\sim r^5$, then: $I_{\omega_0,f}(r)=O(r^{14})$. Hence condition (\textit{i}) holds. Finally, $\det dF=16uvw^3$, so $f$ is non-degenerate wherever $uvw\neq0$. Thus, $I$ is not $3$-cyclically hyperbolic.
        \item \textbf{The Nakamura manifold.} Let $N=G/\Gamma$ be the standard \textit{Nakamura manifold}, where $G\simeq\C^3$ is the simply connected complex solvable Lie group underlying the construction. In the global holomorphic coordinates $(w_1,w_2,w_3)$ on $G$, consider the left-invariant holomorphic coframe: $\eta_1=dw_1$, $\eta_2=e^{-w_1}dw_2$, $\eta_3=e^{w_1}dw_3$. We endow $N$ with the Hermitian metric $\omega$ induced by:
        \[
        \widetilde{\omega}=\frac{i}{2}\left(\eta_1\wedge\overline{\eta_1}+\eta_2\wedge\overline{\eta_2}+\eta_3\wedge\overline{\eta_3}\right).
        \]
        Since $N$ is complex parallelizable, it is Kobayashi non-hyperbolic. Moreover, S. Marouani and D. Popovici proved that the Nakamura manifold is not divisorially hyperbolic; see \cite[Example (b), pp.~1843--1844]{marouani2023balanced}. The question of whether $N$ is $3$-cyclically hyperbolic appears to be more subtle and, to our knowledge, remains open. We investigate below what the subexponential-growth conditions would impose on a hypothetical non-degenerate holomorphic map $f:\C^3\longrightarrow N$. Let $\pi:\C^3\longrightarrow N$ be the universal covering map and let $F=(F_1,F_2,F_3):\C^3\longrightarrow\C^3$ be a holomorphic lift of $f$, so that $f=\pi\circ F$. If $f$ is non-degenerate, then $\det J_F$ is not identically zero, where $J_F$ denotes the complex Jacobian matrix of $F$. Pulling back the invariant coframe by $F$ gives: $\Theta_1=dF_1$, $\Theta_2=e^{-F_1}dF_2$, $\Theta_3=e^{F_1}dF_3$. Thus, if $A_F$ denotes the matrix whose rows are the coefficients of the $\Theta_j$ with respect to the standard coframe on $\C^3$, then: $A_F=\operatorname{diag}(1,e^{-F_1},e^{F_1})J_F$, and consequently $\det A_F=\det J_F$. In particular, the volume form of the pullback metric is, up to a fixed dimensional constant: $f^*\omega^3=c_0|\det J_F|^2\,dV_{\mathrm{eucl}}$. Hence: $\displaystyle V_{\omega,f}(r)=c_0\int_{\B_r}|\det J_F|^2\,dV_{\mathrm{eucl}}$. Set: $u=F_1$, $P=e^{-F_1}F_2$, $Q=e^{F_1}F_3$, and write $H=(u,P,Q)$. Then, we write $F=(u,e^uP,e^{-u}Q)$. The change of variables $(u,P,Q)\longmapsto F$ has Jacobian determinant equal to $1$, and therefore $\det J_H=\det J_F$. We shall denote this common determinant by $D$, so that $D=\det J_H\not\equiv0$. Moreover, $\Theta_1=du$, $\Theta_2=dP+Pdu$, and $\Theta_3=dQ-Qdu$. The corresponding structure equations are: $d\Theta_1=0$, $d\Theta_2=-\Theta_1\wedge\Theta_2$, $d\Theta_3=\Theta_1\wedge\Theta_3$. If $A$ denotes the matrix of these three forms with respect to the standard coframe on $\C^3$, then:
        \[
        A=\begin{pmatrix}
        1&0&0\\
        P&1&0\\
        -Q&0&1
        \end{pmatrix}J_H,\qquad \det A=D.
        \]
        Consider the three entire holomorphic vector fields:
        \[
        W_0=\operatorname{adj}(J_H)\begin{pmatrix}
        1\\-P\\Q
        \end{pmatrix},\qquad W_P=\operatorname{adj}(J_H)\begin{pmatrix}
        0\\1\\0
        \end{pmatrix},\qquad W_Q=\operatorname{adj}(J_H)\begin{pmatrix}
        0\\0\\1
        \end{pmatrix}.
        \]
        They are entire even on the zero set of $D$. By the defining property of the adjugate, they satisfy: $W_0(u)=D$, $W_0(P)=-DP$, $W_0(Q)=DQ$, and: $W_P(u)=0$, $W_P(P)=D$, $W_P(Q)=0$, while: $W_Q(u)=0$, $W_Q(P)=0$, $W_Q(Q)=D$. These three vector fields are precisely the columns of $\operatorname{adj}(A)$. For an entire holomorphic vector field $W=(W_1,W_2,W_3)$ on $\C^3$, let: $N_W(z)=\sum_{j=1}^3\overline{z_j}W_j(z)$. We write $N_0=N_{W_0}$, $N_P=N_{W_P}$ and $N_Q=N_{W_Q}$. The condition (\textit{i}) in Definition~\ref{1} can then be rewritten, up to a fixed dimensional constant, as:
        \[
        \int_{\Sp_r}\left(|N_0|^2+|N_P|^2+|N_Q|^2\right)\,dS_{\mathrm{eucl}}\leq Cr^2\int_{\B_r}|D|^2\,dV_{\mathrm{eucl}}.
        \]
        Thus the problem reduces to controlling the radial contractions of these three entire vector fields by the $L^2$-growth of the Jacobian determinant. We first observe that polynomial growth of such a radial contraction forces the corresponding vector field to be polynomial. Indeed, let $W$ be an entire holomorphic vector field on $\C^3$, and write $W=\sum_{k\geq0}W^{(k)}$ as the locally uniformly convergent sum of its homogeneous components. Accordingly, we have $N_W(z)=\sum_{k\geq0}N_k(z)=\sum_{k\geq0}\sum_{j=1}^3\overline{z_j}W_j^{(k)}(z)$. The circle action $z\longmapsto e^{i\theta}z$ gives $N_k(e^{i\theta}z)=e^{i(k-1)\theta}N_k(z)$, so the functions $N_k$ are mutually orthogonal in $L^2(\Sp_r)$ for distinct values of $k$. Moreover, if $W^{(k)}\not\equiv0$, then $N_k\not\equiv0$, and homogeneity gives $\displaystyle\int_{\Sp_r}|N_k|^2\,dS_{\mathrm{eucl}}=c_kr^{2k+7}$ for some $c_k>0$. Consequently, if $\displaystyle\int_{\Sp_r}|N_W|^2\,dS_{\mathrm{eucl}}=O(r^M)$ for some finite $M$, then $W$ must be polynomial. More precisely, if $M\geq7$, then $\displaystyle\deg W\leq\left\lfloor\frac{M-7}{2}\right\rfloor$, whereas if $M<7$, then $W\equiv0$. This immediately rules out the case in which the auxiliary Jacobian determinant is constant. Indeed, if $D\equiv c\neq0$, then $\int_{\B_r}|D|^2\,dV_{\mathrm{eucl}}=c_0r^6$ for a constant $c_0>0$. The first subexponential-growth condition therefore gives:
        \[
        \int_{\Sp_r}|N_\ell|^2\,dS_{\mathrm{eucl}}=O(r^8)
        \]
        for each $\ell\in{0,P,Q}$. The preceding observation implies that $W_0,W_P,W_Q$ are constant. Hence $\operatorname{adj}(A)$ is constant. Since $\operatorname{adj}(\operatorname{adj}(A))=(\det A)A$ in dimension three, and $\det A=D\neq0$, it follows that $A$ is constant. Therefore the forms $\Theta_1,\Theta_2,\Theta_3$ are all closed, contradicting $d\Theta_2=-\Theta_1\wedge\Theta_2$, and $d\Theta_3=\Theta_1\wedge\Theta_3$, since $\Theta_1\wedge\Theta_2$ and $\Theta_1\wedge\Theta_3$ are nowhere vanishing. Thus no non-degenerate map with constant Jacobian determinant can satisfy the first subexponential-growth condition. The same argument rules out polynomial auxiliary maps. Suppose that $H=(u,P,Q)$ is polynomial and $D=\det J_H\not\equiv0$. If $m=\deg D$, then:
        \[
        \int_{\B_r}|D|^2\,dV_{\mathrm{eucl}}=c_Dr^{2m+6}+o(r^{2m+6})
        \]
        for some $c_D>0$. The first subexponential-growth condition consequently gives: $\int_{\Sp_r}|N_\ell|^2\,dS_{\mathrm{eucl}}=O(r^{2m+8})$, $\ell\in\{0,P,Q\}$, hence: $\deg W_0,\deg W_P,\deg W_Q\leq m$. Since $D\not\equiv0$, the identity $W_P(P)=D$ shows that $P$ is non-constant. Now let $p=\deg P\geq1$. The identity $W_0(P)=-DP$ gives: $\deg W_0(P)\leq m+p-1$, while $\deg(DP)=m+p$, which is impossible. Hence no polynomial auxiliary map $H$ can satisfy the first subexponential-growth condition. Notice that for polynomial $D$, the second condition is automatically satisfied because the volume has polynomial growth; thus polynomial maps cannot satisfy the two conditions simultaneously. For comparison, consider the basic exponential family $F(z)=\bigl(z_1,e^{z_1}z_2,e^{-z_1}z_3\bigr)$. Here $H(z)=(z_1,z_2,z_3)$ and $D=1$, so the volume has polynomial growth and condition~(\textit{ii}) is satisfied. The pulled-back coframe is: $dz_1$, $dz_2+z_2\,dz_1$, $dz_3-z_3\,dz_1$. However, one of the radial contractions is: $\displaystyle N_0(z)=\overline{z_1}-|z_2|^2+|z_3|^2$. Its quadratic component is non-zero, and the orthogonality of the homogeneous components gives $\displaystyle\int_{\Sp_r}|N_0|^2\,dS_{\mathrm{eucl}}=c_1r^9+c_2r^7$, for some $c_1>0$ and $c_2\geq0$. Since the boundary integral in the original formulation contains an additional factor $2/r$, its growth is of order $r^8$. On the other hand, the first subexponential-growth condition would require this boundary integral to be $O(r^7)$ because $V_{\omega,f}(r)=c_3r^6$ for some $c_3>0$. Thus this explicit exponential family does not satisfy the first condition. We finally examine what the second subexponential-growth condition imposes in the general case. Set $\displaystyle\mathcal{F}(b)=\int_0^bV_{\omega,f}(t)\,dt$. Since $V_{\omega,f}$ is non-decreasing and positive for all sufficiently large $r$, the condition~(\textit{ii}) is equivalent to the existence of a sequence $b_\nu\to+\infty$ such that $\log\mathcal{F}(b_\nu)=o(b_\nu)$. By the monotonicity of $V_{\omega,f}$, we have: $\displaystyle V_{\omega,f}(b_\nu-1)\leq\int_{b_\nu-1}^{b_\nu}V_{\omega,f}(t)\,dt\leq\mathcal{F}(b_\nu)$. Putting $r_\nu=b_\nu-1$, we therefore obtain: $\displaystyle\log\left(\int_{\B_{r_\nu}}|D|^2\,dV_{\mathrm{eucl}}\right)=o(r_\nu)$. Combining this with the first subexponential-growth condition, we conclude that: $\displaystyle\int_{\Sp_{r_\nu}}\left(|N_0|^2+|N_P|^2+|N_Q|^2\right)\,dS_{\mathrm{eucl}}=e^{o(r_\nu)}$. It is important to note that this estimate is obtained only along a sequence of radii; the second condition does not, in general, imply the corresponding estimate for every sufficiently large radius. These arguments impose restrictions on a hypothetical witness for the failure of $3$-cyclic hyperbolicity. They do not, however, exclude arbitrary non-degenerate entire auxiliary maps. Thus the $3$-cyclic hyperbolicity of the Nakamura manifold remains open. Equivalently, the remaining problem is to determine whether there exists an entire map $H=(u,P,Q):\C^3\longrightarrow\C^3$, $D=\det J_H\not\equiv0$, for which the radial contractions of the three cofactor vector fields: $W_0$, $W_P$, and $W_Q$ satisfy:
        \[
        \begin{cases}
        \displaystyle\int_{\Sp_r}\left(|N_0|^2+|N_P|^2+|N_Q|^2\right)\,dS_{\mathrm{eucl}}\leq Cr^2\int_{\B_r}|D|^2\,dV_{\mathrm{eucl}} \\
        \displaystyle\liminf_{b\to+\infty}\frac1b\log\left(\int_0^b\int_{\B_t}|D|^2\,dV_{\mathrm{eucl}}\,dt\right)=0.
        \end{cases}
        \]
        The identities satisfied by $W_0,W_P,W_Q$ above are automatic consequences of their definition. Thus the remaining difficulty lies entirely in the simultaneous growth constraints on these cofactor vector fields and on the Jacobian determinant $D$.
        \end{enumerate}
    \item \textbf{Complex tori.} Let $\T^n=\C^n/\Lambda$ be a complex torus, and let $\omega$ be the flat Hermitian metric induced by the standard Hermitian metric on $\C^n$. We claim that $\T^n$ is not $p$-cyclically hyperbolic for any $1\leq p\leq n$. Fix $p\in\{1,\ldots,n\}$ and consider the holomorphic map $f:\C^p\longrightarrow\T^n$, $f(z_1,\ldots,z_p)=\pi(z_1,\ldots,z_p,0,\ldots,0)$, where $\pi:\C^n\longrightarrow\T^n$ is the universal covering map. Since $df$ has rank $p$ everywhere, $f$ is non-degenerate. Moreover, $f^*\omega$ is the standard Euclidean Hermitian metric on $\C^p$. In particular, if $\beta(z)=|z|^2$, then $|d\beta|_{f^*\omega}=2r$ on $\Sp_r$, while $d\sigma_{\omega,f,r}$ is the standard Euclidean hypersurface measure on $\Sp_r$. Hence: $\displaystyle I_{\omega,f}(r)=\int_{\Sp_r}|d\beta|_{f^*\omega}\,d\sigma_{\omega,f,r}=2r\,\operatorname{Vol}_{2p-1}(\Sp_r)=c_pr^{2p}$ for some constant $c_p>0$. On the other hand: $\displaystyle V_{\omega,f}(r)=\int_{\B_r}\frac{f^*\omega^p}{p!}=c'_pr^{2p}$ for some constant $c'_p>0$. Therefore, $f$ has subexponential growth. Since $f$ is non-degenerate, $\T^n$ is not $p$-cyclically hyperbolic for any $1\leq p\leq n$.
    \item \textbf{Projective spaces.} A natural candidate to test $p$-cyclic hyperbolicity of $\CP^n$ is the linear embedding $j:\C^p\longrightarrow\CP^n$, $j(z)=[1:z_1:\cdots:z_p:0:\cdots:0]$. It extends to a linear embedding $\CP^p\xhookrightarrow{\quad}\CP^n$. We first show that such an extension prevents the map from satisfying condition~(\textit{i}). More precisely, the following proposition gives a general obstruction for holomorphic maps $\C^p\longrightarrow X$ which extend non-degenerately across the hyperplane at infinity.
    \begin{prop}
    Let $(X,\omega)$ be a compact Hermitian manifold and let $f:\C^p\longrightarrow X$ be a holomorphic map. Suppose that $f$ extends to a holomorphic map $\overline{f}:\CP^p\longrightarrow X$ which is non-degenerate along the hyperplane at infinity $H_\infty=\CP^p\setminus\C^p$. Then $f$ does not satisfy condition~$($i$)$ of subexponential growth.
    \end{prop}
    \begin{proof}
    Let $\omega_{\mathrm{FS}}$ denote the Fubini--Study metric on $\CP^p$. Since $\overline{f}$ is non-degenerate along $H_\infty$, the form $\overline{f}^*\omega$ is positive definite in a neighbourhood of $H_\infty$. Hence, by the compactness of $H_\infty$, there exist a neighbourhood $U$ of $H_\infty$ and constants $c,C>0$ such that: $\displaystyle c\,\omega_{\mathrm{FS}}\leq\overline{f}^*\omega\leq C\,\omega_{\mathrm{FS}}$ on $U$. In particular, for all sufficiently large $r$, the sphere $\Sp_r$ is contained in $U\cap\C^p$. Consequently, putting $T:=f^*\omega$, there exist constants $c_1,c_2>0$ such that: $\displaystyle|d\beta|_T\geq c_1|d\beta|_{\omega_{\mathrm{FS}}}$ and $\displaystyle d\sigma_{\omega,f,r}\geq c_2\,d\sigma_{\mathrm{FS}}$ on $\Sp_r$, where $d\sigma_{\mathrm{FS}}$ denotes the hypersurface measure induced by $\omega_{\mathrm{FS}}$ on $\Sp_r$. On the affine chart $\C^p=\CP^p\setminus H_\infty$, writing $r=|z|$, the Fubini--Study metric has one eigenvalue of order $r^{-4}$ in the complex radial direction and $p-1$ eigenvalues of order $r^{-2}$ in the complex tangential directions. Since $d\beta=2r\,dr$, there exists a constant $c_3>0$ such that: $\displaystyle|d\beta|_{\omega_{\mathrm{FS}}}\geq c_3r^3$ for all sufficiently large $r$. Moreover, the real tangent space to $\Sp_r$ decomposes into the one-dimensional real direction generated by $J\partial_r$, in which the metric eigenvalue is of order $r^{-4}$, and its $(2p-2)$-dimensional real orthogonal complement, in which the metric eigenvalues are of order $r^{-2}$. Consequently, there exists a constant $c_4>0$ such that:
    \[
    d\sigma_{\mathrm{FS}}\geq c_4r^{-2}r^{-(2p-2)}d\sigma_{\mathrm{eucl}}=c_4r^{-2p}dS_{\mathrm{eucl}}.
    \]
    Since $\displaystyle\int_{\Sp_r}d\sigma_{\mathrm{eucl}}=r^{2p-1}\mathrm{Vol}_{\mathrm{eucl}}(\Sp_1)$, we obtain:
    \[
    I_{\omega,f}(r)=\int_{\Sp_r}|d\beta|_T\,d\sigma_{\omega,f,r}\geq c_1c_2\int_{\Sp_r}|d\beta|_{\omega_{\mathrm{FS}}}\,d\sigma_{\mathrm{FS},r}\geq c_1c_2c_3c_4r^{3-2p}\int_{\Sp_r}d\sigma_{\mathrm{eucl},r}=:c_5r^2.
    \]
    On the other hand, $\overline{f}^*\omega$ is a smooth semipositive form on the compact manifold $\CP^p$, and hence: $\displaystyle V_{\omega,f}(r)=\int_{\B_r}\frac{(f^*\omega)^p}{p!}\leq\int_{\CP^p}\frac{(\overline{f}^*\omega)^p}{p!}=:L<+\infty$. Since $\overline{f}$ is non-degenerate along $H_\infty$, we have $L>0$. Thus $f$ does not satisfy condition~$($i$)$ of subexponential growth.
    \end{proof}
    Thus the linear embedding cannot provide a map with subexponential growth satisfying both conditions~(\textit{i}) and~(\textit{ii}). In the divisorial case $p=n-1$, this is precisely the obstruction encountered by S.~Marouani and D.~Popovici in \cite[Example~(V), pp.~1840--1841]{marouani2023balanced}: the linear embedding satisfies condition~(\textit{ii}), but does not provide a witness for the failure of divisorial hyperbolicity. We therefore consider a different map, namely $f:\C^p\longrightarrow\CP^n$, $f(z_1,\ldots,z_p)=[1:e^{z_1}:\cdots:e^{z_p}:0:\cdots:0]$. Clearly, $f$ is non-degenerate everywhere, and does not extend holomorphically across the hyperplane at infinity, and it will provide the required witness.
    \begin{prop}
    For every $n\geq1$ and every $1\leq p\leq n$, the complex projective space $\CP^n$ is not $p$-cyclically hyperbolic.
    \end{prop}
    \begin{proof}
     Let $\omega_{\mathrm{FS}}$ denote the Fubini--Study metric on $\CP^n$. Put $T:=f^*\omega_{\mathrm{FS}}$ and define the function $\Theta_f:\C^p\longrightarrow\R_{>0}$ by: $\displaystyle\Theta_f:=\operatorname{tr}(T^{-1})\det T$, where the trace and the determinant are computed using the Hermitian matrix of $T$ with respect to the standard Euclidean metric on $\C^p$. Writing $z_j=x_j+iy_j$, $a_j=e^{2x_j}$ and $S=\sum_{j=1}^pa_j$, the coefficients of $\displaystyle T=\frac{i}{2}\sum_{j,k=1}^pT_{j\bar k}\,dz_j\wedge d\bar z_k$ are given by: $\displaystyle T_{j\bar k}=\frac{a_j}{1+S}\delta_{jk}-\frac{a_ja_k}{(1+S)^2}$. A direct computation gives: $\displaystyle\det T=\frac{\prod_{j=1}^pa_j}{(1+S)^{p+1}}$, $\displaystyle(T^{-1})_{j\bar k}=(1+S)\left(\frac{\delta_{jk}}{a_j}+1\right)$. Consequently:
     \[
     \Theta_f=\frac{\displaystyle\sum_{j=1}^p\prod_{k\neq j}a_k+p\prod_{j=1}^pa_j}{(1+S)^p}.
     \]
     Denoting by $V_p$ the Euclidean volume of the unit ball in $\R^p$ and integrating with respect to the $y$-variables, we obtain: $\displaystyle V_{\omega_{\mathrm{FS}},f}(r)=V_p\int_{|x|\leq r}(r^2-|x|^2)^{p/2}\det T(x)\,dx$. Moreover, after the change of variables $u_j=e^{2x_j}$ for $1\leq j\leq p$, we have:
     \[
     \int_{\R^p}\det T(x)\,dx=\frac{1}{2^p}\int_{(0,+\infty)^p}\frac{du_1\cdots du_p}{(1+u_1+\cdots+u_p)^{p+1}}=\frac{1}{2^pp!}.
     \]
     Hence, by the dominated convergence theorem:
     \[
     \lim_{r\longrightarrow+\infty}\frac{V_{\omega_{\mathrm{FS}},f}(r)}{r^p}=V_p\lim_{r\longrightarrow+\infty}\int_{\R^p}\mathbf{1}_{\{|x|\leq r\}}\left(1-\frac{|x|^2}{r^2}\right)^{p/2}\det T(x)\,dx=\frac{V_p}{2^pp!},
     \]
     where the integrand in the first line is understood to be zero outside $\{|x|\leq r\}$. In particular: $V_{\omega_{\mathrm{FS}},f}(r)\sim\frac{V_p}{2^pp!}\,r^p$, thus condition~(\textit{ii}) holds. On the other hand, since $\omega_{\mathrm{FS}}$ is K\"ahler and $f$ is holomorphic and non-degenerate everywhere, the pullback metric $T$ is also K\"ahler. In particular, $dT^{p-1}=0$. Recall that $\beta(z)=|z|^2$. The standard Hermitian linear-algebra identities yield: $\displaystyle i\partial\bar\partial\beta\wedge\frac{T^{p-1}}{(p-1)!}=2\operatorname{tr}(T^{-1})\frac{T^p}{p!}=2\Theta_f\,dV_{\mathrm{eucl}}$. Moreover, denoting by $\star_T$ the Hodge star operator associated with the Riemannian metric induced by $T$, we have: $\displaystyle\star_Td\beta=i(\bar\partial\beta-\partial\beta)\wedge\frac{T^{p-1}}{(p-1)!}$. Since $\Sp_r$ is a level hypersurface of $\beta$, the restriction of $\star_Td\beta$ to $\Sp_r$, endowed with its boundary orientation, is precisely $|d\beta|_T\,d\sigma_{\omega_{\mathrm{FS}},f,r}$. Hence, by Stokes' theorem, we obtain:
     \[
     I_{\omega_{\mathrm{FS}},f}(r)=\int_{\Sp_r}i(\bar\partial\beta-\partial\beta)\wedge\frac{T^{p-1}}{(p-1)!}=2\int_{\B_r}i\partial\bar\partial\beta\wedge\frac{T^{p-1}}{(p-1)!}=4\int_{\B_r}\Theta_f\,dV_{\mathrm{eucl}}.
     \]
     Since $\Theta_f$ depends only on the $x$-variables, integration with respect to the $y$-variables yields: $\displaystyle I_{\omega_{\mathrm{FS}},f}(r)=4V_p\int_{|x|\leq r}(r^2-|x|^2)^{p/2}\Theta_f(x)\,dx$. Using $(r^2-|x|^2)^{p/2}\leq r^p$, we obtain: $\displaystyle I_{\omega_{\mathrm{FS}},f}(r)\leq4V_pr^p\int_{|x|\leq r}\Theta_f(x)\,dx$. We shall prove that: $\displaystyle\int_{|x|\leq r}\Theta_f(x)\,dx=O(r)$. For $p=1$, one has $\Theta_f\equiv1$, so the assertion is immediate. Assume henceforth that $p\geq2$. Put: $\displaystyle A_j(x):=\frac{\prod_{k\neq j}a_k}{(1+S)^p}$, $\displaystyle B(x):=\frac{\prod_{j=1}^pa_j}{(1+S)^p}$, so that $\Theta_f=\sum_{j=1}^pA_j+pB$. $\forall j\in\{1,\ldots,p\}$, we have: $\displaystyle A_j(x)\leq\frac{\prod_{k\neq j}a_k}{(1+\sum_{k\neq j}a_k)^p}$. Since the right-hand side is independent of $x_j$ and the condition $|x|\leq r$ implies $|x_j|\leq r$, Fubini's theorem gives:
     \[
     \int_{|x|\leq r}A_j(x)\,dx\leq2r\int_{\R^{p-1}}\frac{\prod_{k\neq j}e^{2x_k}}{(1+\sum_{k\neq j}e^{2x_k})^p}\prod_{k\neq j}dx_k.
     \]
     After the change of variables $u_k=e^{2x_k}$ for $k\neq j$, we obtain:
     \[
     \int_{\R^{p-1}}\frac{\prod_{k\neq j}e^{2x_k}}{(1+\sum_{k\neq j}e^{2x_k})^p}\prod_{k\neq j}dx_k=\frac{1}{2^{p-1}}\int_{(0,+\infty)^{p-1}}\frac{\prod_{k\neq j}du_k}{(1+\sum_{k\neq j}u_k)^p}=\frac{1}{2^{p-1}(p-1)!}.
     \]
     Consequently: $\displaystyle\int_{|x|\leq r}A_j(x)\,dx\leq\frac{2r}{2^{p-1}(p-1)!}$. Now set $M:=x_1$ and $d_j:=x_j-x_1$ for $2\leq j\leq p$. The change of variables $(x_1,\ldots,x_p)\mapsto(M,d_2,\ldots,d_p)$ has Jacobian determinant of absolute value $1$. Since: $\displaystyle S=e^{2M}\left(1+\sum_{j=2}^pe^{2d_j}\right)$, $\prod_{j=1}^pa_j=e^{2pM}\prod_{j=2}^pe^{2d_j}$, we obtain: $\displaystyle B(x)\leq\frac{\prod_{j=1}^pa_j}{S^p}=\frac{\prod_{j=2}^pe^{2d_j}}{(1+\sum_{j=2}^pe^{2d_j})^p}$. The right-hand side is independent of $M$. Moreover, the condition $|x|\leq r$ implies $|M|\leq r$. Hence, by Fubini's theorem: $\displaystyle\int_{|x|\leq r}B(x)\,dx\leq2r\int_{\R^{p-1}}\frac{\prod_{j=2}^pe^{2d_j}}{(1+\sum_{j=2}^pe^{2d_j})^p}\,dd_2\cdots dd_p$. The change of variables $u_j=e^{2d_j}$ for $2\leq j\leq p$ yields:
     \[
     \int_{\R^{p-1}}\frac{\prod_{j=2}^pe^{2d_j}}{(1+\sum_{j=2}^pe^{2d_j})^p}\,dd_2\cdots dd_p=\frac{1}{2^{p-1}}\int_{(0,+\infty)^{p-1}}\frac{du_2\cdots du_p}{(1+\sum_{j=2}^pu_j)^p}=\frac{1}{2^{p-1}(p-1)!}.
     \]
     Consequently: $\displaystyle\int_{|x|\leq r}B(x)\,dx\leq\frac{2r}{2^{p-1}(p-1)!}$. Combining the preceding estimates, we obtain: $\displaystyle\int_{|x|\leq r}\Theta_f(x)\,dx=\sum_{j=1}^p\int_{|x|\leq r}A_j(x)\,dx+p\int_{|x|\leq r}B(x)\,dx\leq\frac{4pr}{2^{p-1}(p-1)!}$. It follows that: $\displaystyle I_{\omega_{\mathrm{FS}},f}(r)\leq4V_pr^p\int_{|x|\leq r}\Theta_f(x)\,dx\leq C_2r^{p+1}$ for some constant $C_2>0$. And since: $\displaystyle V_{\omega_{\mathrm{FS}},f}(r)\sim\frac{V_p}{2^pp!}\,r^p$, condition~(\textit{i}) also holds. Hence $\CP^n$ is not $p$-cyclically hyperbolic.
     \end{proof}
    \item \textbf{Calabi--Eckmann manifolds.} Following the original construction of E. Calabi and B. Eckmann \cite{calabi1953class}, let $a,b\geq1$ and let $\tau\in\C\setminus\R$. Consider the holomorphic $\C$-action on $\left(\C^{a+1}\setminus\{0\}\right)\times\left(\C^{b+1}\setminus\{0\}\right)$ defined by $t\cdot(x,y)=\left(e^t x,e^{\tau t}y\right)$. The quotient:
    \[
    M^{a,b}_\tau=\frac{\left(\C^{a+1}\setminus\{0\}\right)\times\left(\C^{b+1}\setminus\{0\}\right)}{\C}
    \]
    is a compact complex manifold of complex dimension $n=a+b+1$, diffeomorphic to $\Sp^{2a+1}\times \Sp^{2b+1}$. Moreover, the natural projection $\sigma:M^{a,b}_\tau\longrightarrow\CP^a\times\CP^b$ is a holomorphic principal elliptic fibration, with fiber $E_\tau=\C/(\Z+\tau\Z)$. See \cite{calabi1953class,duran2002hermitian} for the construction and the associated Hermitian metrics. The geometry of this fibration gives the following result:
    \begin{prop}
    Let $M^{a,b}_\tau$ be a Calabi--Eckmann manifold of complex dimension $a+b+1$. Then $M^{a,b}_\tau$ is not $p$-cyclically hyperbolic for any $1\leq p\leq a+b+1$.
    \end{prop}
    \begin{proof}
    Let $q:\left(\C^{a+1}\setminus\{0\}\right)\times\left(\C^{b+1}\setminus\{0\}\right)\longrightarrow M^{a,b}_\tau$ denote the quotient map. We first construct a Hermitian metric on $M^{a,b}_\tau$ adapted to the holomorphic elliptic fibration $\sigma:M^{a,b}_\tau\longrightarrow\CP^a\times\CP^b$. On $\left(\C^{a+1}\setminus\{0\}\right)\times\left(\C^{b+1}\setminus\{0\}\right)$, consider the smooth $(1,0)$-forms: $\displaystyle\eta_1:=\partial\log|x|^2$, $\displaystyle\eta_2:=\partial\log|y|^2$. Both forms are invariant under the $\C$-action. Moreover, the infinitesimal holomorphic generator of this action is given by:
    \[
    \mathcal{V}:=\sum_{j=0}^a x_j\frac{\partial}{\partial x_j}+\tau\sum_{k=0}^b y_k\frac{\partial}{\partial y_k}.
    \]
    Since $\eta_1(\mathcal{V})=1$ and $\eta_2(\mathcal{V})=\tau$, the form $\eta:=\eta_2-\tau\eta_1$ annihilates $\mathcal{V}$ and is invariant under the $\C$-action. Hence it descends to a smooth $(1,0)$-form on $M^{a,b}_\tau$, still denoted by $\eta$. Let $\omega_a$ and $\omega_b$ denote the Fubini--Study metrics on $\CP^a$ and $\CP^b$, respectively, normalised as in the preceding proposition and viewed as forms on $\CP^a\times\CP^b$ via the natural projections. We endow $M^{a,b}_\tau$ with the Hermitian metric $\displaystyle\omega:=\sigma^*(\omega_a+\omega_b)+\frac{i}{2|\tau|^2}\eta\wedge\overline{\eta}$. Indeed, the first term is semipositive and its kernel coincides with the vertical tangent bundle of $\sigma$. On the other hand, the vector field $\displaystyle\mathcal{W}:=\sum_{k=0}^b y_k\frac{\partial}{\partial y_k}$ descends to a nowhere vanishing vertical holomorphic vector field on $M^{a,b}_\tau$. Since $\eta(\mathcal{W})=1$, the second term is positive definite along the fibers of $\sigma$. Thus $\omega$ is positive definite. Fix $1\leq p\leq a+b+1$ and choose integers $r,s\geq0$ such that $r\leq a$, $s\leq b$ and $r+s+1=p$. Consider the holomorphic map $\widetilde{f}_p:\C^p\longrightarrow\left(\C^{a+1}\setminus\{0\}\right)\times\left(\C^{b+1}\setminus\{0\}\right)$ defined by:
    \[
    \widetilde{f}_p(z_0,\ldots,z_r,w_1,\ldots,w_s)=\left((e^{z_0},e^{z_0+z_1},\ldots,e^{z_0+z_r},0,\ldots,0),(1,e^{w_1},\ldots,e^{w_s},0,\ldots,0)\right).
    \]
    Its differential has rank $p$ everywhere. Moreover, every vector in the image of $d\widetilde{f}_p$ has zero first coordinate in the second factor, whereas the first coordinate of the second component of $\mathcal{V}$ along the image of $\widetilde{f}_p$ is equal to $\tau\neq0$. Since $\ker dq=\C\mathcal{V}$, we infer that $\operatorname{Im}(d\widetilde{f}_p)\cap\ker dq=\{0\}$. Consequently, $f_p:=q\circ\widetilde{f}_p$ is non-degenerate everywhere. By construction, we have:
    \[
    \sigma\circ f_p(z_0,\ldots,z_r,w_1,\ldots,w_s)=\left([1:e^{z_1}:\cdots:e^{z_r}:0:\cdots:0],[1:e^{w_1}:\cdots:e^{w_s}:0:\cdots:0]\right).
    \]
    Denote by $T_1$ and $T_2$ the pullbacks of $\omega_a$ and $\omega_b$ by the exponential maps into $\CP^a$ and $\CP^b$ appearing in the preceding expression, viewed as forms on $\C^p$ via the natural projections. Putting $a_j:=e^{2\operatorname{Re}z_j}$ and $b_k:=e^{2\operatorname{Re}w_k}$, we have:
    \[
    \widetilde{f}_p^*\eta_1=dz_0+\frac{\sum_{j=1}^ra_j\,dz_j}{1+\sum_{j=1}^ra_j},\qquad \widetilde{f}_p^*\eta_2=\frac{\sum_{k=1}^sb_k\,dw_k}{1+\sum_{k=1}^sb_k}.
    \]
    Consequently, putting: $\displaystyle\gamma:=\frac{\sum_{j=1}^ra_j\,dz_j}{1+\sum_{j=1}^ra_j}-\frac{1}{\tau}\frac{\sum_{k=1}^sb_k\,dw_k}{1+\sum_{k=1}^sb_k}$, we obtain:
    \[
    T:=f_p^*\omega=T_1+T_2+\frac{i}{2}(dz_0+\gamma)\wedge\overline{(dz_0+\gamma)}.
    \]
    In particular, the coefficients of $\gamma$ with respect to the standard coordinates on $\C^{p-1}$ are uniformly bounded. Consider the auxiliary Hermitian metric: $\displaystyle T_0:=T_1+T_2+\frac{i}{2}dz_0\wedge d\overline{z}_0$ on $\C^p$. Let $G$ and $G_0$ denote the Hermitian matrices of $T$ and $T_0$, respectively, with respect to the standard Euclidean metric on $\C^p$, using the same convention as in the preceding proposition. The change of coframe from $(dz_0,dz_1,\ldots,dz_r,dw_1,\ldots,dw_s)$ to $(dz_0+\gamma,dz_1,\ldots,dz_r,dw_1,\ldots,dw_s)$ is represented by a triangular matrix $A$ whose diagonal entries are all equal to $1$. Since the coefficients of $\gamma$ are uniformly bounded, both $A$ and $A^{-1}$ are uniformly bounded with respect to the Euclidean operator norm. Moreover, $\det A=1$. The transformation rule for Hermitian matrices under a change of coframe therefore gives: $\displaystyle\det G=\det G_0$, $\operatorname{tr}(G^{-1})\leq C\operatorname{tr}(G_0^{-1})$ for some constant $C>0$. Hence, putting: $\displaystyle\Theta_{f_p}:=\operatorname{tr}(G^{-1})\det G$, $\displaystyle\Theta_0:=\operatorname{tr}(G_0^{-1})\det G_0$, we obtain: $\displaystyle\Theta_{f_p}\leq C\Theta_0$.
    
    Write $z_j=u_j+iv_j$ for $1\leq j\leq r$ and $w_k=\xi_k+i\lambda_k$ for $1\leq k\leq s$, where $u,v\in\R^r$ and $\xi,\lambda\in\R^s$. Denote by $G_1$ and $G_2$ the Hermitian matrices of $T_1$ and $T_2$ in their respective coordinate spaces, and put $D_1(u):=\det G_1(u)$ and $D_2(\xi):=\det G_2(\xi)$. By the computations established in the preceding proposition, we have:
    \[
    D_1(u)=\frac{\prod_{j=1}^ra_j}{(1+\sum_{j=1}^ra_j)^{r+1}},\qquad D_2(\xi)=\frac{\prod_{k=1}^sb_k}{(1+\sum_{k=1}^sb_k)^{s+1}}.
    \]
    If $r=0$ or $s=0$, the corresponding determinant is understood to be equal to $1$, and integration over $\R^0$ is understood as evaluation at its unique point. Since $G_0$ is block diagonal with blocks $1$, $G_1$ and $G_2$, we have: $\displaystyle\det G=\det G_0=D_1(u)D_2(\xi)$. Moreover, the computations established in the preceding proposition give: $\displaystyle\int_{\R^r}D_1(u)\,du=\frac{1}{2^rr!}$, $\displaystyle\int_{\R^s}D_2(\xi)\,d\xi=\frac{1}{2^ss!}$. Denote by $V_{p+1}$ the Euclidean volume of the unit ball in $\R^{p+1}$. Since $r+s=p-1$, integration with respect to the remaining $p+1$ real variables $\operatorname{Re}z_0$, $\operatorname{Im}z_0$, $v$ and $\lambda$, gives: $\displaystyle V_{\omega,f_p}(R)=V_{p+1}\int_{|u|^2+|\xi|^2\leq R^2}(R^2-|u|^2-|\xi|^2)^{\frac{p+1}{2}}D_1(u)D_2(\xi)\,du\,d\xi$. Since $D_1$ and $D_2$ are integrable over $\R^r$ and $\R^s$, respectively, the dominated convergence theorem yields: $\displaystyle\lim_{R\longrightarrow+\infty}\frac{V_{\omega,f_p}(R)}{R^{p+1}}=V_{p+1}\int_{\R^r\times\R^s}D_1(u)D_2(\xi)\,du\,d\xi=\frac{V_{p+1}}{2^{p-1}r!s!}$. In particular, there exist constants $c_1,C_1>0$ such that: $\displaystyle c_1R^{p+1}\leq V_{\omega,f_p}(R)\leq C_1R^{p+1}$ for all sufficiently large $R$. Put: $\displaystyle\Theta_1(u):=\operatorname{tr}(G_1^{-1})D_1(u)$, $\displaystyle\Theta_2(\xi):=\operatorname{tr}(G_2^{-1})D_2(\xi)$. If $r=0$ or $s=0$, the corresponding function $\Theta_1$ or $\Theta_2$ is understood to be identically zero. Since $G_0$ is block diagonal with blocks $1$, $G_1$ and $G_2$, we have:
    \[
    \Theta_0(u,\xi)=D_1(u)D_2(\xi)+\Theta_1(u)D_2(\xi)+D_1(u)\Theta_2(\xi).
    \]
    By the estimates established in the preceding proposition, there exists a constant $C>0$ such that: $\displaystyle\int_{|u|\leq R}\Theta_1(u)\,du\leq CR$, $\displaystyle\int_{|\xi|\leq R}\Theta_2(\xi)\,d\xi\leq CR$ for all sufficiently large $R$. Since $D_1$ and $D_2$ are integrable over $\R^r$ and $\R^s$, respectively, Fubini's theorem yields:
    \[
    \int_{|u|^2+|\xi|^2\leq R^2}\Theta_0(u,\xi)\,du\,d\xi\leq C'R
    \]
    for all sufficiently large $R$. Now, since $G$ is positive definite, we have:
    \[
    \operatorname{cof}(G)(\nu,\nu)=\det G\,G^{-1}(\nu,\nu)\leq\det G\,\operatorname{tr}(G^{-1})=\Theta_{f_p},
    \]
    where $\nu$ denotes the outward Euclidean unit normal to $\Sp_R$. Combining this inequality with the estimate $\Theta_{f_p}\leq C\Theta_0$, we obtain:
    \[
    I_{\omega,f_p}(R)=2R\int_{\Sp_R}\operatorname{cof}(G)(\nu,\nu)\,dS_{\mathrm{eucl}}\leq2R\int_{\Sp_R}\Theta_{f_p}\,dS_{\mathrm{eucl}}\leq CR\int_{\Sp_R}\Theta_0\,dS_{\mathrm{eucl}},
    \]
    after increasing the constant $C$ if necessary. It therefore suffices to estimate the integral of $\Theta_0$ over $\Sp_R$. Since $\Theta_0$ depends only on the $p-1$ real variables $(u,\xi)$, Fubini's theorem gives: $\displaystyle\int_{\B_R}\Theta_0\,dV_{\mathrm{eucl}}=V_{p+1}\int_{|u|^2+|\xi|^2\leq R^2}(R^2-|u|^2-|\xi|^2)^{\frac{p+1}{2}}\Theta_0(u,\xi)\,du\,d\xi$. Differentiating both sides with respect to $R$ and using the Euclidean coarea formula, we obtain:
    \[
    \int_{\Sp_R}\Theta_0\,dS_{\mathrm{eucl}}=(p+1)V_{p+1}R\int_{|u|^2+|\xi|^2\leq R^2}(R^2-|u|^2-|\xi|^2)^{\frac{p-1}{2}}\Theta_0(u,\xi)\,du\,d\xi.
    \]
    For $p\geq2$, differentiation under the integral sign is justified by the smoothness of $\Theta_0$ and the fact that the function $t\longmapsto(\max\{t,0\})^{\frac{p+1}{2}}$ is continuously differentiable on $\R$. For $p=1$, the formula follows directly from $\Theta_0\equiv1$. Since $(R^2-|u|^2-|\xi|^2)^{\frac{p-1}{2}}\leq R^{p-1}$, then: $\displaystyle\int_{\Sp_R}\Theta_0\,dS_{\mathrm{eucl}}\leq(p+1)V_{p+1}R^p\int_{|u|^2+|\xi|^2\leq R^2}\Theta_0(u,\xi)\,du\,d\xi\leq C'R^{p+1}$ for some constant $C'>0$ and all sufficiently large $R$. Consequently, there exists a constant $C''>0$ such that: $\displaystyle I_{\omega,f_p}(R)\leq C''R^{p+2}$ for all sufficiently large $R$. Combining this estimate with the lower bound $V_{\omega,f_p}(R)\geq c_1R^{p+1}$, we obtain: $\displaystyle I_{\omega,f_p}(R)\leq\frac{C''}{c_1}RV_{\omega,f_p}(R)$ for all sufficiently large $R$. Thus condition~(\textit{i}) holds. On the other hand, the upper bound $V_{\omega,f_p}(R)\leq C_1R^{p+1}$ yields condition~(\textit{ii}). Hence $M^{a,b}_\tau$ is not $p$-cyclically hyperbolic for any $1\leq p\leq a+b+1$.
    \end{proof}
    \item \textbf{Diagonal Hopf manifolds.} We now consider higher-dimensional analogues of diagonal Hopf surfaces, called \textit{diagonal Hopf manifolds}. Let $X=(\C^n\setminus\{0\})/\langle A\rangle$, where $A(z_1,\ldots,z_n)=(a_1z_1,\ldots,a_nz_n)$, with $0<|a_j|<1$ for every $j$. Our goal is to construct, for each $1\leq p\leq n$, a non-degenerate holomorphic map from $\C^p$ to $X$ satisfying both conditions of subexponential growth. To this end, we first construct a Hermitian metric on $X$ adapted to the diagonal action of $A$. Put $\lambda_j:=-\log|a_j|>0$, $\forall 1\leq j\leq n$. For every $z\in\C^n\setminus\{0\}$, let $\varphi(z)$ be the unique real number satisfying: $\displaystyle\sum_{j=1}^n|z_j|^2e^{-2\lambda_j\varphi(z)}=1$. Indeed, $\forall z\neq0$, the function $t\longmapsto\sum_{j=1}^n|z_j|^2e^{-2\lambda_jt}$ is strictly decreasing, with limits $+\infty$ and $0$ as $t\longrightarrow-\infty$ and $t\longrightarrow+\infty$, respectively. Moreover, the implicit function theorem ensures that $\varphi$ is smooth on $\C^n\setminus\{0\}$. By the uniqueness of $\varphi(z)$, we have: $\displaystyle\varphi(Az)=\varphi(z)-1$. Consequently, the Hermitian metric: $\displaystyle\widetilde{\omega}_H:=\frac{i}{2}\sum_{j=1}^ne^{-2\lambda_j\varphi(z)}\,dz_j\wedge d\bar z_j$ on $\C^n\setminus\{0\}$ satisfies $A^*\widetilde{\omega}_H=\widetilde{\omega}_H$. Hence it descends to a Hermitian metric $\omega_H$ on $X$. $\forall 1\leq p\leq n$, consider the holomorphic map: $\widetilde{f}_p:\C^p\longrightarrow\C^n\setminus\{0\}$, $(z_1,\ldots,z_p)\longmapsto(e^{z_1},\ldots,e^{z_p},0,\ldots,0)$. Since its differential has rank $p$ everywhere and the quotient map $q:\C^n\setminus\{0\}\longrightarrow X$ is a local biholomorphism, the map $f_p:=q\circ\widetilde{f}_p$ is non-degenerate everywhere. We shall prove the following result:
    \begin{prop}
    For every $1\leq p\leq n$, the map $f_p:\C^p\longrightarrow X$ satisfies both conditions of subexponential growth with respect to $\omega_H$. In particular, a diagonal Hopf manifold of complex dimension $n$ is not $p$-cyclically hyperbolic for any $1\leq p\leq n$.
    \end{prop}
    \begin{proof} 
    Write $z_j=x_j+iy_j$ for every $1\leq j\leq p$ and put: $\displaystyle u_j:=\frac{x_j}{\lambda_j}$, $\displaystyle\psi:=\varphi\circ\widetilde{f}_p$. By the definition of $\varphi$, the function $\psi$ depends only on the real variables $x_1,\ldots,x_p$ and satisfies: $\displaystyle\sum_{j=1}^pe^{2\lambda_j(u_j-\psi)}=1$. Putting $\theta_j:=e^{2\lambda_j(u_j-\psi)}$ for every $1\leq j\leq p$, we obtain: $\displaystyle T:=f_p^*\omega_H=\frac{i}{2}\sum_{j=1}^p\theta_j\,dz_j\wedge d\bar z_j$, $\displaystyle\sum_{j=1}^p\theta_j=1$. In particular, the Hermitian matrix $h$ of $T$ in the standard coordinates on $\C^p$ is diagonal, with entries $h_{j\bar j}=\theta_j$. Consequently:
    \[
    \det h=\prod_{j=1}^p\theta_j,\qquad \Theta_{f_p}:=\det h\,\operatorname{tr}(h^{-1})=\sum_{j=1}^p\prod_{k\neq j}\theta_k.
    \]
    Put $m:=\underset{1\leq j\leq p}{\max}u_j$ and $\lambda_{\min}:=\underset{1\leq j\leq p}{\min}\lambda_j$. Since $\displaystyle\sum_{j=1}^pe^{2\lambda_j(u_j-\psi)}=1$, we necessarily have $\psi\geq m$. On the other hand, we have: $\displaystyle\sum_{j=1}^pe^{2\lambda_j(u_j-m-\frac{\log p}{2\lambda_{\min}})}\leq\sum_{j=1}^pe^{-\frac{\lambda_j}{\lambda_{\min}}\log p}\leq1$. By the strict monotonicity of the function defining $\psi$, we infer that: $\displaystyle m\leq\psi\leq m+\frac{\log p}{2\lambda_{\min}}$. Thus, putting $d_j:=m-u_j\geq0$, there exist constants $c_j>0$, independent of $u$, such that: $\displaystyle c_je^{-2\lambda_jd_j}\leq\theta_j\leq e^{-2\lambda_jd_j}$ for every $1\leq j\leq p$. These inequalities will be used to estimate both the volume and the boundary integral. Since $\det h$ depends only on the real variables $x_1,\ldots,x_p$, Fubini's theorem gives: $\displaystyle V_{\omega_H,f_p}(r)=V_p\int_{|x|\leq r}(r^2-|x|^2)^{\frac p2}\det h(x)\,dx$, where $V_p$ denotes the Euclidean volume of the unit ball in $\R^p$. We first establish an upper bound for $V_{\omega_H,f_p}(r)$. To this end, we decompose the $u$-space into the finitely many chambers determined by the ordering of the coordinates. By relabelling the coordinates, it suffices to consider the chamber $u_1\geq u_2\geq\cdots\geq u_p$. On this chamber, put: $m=u_1$, $d_j=u_1-u_j$ for $2\leq j\leq p$. The change of variables $(u_1,\ldots,u_p)\longmapsto(m,d_2,\ldots,d_p)$ has Jacobian of absolute value $1$. Moreover, we have: $\displaystyle\det h\leq e^{-2\sum_{j=2}^p\lambda_jd_j}$. Since $u_j=x_j/\lambda_j$, the condition $|x|\leq r$ implies that $|m|\leq Cr$ and $0\leq d_j\leq Cr$ for some constant $C>0$. Consequently, taking into account the constant Jacobian of the linear change of variables from $x$ to $u$, we obtain:
    \[
    \int_{\{|x|\leq r\}\cap\{u_1\geq\cdots\geq u_p\}}\det h(x)\,dx\leq C\int_{-Cr}^{Cr}dm\prod_{j=2}^p\int_0^{+\infty}e^{-2\lambda_jd_j}\,dd_j\leq C'r.
    \]
    Summing over the finitely many chambers yields: $\displaystyle\int_{|x|\leq r}\det h(x)\,dx\leq C''r$. It follows that there exists a constant $C_1>0$ such that: $\displaystyle V_{\omega_H,f_p}(r)\leq C_1r^{p+1}$ for all sufficiently large $r$. We now establish the corresponding lower bound. Consider the region in the $u$-space defined by: $\displaystyle|m|\leq\varepsilon r$, $0\leq d_j\leq1$ for\ $2\leq j\leq p$, where $u_1=m$ and $u_j=m-d_j$ for every $2\leq j\leq p$. Since $x_j=\lambda_ju_j$, choosing $\varepsilon>0$ sufficiently small ensures that this region is contained in $\{|x|\leq r/2\}$ for all sufficiently large $r$. Moreover, by the lower bounds for the $\theta_j$, there exists a constant $c>0$ such that $\det h\geq c$ throughout this region. Since its Euclidean volume in the $x$-space is bounded below by a positive constant times $r$, we obtain: $\displaystyle\int_{|x|\leq r/2}\det h(x)\,dx\geq c'r$ for some constant $c'>0$ and all sufficiently large $r$. Consequently:
    \[
    \begin{aligned}
    V_{\omega_H,f_p}(r)&\geq V_p\int_{|x|\leq r/2}(r^2-|x|^2)^{\frac p2}\det h(x)\,dx\\
    &\geq V_p\left(\frac34\right)^{\frac p2}r^p\int_{|x|\leq r/2}\det h(x)\,dx\geq c_1r^{p+1}
    \end{aligned}
    \]
    for some constant $c_1>0$ and all sufficiently large $r$. We have thus proved that there exist constants $c_1,C_1>0$ such that: $\displaystyle c_1r^{p+1}\leq V_{\omega_H,f_p}(r)\leq C_1r^{p+1}$ for all sufficiently large $r$. These estimates also hold for $p=1$, with the convention that empty products are equal to $1$. Now, suppose that $p\geq2$. We decompose the $u$-space into the finitely many chambers determined by the ordering of the coordinates and consider the chamber $u_1\geq u_2\geq\cdots\geq u_p$. Retaining the notation $m=u_1$ and $d_j=u_1-u_j$ for every $2\leq j\leq p$, we infer from the upper bounds for the $\theta_j$ that: $\displaystyle\prod_{k\neq1}\theta_k\leq e^{-2\sum_{k=2}^p\lambda_kd_k}$, while, for every $2\leq j\leq p$, we have: $\displaystyle\prod_{k\neq j}\theta_k\leq e^{-2\sum_{\substack{k=2\\k\neq j}}^p\lambda_kd_k}$. Consequently:
    \[
    \Theta_{f_p}\leq e^{-2\sum_{k=2}^p\lambda_kd_k}+\sum_{j=2}^pe^{-2\sum_{\substack{k=2\\k\neq j}}^p\lambda_kd_k}.
    \]
    The condition $|x|\leq r$ implies that $|m|\leq Cr$ and $0\leq d_j\leq Cr$, $\forall 2\leq j\leq p$. Hence:
    \[
    \begin{aligned}
    \int_{\{|x|\leq r\}\cap\{u_1\geq\cdots\geq u_p\}}\Theta_{f_p}(x)\,dx
    &\leq C\int_{-Cr}^{Cr}dm\left(\prod_{k=2}^p\int_0^{+\infty}e^{-2\lambda_kd_k}\,dd_k\right.\\
    &\qquad\left.+\sum_{j=2}^p\int_0^{Cr}dd_j\prod_{\substack{k=2\\k\neq j}}^p\int_0^{+\infty}e^{-2\lambda_kd_k}\,dd_k\right)\leq C'r^2
    \end{aligned}
    \]
    for all sufficiently large $r$. Indeed, the variable $m$ contributes a factor of order $r$, while in each term of the sum exactly one of the gap variables occurs without an exponential factor, contributing at most another factor of order $r$. All the remaining gap variables are exponentially integrable. Summing over the finitely many chambers, we conclude that there exists a constant $C_2>0$ such that: $\displaystyle\int_{|x|\leq r}\Theta_{f_p}(x)\,dx\leq C_2r^2$ for all sufficiently large $r$. Since $h$ is positive definite, we have: $\operatorname{cof}(h)(\nu,\nu)\leq\det h\,\operatorname{tr}(h^{-1})=\Theta_{f_p}$. Consequently: $\displaystyle I_{\omega_H,f_p}(r)\leq2r\int_{\Sp_r}\Theta_{f_p}\,dS_{\mathrm{eucl}}$. Since $\Theta_{f_p}$ depends only on the real variables $x_1,\ldots,x_p$, Fubini's theorem gives: $\displaystyle\int_{\B_r}\Theta_{f_p}\,dV_{\mathrm{eucl}}=V_p\int_{|x|\leq r}(r^2-|x|^2)^{\frac p2}\Theta_{f_p}(x)\,dx$. Differentiating both sides with respect to $r$ and using the Euclidean coarea formula, we obtain: $\displaystyle\int_{\Sp_r}\Theta_{f_p}\,dS_{\mathrm{eucl}}=pV_pr\int_{|x|\leq r}(r^2-|x|^2)^{\frac{p-2}{2}}\Theta_{f_p}(x)\,dx$. The differentiation under the integral sign is justified by the smoothness of $\Theta_{f_p}$ and the inequality $p/2\geq1$. In the case $p=2$, the derivative of the integrand exists almost everywhere and is locally bounded, so the same formula follows from the dominated convergence theorem. Since $(r^2-|x|^2)^{\frac{p-2}{2}}\leq r^{p-2}$, we get: $\displaystyle\int_{\Sp_r}\Theta_{f_p}\,dS_{\mathrm{eucl}}\leq pV_pr^{p-1}\int_{|x|\leq r}\Theta_{f_p}(x)\,dx\leq Cr^{p+1}$ for all sufficiently large $r$. Consequently, $\exists C_3>0$ such that: $\displaystyle I_{\omega_H,f_p}(r)\leq C_3r^{p+2}$ for all sufficiently large $r$. Combining this estimate with the lower bound $V_{\omega_H,f_p}(r)\geq c_1r^{p+1}$, we obtain: $\displaystyle I_{\omega_H,f_p}(r)\leq\frac{C_3}{c_1}rV_{\omega_H,f_p}(r)$ for all sufficiently large $r$. For $p=1$, we have $\theta_1=1$, so $f_1^*\omega_H=\frac{i}{2}dz_1\wedge d\bar z_1$. Consequently: $V_{\omega_H,f_1}(r)=\pi r^2$, $I_{\omega_H,f_1}(r)=4\pi r^2$. In particular, $I_{\omega_H,f_1}(r)\leq4rV_{\omega_H,f_1}(r)$ for every $r\geq1$. Thus condition~(\textit{i}) holds for every $1\leq p\leq n$. The upper bound $V_{\omega_H,f_p}(r)\leq C_1r^{p+1}$ implies condition~(\textit{ii}). Hence $X$ is not $p$-cyclically hyperbolic for any $1\leq p\leq n$.
    \end{proof}
    \item \textbf{Oeljeklaus--Toma manifolds.} We now consider \textit{Oeljeklaus--Toma manifolds}, which generalize Inoue surfaces. Let $K$ be a number field of degree $s+2t$, with $s\geq1$ real embeddings $\sigma_1,\ldots,\sigma_s$ and $2t\geq2$ complex embeddings, arranged in conjugate pairs $\sigma_{s+j},\overline{\sigma}_{s+j}$, $1\leq j\leq t$. Let $\mathcal{O}_K$ denote the ring of algebraic integers of $K$, and let $\mathcal{O}_K^{*,+}$ be the group of totally positive units, namely: $\mathcal{O}_K^{*,+}:=\{u\in\mathcal{O}_K^*:\sigma_i(u)>0,\ 1\leq i\leq s\}$. The group $\mathcal{O}_K$ acts on $\Hyp^s\times\C^t$ by translations:
    \[
    a\cdot(w_1,\ldots,w_s,z_1,\ldots,z_t)=\bigl(w_1+\sigma_1(a),\ldots,w_s+\sigma_s(a),z_1+\sigma_{s+1}(a),\ldots,z_t+\sigma_{s+t}(a)\bigr),
    \]
    while $\mathcal{O}_K^{*,+}$ acts by diagonal complex scalings:
    \[
    u\cdot(w_1,\ldots,w_s,z_1,\ldots,z_t)=\bigl(\sigma_1(u)w_1,\ldots,\sigma_s(u)w_s,\sigma_{s+1}(u)z_1,\ldots,\sigma_{s+t}(u)z_t\bigr).
    \]
    K. Oeljeklaus and M. Toma proved that there exists a free subgroup $U\subset\mathcal{O}_K^{*,+}$ of rank $s$, called an admissible subgroup, such that the resulting action of $\mathcal{O}_K\rtimes U$ on $\Hyp^s\times\C^t$ is free, properly discontinuous, and cocompact. Then, the associated Oeljeklaus--Toma manifold is $X=X(K,U):=(\Hyp^s\times\C^t)/(\mathcal{O}_K\rtimes U)$. In particular, $X$ is a compact complex manifold of dimension $s+t$, with universal covering space biholomorphic to $\Hyp^s\times\C^t$ \cite{oeljeklaus2005nonkahler}. We will use the solvmanifold structure of $X(K,U)$, under which $\Hyp^s\times\C^t$ is endowed with a left-invariant complex structure and $\mathcal{O}_K\rtimes U$ is a lattice \cite{kasuya2013vaisman,otiman2022special}.
    \begin{prop}
    Let $X=X(K,U)$ be an Oeljeklaus--Toma manifold of type $(s,t)$. Then, for every $1\leq p\leq s+t:$
    \[
    \begin{cases}
    X\text{ is not $p$-cyclically hyperbolic}, & 1\leq p\leq t,\\
    X\text{ is $p$-cyclically hyperbolic}, & t<p\leq s+t.
    \end{cases}
    \]
    \end{prop}
    \begin{proof}
    Let $\pi:\Hyp^s\times\C^t\longrightarrow X$ be the universal covering map. Suppose first that $p>t$. Let $f:\C^p\longrightarrow X$ be holomorphic. Since $\C^p$ is simply connected, $f$ lifts to a holomorphic map $\widetilde{f}=(f_1,\ldots,f_s,g_1,\ldots,g_t):\C^p\longrightarrow\Hyp^s\times\C^t$. For each $1\leq j\leq s$, let $\varphi_j:\Hyp\longrightarrow\D$ be a Cayley transform. Then $\varphi_j\circ f_j$ is a bounded holomorphic function on $\C^p$, hence is constant by Liouville's theorem. Thus every $f_j$ is constant, and therefore $\operatorname{rank}_{\C}(d\widetilde{f})\leq t$. Since $\pi$ is a local biholomorphism, $\operatorname{rank}_{\C}(df)\leq t<p$ everywhere. Hence there is no non-degenerate holomorphic map $\C^p\longrightarrow X$, and $X$ is $p$-cyclically hyperbolic.
    
    Now suppose that $1\leq p\leq t$. We use the standard presentation of $X$ as a compact quotient of the solvable Lie group $\Hyp^s\times\C^t$ endowed with its left-invariant complex structure. Let $w_j=x_j+iy_j$, $1\leq j\leq s$, be the coordinates on the factors of $\Hyp^s$. The corresponding left-invariant $(1,0)$-coframe can be written as $\displaystyle\omega^j=\frac{dw_j}{y_j}$, $1\leq j\leq s$, and:
    \[
    \gamma^k=\left(\prod_{j=1}^s y_j^{-b_{jk}/2}\right)\exp\left(-i\sum_{j=1}^s c_{jk}\log y_j\right)dz_k,\qquad 1\leq k\leq t,
    \]
    where $b_{jk},c_{jk}\in\R$ are constants determined by the complex embeddings of $K$. In particular, this is a left-invariant coframe for the solvmanifold structure of $X$; see \cite{angella2024metric}. Let $\omega$ be the left-invariant Hermitian metric for which $\{\omega^1,\ldots,\omega^s,\gamma^1,\ldots,\gamma^t\}$ is an orthonormal $(1,0)$-coframe. Fix a point $w_0=(w_{0,1},\ldots,w_{0,s})\in\Hyp^s$, and consider $\widetilde{f}:\C^p\longrightarrow\Hyp^s\times\C^t$, $\widetilde{f}(z_1,\ldots,z_p)=\bigl(w_0,z_1,\ldots,z_p,0,\ldots,0\bigr)$. Set $f=\pi\circ\widetilde{f}$. Since $d\widetilde{f}$ has rank $p$ everywhere and $\pi$ is a local biholomorphism, $f$ is non-degenerate everywhere. We now verify the two subexponential growth conditions. Along $\widetilde{f}$, the functions $y_j=\operatorname{Im}w_{0,j}$ are constant. Hence $\widetilde{f}^*\omega^j=0$ for $1\leq j\leq s$, while $\widetilde{f}^*\gamma^k=c_k\,dz_k$, $1\leq k\leq p$, for some nonzero constants $c_k\in\C$. Moreover, $\widetilde{f}^*\gamma^k=0$, $p<k\leq t$. Consequently, $f^*\omega=\widetilde{f}^*\pi^*\omega$ is a constant positive-definite Hermitian metric on $\C^p$. After a fixed complex linear change of coordinates, we may therefore identify $f^*\omega$ with the standard Euclidean Hermitian metric up to a constant. Thus there exists $c_p>0$ such that: $\displaystyle V_{\omega,f}(r)=\int_{\B_r}\frac{(f^*\omega)^p}{p!}=c_pr^{2p}$. Hence condition~(\textit{ii}) holds. Moreover, since $f^*\omega$ is constant, the norm $|d\beta|_{f^*\omega}$ is comparable to $r$ on $\Sp_r$, while the induced hypersurface measure $d\sigma_{\omega,f,r}$ is a constant multiple of the Euclidean hypersurface measure. Hence:
    \[
    I_{\omega,f}(r)=\int_{\Sp_r}|d\beta|_{f^*\omega}\,d\sigma_{\omega,f,r}=c'_pr^{2p}
    \]
    Therefore, condition~(\textit{i}) holds. Consequently, $X$ is not $p$-cyclically hyperbolic.
    \end{proof}
    For $(s,t)=(1,1)$, we recover the case of Inoue surfaces: the universal cover is $\Hyp\times\C$, and the proposition says that $X$ is not $1$-cyclically hyperbolic but is $2$-cyclically hyperbolic, as established in Proposition~\ref{5}.
    \item \textbf{Kuga manifolds.} We use the construction of Kuga \cite{kuga1964fiber} (see also \cite{abdulali2022classification} for a modern account). Let $Y=\Omega/\Gamma$ be a compact quotient of a Hermitian symmetric domain $\Omega$ by an arithmetic lattice, and let $\pi\:X\longrightarrow Y$ be a \textit{Kuga fiber variety} whose fibers are abelian varieties of complex dimension $g$. By construction, the universal covering space of $X$ is biholomorphic to $\widetilde{X}\simeq\Omega\times\C^g$. The factor $\C^g$ is the universal cover of the abelian fibers, while $\Omega$ is a bounded domain.
    \begin{prop}
    Let $X$ be a Kuga manifold whose abelian fibers have complex dimension $g$. Then, for every $1\leq p\leq\dim_{\C}X:$
    \[
    \begin{aligned}
    &p\leq g &&\Longrightarrow&& X\text{ is not $p$-cyclically hyperbolic},\\
    &p>g &&\Longrightarrow&& X\text{ is $p$-cyclically hyperbolic}.
    \end{aligned}
    \]
    \end{prop}
    \begin{proof}
    Let $f:\C^p\longrightarrow X$ be holomorphic. Since $\C^p$ is simply connected, $f$ lifts to a holomorphic map $\widetilde{f}=(f_\Omega,f_{\C}):\C^p\longrightarrow\Omega\times\C^g$. As $\Omega$ is bounded, the map $f_\Omega$ is constant by Liouville's theorem. Hence $\operatorname{rank}_{\C}(d\widetilde{f})\leq g$ everywhere. Since the covering projection $\widetilde{X}\longrightarrow X$ is locally biholomorphic, the same inequality holds for $df$. Thus, if $p>g$, no holomorphic map from $\C^p$ to $X$ can be non-degenerate. In particular, $X$ is $p$-cyclically hyperbolic. Suppose now that $p\leq g$. Fix a point $q\in\Omega$. The corresponding fiber of the universal covering $\Omega\times\C^g\longrightarrow X$ descends to an abelian submanifold $A\subset X$ of complex dimension $g$. Choose a translation-invariant Hermitian metric $\omega_A$ on $A$. Since $A$ is a compact complex submanifold of $X$, $\omega_A$ extends to a Hermitian metric $\omega$ on $X$. Let $\ell:\C^p\xhookrightarrow{\quad}\C^g$ be a complex linear embedding, and consider $\widetilde{f}_p:\C^p\longrightarrow\Omega\times\C^g$, $z\longmapsto(q,\ell(z))$. Composing with the universal covering projection gives a non-degenerate holomorphic map $f_p:\C^p\longrightarrow A\xhookrightarrow{\quad} X$. By the choice of $\omega$, the pullback $f_p^*\omega$ is the pullback of the translation-invariant metric $\omega_A$ under the linear map $\ell$. Hence $f_p^*\omega$ is a constant positive-definite Hermitian metric on $\C^p$. Therefore, for some constants $0<c<C$: $c\omega_{\mathrm{eucl}}\leq f_p^*\omega\leq C\omega_{\mathrm{eucl}}$. It follows that there are constants $c_1,C_1>0$ such that: 
    $c_1r^{2p}\leq V_{\omega,f_p}(r)\leq C_1r^{2p}$. Thus condition (\textit{ii}) is satisfied. Moreover, since $f_p^*\omega$ is constant, the function $\beta(z)=|z|^2$ satisfies $|d\beta|_{f_p^*\omega}\leq C_2r$ on $\Sp_r$, while the induced hypersurface measure is bounded above by a constant multiple of the Euclidean hypersurface measure. Hence:
    \[
    I_{\omega,f_p}(r)=\int_{\Sp_r}|d\beta|_{f_p^*\omega}d\sigma_{\omega,f_p,r}\leq C_3r^{2p}.
    \]
    Therefore, condition (\textit{i}) is also satisfied. Thus $X$ is not $p$-cyclically hyperbolic.
    \end{proof}
\end{enumerate}

\subsection{Basic properties of \textit{p}-cyclic hyperbolicity}
\hspace{2pt} We now record some basic properties of $p$-cyclic hyperbolicity. We begin with its behavior under passage to compact complex submanifolds. This elementary inheritance property will also allow us to extract useful consequences from the examples considered above.
\begin{prop}
Let $X$ be a compact complex manifold and let $Y\subset X$ be a compact complex submanifold with $\dim_\C Y\geq p$. If $X$ is $p$-cyclically hyperbolic, then so is $Y$.
\end{prop}
\begin{proof}
Let $\omega$ be a Hermitian metric on $X$, and denote by $\omega_Y=\omega_{|Y}$ its restriction to $Y$. Suppose, by contradiction, that $Y$ is not $p$-cyclically hyperbolic. Then there exists a non-degenerate holomorphic map $f:\C^p\longrightarrow Y$ satisfying conditions (\textit{i}) and (\textit{ii}) of subexponential growth with respect to $\omega_Y$. Composing with the inclusion $Y\xhookrightarrow{\quad} X$, we obtain a non-degenerate holomorphic map $\C^p\longrightarrow X$. Moreover, since the pullback metric is unchanged, $f^*\omega_Y=(\iota\circ f)^*\omega$, where $\iota:Y\xhookrightarrow{\quad} X$ denotes the inclusion. Consequently, the volume functions, the induced hypersurface measures, and the boundary integrals appearing in conditions (\textit{i}) and (\textit{ii}) are the same whether $f$ is regarded as a map into $Y$ or into $X$. Thus the same map satisfies both subexponential growth conditions as a map to $X$, contradicting the $p$-cyclic hyperbolicity of $X$.
\end{proof}
\begin{rmk}
Combining the preceding proposition with the fact that complex tori $\T$ are not $p$-cyclically hyperbolic for any $p\leq\dim_{\C}\T$, we obtain the following useful consequence: if a compact complex manifold $X$ contains an abelian submanifold $A\subset X$ with $\dim_{\C}A\geq p$, then $X$ is not $p$-cyclically hyperbolic. In particular, this applies to Kuga manifolds: since their fibers are abelian varieties of complex dimension $g$, every Kuga manifold fails to be $p$-cyclically hyperbolic for $p\leq g$, as shown above.
\end{rmk}
\hspace{2pt} We next record the invariance of $p$-cyclic hyperbolicity under finite étale covers.
\begin{prop}
Let $\pi:Y\longrightarrow X$ be a finite étale cover of compact complex manifolds. Then $X$ is $p$-cyclically hyperbolic if and only if $Y$ is $p$-cyclically hyperbolic.
\end{prop}
\begin{proof}
Let $\omega$ be a Hermitian metric on $X$, and equip $Y$ with the Hermitian metric $\pi^*\omega$.

Suppose first that $Y$ is not $p$-cyclically hyperbolic. Then there exists a non-degenerate holomorphic map $f:\C^p\longrightarrow Y$ satisfying conditions (\textit{i}) and (\textit{ii}) of subexponential growth with respect to $\pi^*\omega$. The composition $\pi\circ f:\C^p\longrightarrow X$ is again non-degenerate, since $\pi$ is locally biholomorphic. Moreover, $(\pi\circ f)^*\omega=f^*(\pi^*\omega)$. Thus the volume functions, the induced hypersurface measures, and the boundary integrals associated with $f$ are exactly the same whether $f$ is regarded as a map to $Y$ or $\pi\circ f$ as a map to $X$. Hence $\pi\circ f$ satisfies both subexponential growth conditions, and $X$ is not $p$-cyclically hyperbolic.

Conversely, suppose that $X$ is not $p$-cyclically hyperbolic. Let $f:\C^p\longrightarrow X$ be a non-degenerate holomorphic map satisfying conditions (\textit{i}) and (\textit{ii}) of subexponential growth with respect to $\omega$. Consider the fiber product $Y_f:=\C^p\times_XY$ and the induced map $Y_f\longrightarrow\C^p$. Since $\pi$ is finite étale, this is a finite étale cover of $\C^p$. As $\C^p$ is simply connected, this covering is trivial. In particular, there exists a holomorphic lift $\widetilde{f}:\C^p\longrightarrow Y$ such that $\pi\circ\widetilde{f}=f$. Since $\pi$ is locally biholomorphic, $\widetilde{f}$ is non-degenerate. Furthermore, $\widetilde{f}^*(\pi^*\omega)=f^*\omega$. Therefore the volume functions and boundary integrals for $\widetilde{f}$ with respect to $\pi^*\omega$ coincide exactly with those of $f$ with respect to $\omega$. Thus $\widetilde{f}$ satisfies conditions (\textit{i}) and (\textit{ii}) of subexponential growth, and $Y$ is not $p$-cyclically hyperbolic.
\end{proof}
\begin{rmk}
\hspace{2pt} A secondary Kodaira surface admits a primary Kodaira surface as a finite unramified cover. Since primary Kodaira surfaces are not $2$-cyclically hyperbolic, it follows by the preceding proposition that secondary Kodaira surfaces are not $2$-cyclically hyperbolic either. Likewise, every secondary Hopf surface admits a finite unramified cover which is a primary Hopf surface. Since we have established that neither diagonal nor non-diagonal primary Hopf surfaces are $2$-cyclically hyperbolic, the preceding proposition implies that secondary Hopf surfaces are not $2$-cyclically hyperbolic either. Hence, all the cases in Table~\ref{tab:surface-classification} are settled, and the corresponding $2$-cyclic hyperbolicity properties are summarized below:
\[
\begin{array}{c|c|c}
\text{base }B & \text{orbifold type} & \text{resulting case}\\ \hline
g(B)\geq2 & \text{hyperbolic} & 2\text{-cyclically hyperbolic}\\
g(B)=1,\ \Delta\neq0 & \text{hyperbolic} & 2\text{-cyclically hyperbolic}\\
g(B)=1,\ \Delta=0 & \text{Euclidean} & \text{not }2\text{-cyclically hyperbolic}\\
g(B)=0,\ \chi_{\mathrm{orb}}<0 & \text{hyperbolic} & 2\text{-cyclically hyperbolic}\\
g(B)=0,\ \chi_{\mathrm{orb}}=0 & \text{Euclidean} & \text{not }2\text{-cyclically hyperbolic}\\
g(B)=0,\ \chi_{\mathrm{orb}}>0 & \text{spherical} & \text{not }2\text{-cyclically hyperbolic}.
\end{array}
\]
\end{rmk}
\hspace{2pt} We investigate the behaviour of $p$-cyclic hyperbolicity under products. First, we have:
\begin{cl}
Let $X$ be a Kobayashi hyperbolic compact complex manifold of complex dimension $n$. Then $X$ is $p$-cyclically hyperbolic for every $1\leq p\leq n$. \label{25}
\end{cl}
\begin{proof}
Fix $1\leq p\leq n$ and suppose that $f:\C^p\longrightarrow X$ is non-degenerate at some point $z\in\C^p$. Since $df_z$ is injective, its restriction to every complex line $L\subset\C^p$ passing through $z$ is nonzero. Hence $f_{|L}:L\simeq\C\longrightarrow X$ is non-constant for every such line. This contradicts Kobayashi hyperbolicity of $X$. Thus there is no non-degenerate holomorphic map $\C^p\longrightarrow X$, and in particular none satisfying the two subexponential growth conditions. Therefore $X$ is $p$-cyclically hyperbolic.
\end{proof}
\hspace{2pt} The same claim gives a product result when one factor is Kobayashi hyperbolic.
\begin{prop}
Let $X$ be a $p$-cyclically hyperbolic compact complex manifold and let $Y$ be a Kobayashi hyperbolic compact complex manifold. Then $X\times Y$ is $p$-cyclically hyperbolic.
\end{prop}
\begin{proof}
Let $\omega_X$ and $\omega_Y$ be Hermitian metrics on $X$ and $Y$, respectively, and equip $X\times Y$ with the product metric $\omega=\operatorname{pr}_X^*\omega_X+\operatorname{pr}_Y^*\omega_Y$. Suppose that $F=(f,g):\C^p\longrightarrow X\times Y$ is non-degenerate at some point and satisfies conditions~(\textit{i}) and~(\textit{ii}). Since $Y$ is Kobayashi hyperbolic, $g$ is constant by the preceding claim, hence $F^*\omega=f^*\omega_X$. In particular, the volume function and the boundary integral occurring in conditions~(\textit{i}) and~(\textit{ii}) are exactly those of $f$ with respect to $\omega_X$. Moreover, $dF=(df,0)$, so the non-degeneracy of $F$ implies that of $f$. Thus $f:\C^p\longrightarrow X$ is a non-degenerate holomorphic map satisfying both subexponential growth conditions, contradicting the $p$-cyclic hyperbolicity of $X$.
\end{proof}
\hspace{2pt} This motivates a more general study of the behaviour of $p$-cyclic hyperbolicity under products. Before addressing this question, we establish a complementary result concerning the construction of holomorphic maps with subexponential growth into product manifolds.
\begin{prop}
Let $(X,\omega_X)$ and $(Y,\omega_Y)$ be compact Hermitian manifolds. Suppose that there exist holomorphic maps $f:\C^p\longrightarrow X$ and $g:\C^q\longrightarrow Y$, non-degenerate at the origin, satisfying condition~(\textit{i}) and such that: $\displaystyle\liminf_{r\longrightarrow+\infty}\frac{\log V_{\omega_X,f}(r)+\log V_{\omega_Y,g}(r)}{r}=0$. Then $X\times Y$ is not $(p+q)$-cyclically hyperbolic. In particular, this conclusion holds whenever both $f$ and $g$ have at most polynomial volume growth. \label{13}
\end{prop}
\begin{proof}
Equip $X\times Y$ with the product Hermitian metric $\omega=\operatorname{pr}_X^*\omega_X+\operatorname{pr}_Y^*\omega_Y$ and consider the holomorphic map $\Phi:\C^{p+q}\longrightarrow X\times Y$ defined by $\Phi(z,w)=(f(z),g(w))$. Clearly, $\Phi$ is non-degenerate at the origin. Moreover, denoting by $h_f$ and $h_g$ the Hermitian matrices of $f^*\omega_X$ and $g^*\omega_Y$, respectively, the Hermitian matrix of $\Phi^*\omega$ is given by:
\[
h_\Phi=\begin{pmatrix}h_f&0\\0&h_g\end{pmatrix}.
\]
In particular, $\det h_\Phi=\det h_f\det h_g$. By Fubini's theorem, we obtain:
\[
V_{\omega,\Phi}(r)=\int_{\B_r\subset\C^q}V_{\omega_X,f}\left(\sqrt{r^2-|w|^2}\right)\frac{(g^*\omega_Y)^q}{q!}\leq V_{\omega_X,f}(r)V_{\omega_Y,g}(r).
\]
Since the volume functions are non-decreasing, it follows that:
\[
F_{\omega,\Phi}(r)=\int_0^r V_{\omega,\Phi}(t)\,dt\leq rV_{\omega_X,f}(r)V_{\omega_Y,g}(r).
\]
By hypothesis, $\displaystyle\frac{\log V_{\omega_X,f}(r_j)+\log V_{\omega_Y,g}(r_j)}{r_j}\longrightarrow0$ for some sequence $(r_j)_j$ tending to $+\infty$. Consequently, for every $\lambda>0$, we have:
\[
\limsup_{r\longrightarrow+\infty}\left(\frac{r}{\lambda}-\log F_{\omega,\Phi}(r)\right)\geq\lim_{j\longrightarrow+\infty}\left(\frac{r_j}{\lambda}-\log r_j-\log V_{\omega_X,f}(r_j)-\log V_{\omega_Y,g}(r_j)\right)=+\infty.
\]
Thus condition~(\textit{ii}) is satisfied. We now verify condition~(\textit{i}). The block-diagonal structure of $h_\Phi$ gives:
\[
\operatorname{cof}(h_\Phi)=\begin{pmatrix}\det(h_g)\operatorname{cof}(h_f)&0\\0&\det(h_f)\operatorname{cof}(h_g)\end{pmatrix}.
\]
For fixed $w\in\B_r^q\subset\C^q$, putting $\rho(w):=\sqrt{r^2-|w|^2}$, the corresponding slice of $\Sp_r$ is the Euclidean sphere of radius $\rho(w)$ in $\C^p$. By the Euclidean coarea formula, the hypersurface measure decomposes as: $\displaystyle dS_{\mathrm{eucl}}=\frac{r}{\rho(w)}dS_{\mathrm{eucl},\rho(w)}\,dV_{\mathrm{eucl}}(w)$. This decomposition holds outside the set $\{(z,w)\in\Sp_r:z=0\}$, which has zero Euclidean hypersurface measure. Moreover, on each such slice, we have: $\displaystyle\operatorname{cof}(h_f)\left(\frac{z}{r},\frac{z}{r}\right)=\frac{\rho(w)^2}{r^2}\operatorname{cof}(h_f)\left(\frac{z}{\rho(w)},\frac{z}{\rho(w)}\right)$. And since $\displaystyle 2r\cdot\frac{r}{\rho(w)}\cdot\frac{\rho(w)^2}{r^2}=2\rho(w)$, applying the cofactor formula to each of the two diagonal blocks and integrating over the corresponding slices yields:
\[
I_{\omega,\Phi}(r)=\int_{\B_r^q}I_{\omega_X,f}\left(\sqrt{r^2-|w|^2}\right)\frac{(g^*\omega_Y)^q}{q!}+\int_{\B_r^p}I_{\omega_Y,g}\left(\sqrt{r^2-|z|^2}\right)\frac{(f^*\omega_X)^p}{p!}.
\]
Since $f$ and $g$ are non-degenerate at the origin, their pullback metrics are uniformly equivalent to the Euclidean metrics in sufficiently small neighbourhoods of the respective origins. Hence, by the volume formula and the cofactor formula, there exist constants $c,C>0$ such that, for all sufficiently small $t>0$: $\displaystyle V_{\omega_X,f}(t)\geq ct^{2p}$, $\displaystyle I_{\omega_X,f}(t)\leq Ct^{2p}$, $\displaystyle V_{\omega_Y,g}(t)\geq ct^{2q}$, and $\displaystyle I_{\omega_Y,g}(t)\leq Ct^{2q}$. Combining these local estimates with condition~(\textit{i}) for $f$ and $g$, and using the continuity of the volume functions and boundary integrals together with the positivity of the volume functions on $(0,+\infty)$, we infer that there exists a constant $C_1>0$ such that, for every $t>0$: $\displaystyle I_{\omega_X,f}(t)\leq C_1(1+t)V_{\omega_X,f}(t)$, and $\displaystyle I_{\omega_Y,g}(t)\leq C_1(1+t)V_{\omega_Y,g}(t)$. Consequently:
\[
\begin{aligned}
I_{\omega,\Phi}(r)&\leq C_1(1+r)\left(\int_{\B_r^q}V_{\omega_X,f}\left(\sqrt{r^2-|w|^2}\right)\frac{(g^*\omega_Y)^q}{q!}\right.\left.+\int_{\B_r^p}V_{\omega_Y,g}\left(\sqrt{r^2-|z|^2}\right)\frac{(f^*\omega_X)^p}{p!}\right)\\ &=2C_1(1+r)V_{\omega,\Phi}(r)
\end{aligned}
\]
by Fubini's theorem. This gives $I_{\omega,\Phi}(r)\leq4C_1rV_{\omega,\Phi}(r)$, $\forall r\geq1$, yielding condition~(\textit{i}).
\end{proof}
\begin{rmk}
The growth assumption in the preceding proposition is automatically satisfied whenever both $f$ and $g$ satisfy condition~(\textit{ii}) and at least one of them has at most polynomial volume growth. Indeed, assuming without loss of generality that $g$ has at most polynomial volume growth, we have: $\displaystyle\liminf_{r\longrightarrow+\infty}\frac{\log V_{\omega_X,f}(r)}{r}=0$, and $\displaystyle\lim_{r\longrightarrow+\infty}\frac{\log V_{\omega_Y,g}(r)}{r}=0$. Consequently: $\displaystyle\liminf_{r\longrightarrow+\infty}\frac{\log V_{\omega_X,f}(r)+\log V_{\omega_Y,g}(r)}{r}=0$. It is worth noting that condition~(\textit{ii}) for both maps separately does not immediately yield this estimate, since the sequences along which the respective quotients converge to zero need not coincide.
\end{rmk}
\hspace{2pt} In the opposite direction, it is natural to ask whether cyclic hyperbolicity of the two factors implies cyclic hyperbolicity of their product in an appropriate degree. The expected degree is suggested by the following elementary rank argument. Suppose that $X$ and $Y$ admit no non-degenerate holomorphic maps from $\C^p$ and $\C^q$, respectively. Then, for every holomorphic map $F=(f,g):\C^{p+q-1}\longrightarrow X\times Y$, we have: $\displaystyle\operatorname{rank}_\C(df)\leq p-1$, $\displaystyle\operatorname{rank}_\C(dg)\leq q-1$. Indeed, if either of these inequalities failed at some point, restricting the corresponding map to a suitable affine complex subspace would yield a non-degenerate holomorphic map from $\C^p$ to $X$ or from $\C^q$ to $Y$. Consequently: $\displaystyle\operatorname{rank}_\C(dF)\leq\operatorname{rank}_\C(df)+\operatorname{rank}_\C(dg)\leq p+q-2$. Thus $F$ is everywhere degenerate, and $X\times Y$ is $(p+q-1)$-cyclically hyperbolic. This observation, together with the preceding product results, motivates the following conjecture:
\begin{conj}
Let $X$ and $Y$ be compact complex manifolds which are $p$-cyclically hyperbolic and $q$-cyclically hyperbolic, respectively. Then $X\times Y$ is $(p+q-1)$-cyclically hyperbolic.
\end{conj}
\hspace{2pt} The proposed degree $p+q-1$ is optimal in the following sense: Let $E$ be an elliptic curve and let $C$ be a compact Riemann surface of genus at least two. The manifolds $X=E^{p-1}\times C$ and $Y=E^{q-1}\times C$ are $p$-cyclically hyperbolic and $q$-cyclically hyperbolic, respectively, since every holomorphic map from a complex Euclidean space into either manifold is constant in the hyperbolic factor. However, their product $\displaystyle X\times Y\simeq E^{p+q-2}\times C\times C$ is not $(p+q-2)$-cyclically hyperbolic whenever $p+q\geq3$, as witnessed by the universal covering map of the complex torus $E^{p+q-2}$ composed with its natural inclusion in $X\times Y$.

\begin{rmk}
The case $q=1$ (or, by symmetry, $p=1$) is covered by the preceding proposition. For $p,q\geq2$, suppose that there exists a non-degenerate holomorphic map $\Phi=(f,g):\C^{p+q-1}\longrightarrow X\times Y$ satisfying both subexponential growth conditions. The inequality $\operatorname{rank}_\C(d\Phi)\leq\operatorname{rank}_\C(df)+\operatorname{rank}_\C(dg)$ ensures that, at a point of non-degeneracy of $\Phi$, either $df$ has rank at least $p$ or $dg$ has rank at least $q$. Thus a suitable affine restriction of one of the projections yields a non-degenerate holomorphic map from $\C^p$ to $X$ or from $\C^q$ to $Y$. The difficulty, however, lies in transferring the growth conditions from $\Phi$ to such a restriction. Indeed, with respect to the product Hermitian metric, the Hermitian matrix of $\Phi^*\omega$ is the sum of the matrices of $f^*\omega_X$ and $g^*\omega_Y$. Its determinant and cofactors involve mixed contributions from both projections, so that the ambient volume and boundary estimates do not directly yield the corresponding estimates for either restricted projection. In particular, condition~(\textit{i}) requires a comparison between the boundary integral and the volume of the same restricted map, which cannot be deduced from the rank argument alone. Moreover, this conjecture is closely related to the monotonicity of $p$-cyclic hyperbolicity. Indeed, taking $q=2$ and choosing $Y$ to be a Kobayashi hyperbolic compact complex manifold of dimension at least two, a positive answer would imply that $X\times Y$ is $(p+1)$-cyclically hyperbolic whenever $X$ is $p$-cyclically hyperbolic. Composing any non-degenerate holomorphic map from $\C^{p+1}$ to $X$ with the natural inclusion $X\simeq X\times\{y_0\}\subset X\times Y$ would then show that $X$ itself is $(p+1)$-cyclically hyperbolic. This observation motivates the study of the monotonicity conjecture undertaken in the following subsection.   
\end{rmk}

\subsection{Monotonicity of \textit{p}-cyclic hyperbolicity}
\hspace{2pt} In our previous work \cite[Problem~2]{khelifati2026deformations}, we raised the question of whether cyclic hyperbolicity is monotone with respect to the degree. We return to this problem in the present setting, which includes the maximal degree $p=n$, and formulate it as follows.
\begin{conj}
Let $X$ be a compact complex manifold of complex dimension $n$ and let $1\leq p\leq n-1$. If $X$ is $p$-cyclically hyperbolic, then $X$ is $(p+1)$-cyclically hyperbolic.
\end{conj}
\hspace{2pt} The case $p=1$ has already been settled in Claim~\ref{25}. We investigate the conjecture by contraposition: Given a holomorphic map $\Phi:\C^{p+1}\longrightarrow X$ which is non-degenerate at some point and has subexponential growth, we seek a holomorphic map from $\C^p$ to $X$ with the same properties. 

\hspace{2pt} \textbf{Preliminary estimates in the Hermitian setting.} Let $f:\C^k\longrightarrow X$ be a holomorphic map which is non-degenerate at some point, and let $h$ denote the Hermitian matrix of $f^*\omega$ in the standard coordinates on $\C^k$. For $0\leq j\leq k$, let $\sigma_j(h)$ denote the $j$-th elementary symmetric polynomial in the eigenvalues of $h$, with $\sigma_0(h)=1$. We define the \textbf{auxiliary energy}: $\displaystyle E_{\omega,f}(r):=\int_{\B_r}\sigma_{k-1}(h)\,dV_{\mathrm{eucl}}$. The identity $\sigma_{k-1}(h)=\operatorname{tr}(\operatorname{cof}(h))$ holds also at critical points, by polynomial continuation from positive definite matrices.
\begin{lem}
Let $(X,\omega)$ be a compact Hermitian manifold and let $f:\C^k\longrightarrow X$ be holomorphic and non-degenerate at some point. Then there exists a constant $C>0$ such that$:$
\[
|I_{\omega,f}(r)-4E_{\omega,f}(r)|\leq C\left(V_{\omega,f}(r)\int_0^r tI_{\omega,f}(t)\,dt\right)^{1/2},
\]
for every $r>0$. Moreover$:$
\[
|I_{\omega,f}(r)-4E_{\omega,f}(r)|\leq Cr\sqrt{V_{\omega,f}(r)E_{\omega,f}(r)}.
\]
\end{lem}
\begin{proof}
Put $T:=f^*\omega$, $\Psi:=\dfrac{T^{k-1}}{(k-1)!}$ and $d^c:=\dfrac{i}{2}(\bar\partial-\partial)$. Then Hermitian linear algebra gives $\displaystyle\Psi\wedge\omega_{\mathrm{eucl}}=\sigma_{k-1}(h)\,dV_{\mathrm{eucl}}$. On the regular locus of $f$, the restriction of $\displaystyle\Psi\wedge d^c\beta$ to $\Sp_r$, with its natural boundary orientation, is $\dfrac{1}{2}|d\beta|_T\,d\sigma_{\omega,f,r}$. Indeed, this follows by completing the unit $T$-normal to the sphere to a unitary frame, using $d^c\beta=-\dfrac{1}{2}d\beta\circ J$. The critical locus intersects every sphere in a set of zero Euclidean hypersurface measure, and the form $\Psi\wedge d^c\beta$ is smooth everywhere. Hence, by Stokes' theorem:
\[
\frac12 I_{\omega,f}(r)=\int_{\Sp_r}\Psi\wedge d^c\beta=\int_{\B_r}\Psi\wedge dd^c\beta+\int_{\B_r}d\Psi\wedge d^c\beta=2E_{\omega,f}(r)+\int_{\B_r}d\Psi\wedge d^c\beta.
\]
Since $\displaystyle d\Psi=f^*d\left(\frac{\omega^{k-1}}{(k-1)!}\right)$ and $X$ is compact, the norm $|d\Psi|_T$ is uniformly bounded on the regular locus of $f$; the differential of $f$ is an isometric embedding there with respect to $T$ and $\omega$. Thus the Cauchy--Schwarz inequality gives:
\[
\left|\int_{\B_r}d\Psi\wedge d^c\beta\right|\leq C\sqrt{V_{\omega,f}(r)}\left(\int_{\B_r}|d^c\beta|_T^2\frac{T^k}{k!}\right)^{1/2},
\]
where the integrand in the last integral is initially understood on the regular locus. There, $|d^c\beta|_T^2=h^{-1}(z,z)$, so its product with the volume density extends continuously across the critical locus as $\operatorname{cof}(h)(z,z)$. Using the cofactor formula and polar coordinates, we get:
\[
\int_{\B_r}|d^c\beta|_T^2\frac{T^k}{k!}=\int_{\B_r}\operatorname{cof}(h)(z,z)\,dV_{\mathrm{eucl}}=\int_0^r t^2\left(\int_{\Sp_t}\operatorname{cof}(h)(\nu,\nu)\,dS_{\mathrm{eucl}}\right)dt=\frac12\int_0^r tI_{\omega,f}(t)\,dt.
\]
This proves the first inequality. On the other hand, positivity of the cofactor matrix gives $\operatorname{cof}(h)(z,z)\leq |z|^2\sigma_{k-1}(h)$, hence $\displaystyle\int_{\B_r}|d^c\beta|_T^2T^k/k!\leq r^2E_{\omega,f}(r)$, yielding the second inequality.
\end{proof}
\begin{cor}
If $f$ satisfies condition~$($i$)$, then there exists a constant $C>0$ such that: $\displaystyle E_{\omega,f}(r)\leq Cr^{3/2}V_{\omega,f}(r)$ for all sufficiently large $r$.
\end{cor}
\begin{proof}
Absorbing the integral in condition~(\textit{i}) over the remaining bounded interval into the constant, we obtain $\int_0^r tI_{\omega,f}(t)\,dt\leq C_2r^2F_{\omega,f}(r)$, $\forall r\gg1$. The preceding lemma gives: $\displaystyle 4E_{\omega,f}(r)\leq C_1rV_{\omega,f}(r)+C_3r\sqrt{V_{\omega,f}(r)F_{\omega,f}(r)}$. Since $F_{\omega,f}(r)\leq rV_{\omega,f}(r)$, the result follows.
\end{proof}
\begin{rmk}
If $d((f^*\omega)^{k-1})=0$, the error term in the Stokes formula vanishes, and we recover the identity $I_{\omega,f}(r)=4E_{\omega,f}(r)$. In the general Hermitian case, the second inequality of the preceding lemma shows that if $E_{\omega,f}(r)\leq CV_{\omega,f}(r)$, $\forall r\gg1$, condition~(\textit{i}) holds.
\end{rmk}
\hspace{2pt} \textbf{Inheritance of condition~(\textit{ii}) by affine slices.}
The preceding estimates allow us to settle the volume-growth part of the slicing problem:

\begin{prop}
Let $(X,\omega)$ be a compact Hermitian manifold and let $\Phi:\C^{p+1}\longrightarrow X$ be holomorphic, non-degenerate at some point and of subexponential growth. Fix an orthogonal decomposition $\C^{p+1}=\C^p\times\C$. Then, for almost every $w\in\C$, the map $\Phi_w:\C^p\longrightarrow X$, $\Phi_w(z):=\Phi(z,w)$, is non-degenerate at some point and satisfies condition~$($ii$)$.
\end{prop}
\begin{proof}
Let $h$ denote the Hermitian matrix of $\Phi^*\omega$ and let $h_w$ denote its principal submatrix corresponding to the first $p$ coordinates. Since $h$ is positive semidefinite, $\det h_w\leq\sigma_p(h)$. Fix $R>0$. By Fubini's theorem, for every $r\geq2R$:
\[
\int_{|w|<R}V_{\omega,\Phi_w}(r/2)\,dA(w)\leq\int_{\B_r\subset\C^{p+1}}\sigma_p(h)\,dV_{\mathrm{eucl}}=E_{\omega,\Phi}(r).
\]
By the preceding energy estimate, the right-hand side is at most $Cr^{3/2}V_{\omega,\Phi}(r)$, $\forall r\gg 1$. Since $\Phi$ satisfies condition~(\textit{ii}), there exists a sequence $(r_j)_j$ tending to $+\infty$, with $r_j\geq j^2$, such that $\log V_{\omega,\Phi}(r_j)/r_j\longrightarrow0$. Put: $\displaystyle A_j:=\{w\in\C:|w|<R,\ V_{\omega,\Phi_w}(r_j/2)>Cj^2r_j^{3/2}V_{\omega,\Phi}(r_j)\}$. Chebyshev's inequality gives $\operatorname{Area}_{\mathrm{eucl}}(A_j)\leq j^{-2}$ for sufficiently large $j$. By the Borel--Cantelli lemma, for almost every $w$ in the disc $|w|<R$, we have: $\displaystyle V_{\omega,\Phi_w}(r_j/2)\leq Cj^2r_j^{3/2}V_{\omega,\Phi}(r_j)$, for all sufficiently large $j$. For such $w$ with non-degenerate $\Phi_w$, we obtain:
\[
\liminf_{r\longrightarrow+\infty}\frac{\log V_{\omega,\Phi_w}(r)}{r}\leq\limsup_{j\longrightarrow+\infty}\frac{\log C+2\log j+\frac32\log r_j+\log V_{\omega,\Phi}(r_j)}{r_j/2}=0.
\]
Hence condition~(\textit{ii}) follows. Finally, choose a point $(z_0,w_0)$ at which $\Phi$ is non-degenerate. The holomorphic section of the pullback of $\Lambda^pT^{1,0}X$ given by $\displaystyle w\longmapsto\bigwedge_{i=1}^p\frac{\partial\Phi}{\partial z_i}(z_0,w)$ is non-zero at $w_0$. Its zero set is discrete in $\C$. Therefore $\Phi_w$ is non-degenerate for all $w$ outside this discrete set. Letting $R$ range over the positive integers proves the assertion.
\end{proof}

\hspace{2pt} The difficulty is consequently the boundary estimate in condition~(\textit{i}). The ambient energy involves the $p$-dimensional minors of $\Phi^*\omega$, whereas the energy on a $p$-dimensional slice involves its $(p-1)$-dimensional minors. The following example shows that the resulting loss of control is genuine, rather than merely a limitation of the preceding estimates.

\smallskip
\noindent\textbf{Failure of condition~(\textit{i}) on generic affine slices.}

\begin{prop}
For every $p\geq2$, there exist a compact K\"ahler manifold $(X,\omega)$ and a holomorphic map $\Phi:\C^{p+1}\longrightarrow X$, non-degenerate at the origin and of subexponential growth, with the following property: for almost every complex hyperplane direction in $\C^{p+1}$, the restriction of $\Phi$ to any fixed affine hyperplane with that direction, parametrized isometrically by $\C^p$, is non-degenerate but fails condition~(\textit{i}).
\end{prop}
\begin{proof}
Let $E$ be an elliptic curve and let $q:\C\longrightarrow E$ be its universal covering map. We choose its flat metric $\omega_E$ so that $q^*\omega_E=\dfrac{i}{2}dz\wedge d\bar z$. Consider $f:\C\longrightarrow\CP^1$, $f(z)=[1:\cos\sqrt z]$, and $g=q\circ G:\C\longrightarrow E$, where $G(0)=0$ and: $\displaystyle G'(z)=\sum_{k=0}^{+\infty}\frac{z^{3k}}{(4k)!}$. The function $\cos\sqrt z$ is entire, as is apparent from its power series. Write $a$ and $b$ for the pullback densities of $f$ and $g$, respectively, so that $f^*\omega_{\mathrm{FS}}=\dfrac{i}{2}a(z)\,dz\wedge d\bar z$, $g^*\omega_E=\dfrac{i}{2}b(z)\,dz\wedge d\bar z$, with $b=|G'|^2$. Both curves are non-degenerate at the origin.

\textit{Step 1. Area estimates.} Put $A(r):=\int_{|z|<r}a(z)\,dA(z)$. We claim that:
\[
c\frac{r^2}{(1+r^2)^{3/4}}\leq A(r)\leq C\frac{r^2}{(1+r^2)^{3/4}},\qquad r>0.
\]
The upper bound at infinity follows from Jensen's formula applied to the subharmonic function $\psi(z):=\log(1+|\cos\sqrt z|^2)$ on the disc of radius $2r$. Indeed, $\Delta\psi$ is a fixed positive multiple of $a$, and $|\cos\sqrt z|\leq e^{\sqrt{|z|}}$, so: $\displaystyle A(r)\leq C\left(\frac1{2\pi}\int_0^{2\pi}\psi(2re^{i\theta})\,d\theta-\psi(0)\right)\leq C'r^{1/2}$ for sufficiently large $r$. For the lower bound, take a small disc $D$ about zero in the affine chart of $\CP^1$. For every $w\in D$, the equation $\cos\zeta=w$ has a solution near each positive zero $\dfrac{\pi}{2}+k\pi$, with the distance to the zero bounded uniformly in $k$ and $w$. This follows, for instance, from the local inverse of $\sin$ at zero and the identity $\cos\left(\dfrac{\pi}{2}+k\pi+u\right)=(-1)^{k+1}\sin u$. Squaring these solutions gives at least $cr^{1/2}$ distinct solutions of $\cos\sqrt z=w$ in $|z|<r$, for all sufficiently large $r$. The area formula gives $A(r)\geq c'r^{1/2}$. The claimed two-sided estimate follows, since $a$ is positive near zero and $A$ is positive and continuous for $r>0$.

\textit{Step 2. A three-dimensional map with subexponential growth.} Consider $\Phi_0:\C^3\longrightarrow(\CP^1)^2\times E$ given by $\Phi_0(z_1,z_2,z_3)=(f(z_1),f(z_2),g(z_3))$, with the product K\"ahler metric $\omega_0$. Put:
\[
W(s):=\int_{\B_s\subset\C^2}a(z_1)a(z_2)\,dV_{\mathrm{eucl}}.
\]
Since $A(s/\sqrt2)^2\leq W(s)\leq A(s)^2$, Step~1 yields $cs^4/(1+s^2)^{3/2}\leq W(s)\leq Cs^4/(1+s^2)^{3/2}$. By orthogonality of Fourier modes: $\displaystyle\frac{1}{2\pi}\int_0^{2\pi}|G'(\sqrt t e^{i\theta})|^2\,d\theta=\sum_{k=0}^{+\infty}\frac{t^{3k}}{((4k)!)^2}$. Since the pullback metric is diagonal, Fubini's theorem gives: $\displaystyle V_{\omega_0,\Phi_0}(r)=\pi\sum_{k=0}^{+\infty}\frac{1}{((4k)!)^2}\int_0^{r^2}W(\sqrt{r^2-t})t^{3k}\,dt$. The inequality $|G'(z)|\leq e^{|z|^{3/4}}$ implies $V_{\omega_0,\Phi_0}(r)\leq Cr^3e^{2r^{3/4}}$ for large $r$, hence condition~(\textit{ii}). For the lower estimate, retain the term $k_r=\lfloor r^{3/4}/16\rfloor$ in the series and integrate over $r^2/4\leq t\leq r^2/2$. Using $(4k_r)!\leq(4k_r)^{4k_r}$, we obtain, for sufficiently large $r$:
\[
V_{\omega_0,\Phi_0}(r)\geq cr^3\frac{(r^2/4)^{3k_r}}{((4k_r)!)^2}\geq cr^3\left(\frac{r^6}{64(4k_r)^8}\right)^{k_r}\geq e^{c'r^{3/4}}.
\]
We next establish the boundary estimate. Since $\Phi_0^*\omega_0$ is closed, $I_{\omega_0,\Phi_0}(r)=4E_{\omega_0,\Phi_0}(r)$. The cofactor contribution obtained by omitting the third coordinate satisfies, for $r\gg 1$:
\[
\int_{\B_r\subset\C^3}a(z_1)a(z_2)\,dV_{\mathrm{eucl}}\leq\pi r^2W(r)\leq Cr^3.
\]
The two remaining contributions coincide by symmetry. For these terms we use the bound:
\[
\int_{\B_s\subset\C^2}a(z_1)\,dV_{\mathrm{eucl}}\leq\pi s^2A(s)\leq C\frac{s^4}{(1+s^2)^{3/4}}.
\]
Set $R=r^2$ and $\displaystyle D_k(R):=\int_0^R\frac{(R-t)^2t^{3k}}{(1+R-t)^{3/4}}\,dt$, $\displaystyle N_k(R):=\int_0^R\frac{(R-t)^2t^{3k}}{(1+R-t)^{3/2}}\,dt$. The Fourier identity then gives:
\[
E_{\omega_0,\Phi_0}(r)\leq C\left(r^3+\sum_{k=0}^{+\infty}\frac{D_k(r^2)}{((4k)!)^2}\right),\qquad V_{\omega_0,\Phi_0}(r)\geq c\sum_{k=0}^{+\infty}\frac{N_k(r^2)}{((4k)!)^2}.
\]
Let $\nu_k$ denote the probability measure with density proportional to $(R-t)^2t^{3k}$ on $(0,R)$. Direct integration gives $\displaystyle\int_0^R(R-t)\,d\nu_k=3R/(3k+4)$. Let $\mu_k$ be the probability measure obtained from $\nu_k$ by weighting by $(1+R-t)^{-3/4}$ and normalizing. This weighting cannot increase the mean of $R-t$: the covariance of $x$ and $(1+x)^{-3/4}$ is non-positive, as follows by integrating $(x-x')((1+x)^{-3/4}-(1+x')^{-3/4})\leq0$ against the product probability measure. Thus $\displaystyle\int_0^R(R-t)\,d\mu_k\leq3R/(3k+4)$. Jensen's inequality for the convex function $x\longmapsto(1+x)^{-3/4}$ yields:
\[
\frac{N_k(R)}{D_k(R)}=\int_0^R(1+R-t)^{-3/4}\,d\mu_k\geq\left(1+\frac{3R}{3k+4}\right)^{-3/4}.
\]
Consequently, $D_k(r^2)\leq CrN_k(r^2)$ whenever $k\geq r^{2/3}$ and $r\geq1$. For the other terms, using $D_k(r^2)\leq r^{6k+6}$, we have: $\displaystyle\sum_{0\leq k<r^{2/3}}\frac{D_k(r^2)}{((4k)!)^2}\leq e^{Cr^{2/3}\log r}=o(V_{\omega_0,\Phi_0}(r))$ as $r$ tends to infinity, by the exponential lower bound above. This proves $E_{\omega_0,\Phi_0}(r)\leq CrV_{\omega_0,\Phi_0}(r)$ for all sufficiently large $r$, and hence condition~(\textit{i}).

\textit{Step 3. Adding flat factors.} For $p\geq2$, put $X=(\CP^1)^2\times E^{p-1}$ equipped with the product K\"ahler metric $\omega$. Set $\Phi:\C^{p+1}\longrightarrow X$, $\Phi(z_1,\ldots,z_{p+1})=(f(z_1),f(z_2),g(z_3),q(z_4),\ldots,q(z_{p+1}))$. For $p=2$, $\Phi=\Phi_0$. For $p>2$, integrating over the additional flat variables $u\in\C^{p-2}$ gives:
\[
\begin{aligned}
V_{\omega,\Phi}(r)&=\int_{\B_r\subset\C^{p-2}}V_{\omega_0,\Phi_0}(\sqrt{r^2-|u|^2})\,dV_{\mathrm{eucl}}(u),\\
E_{\omega,\Phi}(r)&=\int_{\B_r\subset\C^{p-2}}E_{\omega_0,\Phi_0}(\sqrt{r^2-|u|^2})\,dV_{\mathrm{eucl}}(u)+(p-2)V_{\omega,\Phi}(r).
\end{aligned}
\]
The second identity follows by separating the cofactors associated with the first three directions from those associated with the flat directions. The estimate of Step~2 extends to $E_{\omega_0,\Phi_0}(t)\leq C(1+t)V_{\omega_0,\Phi_0}(t)$ for all $t>0$, using non-degeneracy at the origin for small $t$ and continuity on bounded intervals. Consequently $E_{\omega,\Phi}(r)\leq C'(1+r)V_{\omega,\Phi}(r)$, giving condition~(\textit{i}) by the divergence identity. Moreover, the additional flat variables contribute at most a polynomial factor to the upper volume bound, so condition~(\textit{ii}) also holds.

\textit{Step 4. Generic hyperplane directions.} Let $L(w)=Bw+b_0$ be an affine isometric embedding of $\C^p$ into $\C^{p+1}$, denote the rows of $B$ by $\ell_1,\ldots,\ell_{p+1}$, and set $M:=\|\ell_3\|$. Assuming $M>0$, put $v:=B^*e_3/M$. Then $|v|=1$ and $\ell_3(v)=M$. We consider the directions satisfying: $\displaystyle e^{2\pi ij/3}\ell_i(v)\notin[0,+\infty)$, $i\in\{1,2\}$, $j\in\{0,1,2\}$. These conditions hold for almost every hyperplane direction. Indeed, if $u$ is a complex unit normal, then $BB^*=I-uu^*$, and $\ell_i(v)=-u_i\overline{u_3}/M$ for $i=1,2$. The excluded directions satisfy either a coordinate vanishing condition or one of finitely many phase relations. Each such condition defines a set of measure zero in the Grassmannian, equipped with its unitary-invariant measure. In addition, the rows with indices $3,\ldots,p+1$ are linearly independent on the considered set of directions: a linear dependence between these rows would give an element of the one-dimensional space of relations between all rows of $B$, generated by $u^*$, with zero coefficients at indices $1,2$, which is impossible here.

\textit{Step 5. Incompatible concentrations of the metric densities.} Writing $\zeta=\sqrt z$, the density $a(z)$ is a fixed positive multiple of $|\sin\zeta|^2/(4|z|(1+|\cos\zeta|^2)^2)$. Then $a$ is globally bounded. Moreover, on any fixed closed angular sector avoiding the positive real axis, $|\operatorname{Im}\sqrt z|\geq c\sqrt{|z|}$. Since $|\cos\zeta|^2=\cos^2(\operatorname{Re}\zeta)+\sinh^2(\operatorname{Im}\zeta)$, this gives $a(z)\leq Ce^{-c\sqrt{|z|}}$ on such a sector for sufficiently large $|z|$. On the other hand, expanding the four exponentials gives the exact identity: $\displaystyle G'(z)=\frac14\sum_{j=0}^3e^{i^j\zeta}$, $\zeta^4=z^3$. Define $H(z):=\max_{\zeta^4=z^3}\operatorname{Re}\zeta$. It is continuous, satisfies $H(tz)=t^{3/4}H(z)$ for $t\geq0$, and $|G'(z)|\leq e^{H(z)}\leq e^{|z|^{3/4}}$. For non-zero $z$, equality $H(z)=|z|^{3/4}$ occurs precisely on the rays of arguments $0$, $2\pi/3$ and $4\pi/3$. Thus the function $w\longmapsto H(\ell_3(w))$ on the closed unit ball of $\C^p$ attains its maximum $M^{3/4}$ precisely at the three points $e^{2\pi ij/3}v$, $j=0,1,2$. By Step~4, there are neighbourhoods of these points in the closed unit ball on which the images under both $\ell_1$ and $\ell_2$ lie in compact subsets of $\C\setminus[0,+\infty)$. Hence, whenever $w/r$ belongs to these neighbourhoods, the fixed translations $(b_0)_i$ do not affect the decay estimate, and for large $r$: $\displaystyle a(\ell_i(w)+(b_0)_i)\leq Ce^{-c\sqrt r}$, $i=1,2$. Outside these neighbourhoods, compactness and the strictness of the maximum provide some $\delta>0$ such that, for sufficiently large $r$: $\displaystyle b(\ell_3(w)+(b_0)_3)\leq e^{2(M^{3/4}-\delta)r^{3/4}}$. Here we used homogeneity and continuity of $H$, together with $b_0/r\longrightarrow0$. On the whole ball $\B_r$, we also have the upper bound $b(\ell_3(w)+(b_0)_3)\leq e^{2(Mr+|(b_0)_3|)^{3/4}}\leq Ce^{2M^{3/4}r^{3/4}}$.

\textit{Step 6. Failure of condition~$(i)$.} Put $\varphi:=\Phi\circ L$. The Cauchy--Binet formula expresses the determinant of its pullback metric as a sum of non-negative constant multiples of products of $p$ of the $p+1$ densities: $a(\ell_1(w)+(b_0)_1)$, $a(\ell_2(w)+(b_0)_2)$, $b(\ell_3(w)+(b_0)_3)$, $1,\ldots,1$. Every product containing the third density must contain at least one of the first two, since there are only $p-1$ factors other than the first two. By Step~5, all such products are bounded above on $\B_r$ by $Ce^{2M^{3/4}r^{3/4}-c\sqrt r}$ for large $r$. Products not containing the third density are uniformly bounded. Consequently: $\displaystyle V_{\omega,\varphi}(r)\leq Cr^{2p}e^{2M^{3/4}r^{3/4}-c\sqrt r}$. On the other hand, the term in the Cauchy--Binet expansion of $\sigma_{p-1}(h_\varphi)$ corresponding to the rows $3,\ldots,p+1$ is a strictly positive constant multiple of $b(\ell_3(w)+(b_0)_3)$, by the independence established in Step~4. On the Euclidean ball of radius $1$ centred at $(r-2)v$, which is contained in $\B_r$ for large $r$, we have $\ell_3(w)+(b_0)_3=Mr+O(1)$. In the exponential formula for $G'$, the fourth root of $z^3$ close to the positive real axis has real part $(Mr)^{3/4}+O(r^{-1/4})$, whereas the other three roots have real parts bounded above independently of $r$. The term corresponding to the first root therefore dominates the other three, uniformly on this ball, giving $b(\ell_3(w)+(b_0)_3)\geq ce^{2M^{3/4}r^{3/4}}$. Integrating the indicated cofactor over the ball yields: $\displaystyle E_{\omega,\varphi}(r)\geq c'e^{2M^{3/4}r^{3/4}}$. The map $\varphi$ is non-degenerate at some point: choose $p$ independent rows of $B$, and avoid the proper analytic subsets where one of the corresponding nonconstant curves is critical. Since $\varphi^*\omega$ is closed, the divergence identity gives $I_{\omega,\varphi}(r)=4E_{\omega,\varphi}(r)$. Therefore: $\displaystyle\frac{I_{\omega,\varphi}(r)}{rV_{\omega,\varphi}(r)}\geq c''\frac{e^{c\sqrt r}}{r^{2p+1}}\longrightarrow+\infty$. This proves the claim for every $p\geq2$.
\end{proof}
\begin{rmk}
The preceding example does not disprove the monotonicity conjecture. Indeed, the target contains $\CP^1\times E^{p-1}$, which admits a product witness given by the exponential curve into $\CP^1$ and the universal covering map of $E^{p-1}$, as follows from the preceding product proposition. The example establishes only that almost-everywhere inheritance of condition~(\textit{i}) fails, even for K\"ahler targets. In particular, proving the conjecture requires more than the selection of a generic affine hyperplane.
\end{rmk}
\hspace{2pt} \textbf{Selection of slices and compactness.} The preceding example motivates replacing a fixed affine slice by a sequence of slices and suitable centres, followed by passage to an entire limit. The following result gives a sufficient mean-density hypothesis for this procedure.
\begin{prop}
Let $(X,\omega)$ be a compact Hermitian manifold and let $\Phi:\C^m\longrightarrow X$ be holomorphic with bounded differential. Let $1\leq p\leq m$ and let $h$ be the Hermitian matrix of $\Phi^*\omega$. If $:$ $\displaystyle\limsup_{r\longrightarrow+\infty}\sup_{a\in\C^m}\frac1{r^{2m}}\int_{\B_r(a)}\sigma_p(h)\,dV_{\mathrm{eucl}}>0$, then $X$ is not $p$-cyclically hyperbolic.
\end{prop}
\begin{proof}
Choose sequences $(r_j)_j$, $(a_j)_j$, with $r_j\longrightarrow+\infty$ and $a_j\in\C^m$, such that the integral in the hypothesis is at least $cr_j^{2m}$ for a fixed $c>0$. Since $\sigma_p(h)$ is the sum of the principal minors of order $p$, after extracting a subsequence and permuting the complex coordinates we may assume that the principal submatrix $h'$ corresponding to the first $p$ coordinates satisfies:
\[
\int_{\B_{r_j}(a_j)}\det h'\,dV_{\mathrm{eucl}}\geq c_1r_j^{2m}.
\]
Enclosing each ball in a product of Euclidean cubes of side length $2r_j$ in $\C^p\times\C^{m-p}$ and applying Fubini's theorem, we obtain affine restrictions $f_j:\C^p\longrightarrow X$ of $\Phi$ and cubes $Q_j\subset\C^p$ of side length $2r_j$ such that $\displaystyle\mu_j(Q_j)\geq c_2\operatorname{Vol}_{\mathrm{eucl}}(Q_j)$, where $\mu_j:=(f_j^*\omega)^p/p!$. If $p=m$, no transverse integration is needed. The differentials of all $f_j$ are uniformly bounded. Subdivide $Q_j$ into dyadic subcubes and call a subcube $Q$ bad if its measure is strictly smaller than $c_2/2$ times its Euclidean volume. The maximal bad subcubes are pairwise disjoint, up to their boundaries, and have total $\mu_j$-measure at most $\dfrac{c_2}{2}\operatorname{Vol}_{\mathrm{eucl}}(Q_j)$. Since $\mu_j$ is absolutely continuous, the dyadic boundaries have zero $\mu_j$-measure. Thus there exists a point $b_j\in Q_j$ outside the union of the bad subcubes and all dyadic boundaries. Every dyadic subcube containing $b_j$ then has $\mu_j$-measure at least $\dfrac{c_2}{2}$ times its Euclidean volume. For every $0<r\leq r_j$, one can choose such a subcube contained in $\B_r(b_j)$ and whose side length is bounded below by a positive dimensional constant times $r$, by choosing the largest dyadic side length not exceeding $r/\sqrt{2p}$. Consequently: $\displaystyle\mu_j(\B_r(b_j))\geq c_3r^{2p}$, $0<r\leq r_j$, with $c_3>0$ independent of $j$. The translated maps $\widehat f_j(z):=f_j(z+b_j)$ have uniformly bounded differentials. By compactness of $X$, the Arzel\`a--Ascoli theorem and a diagonal extraction yield a subsequence converging locally uniformly to a holomorphic map $f:\C^p\longrightarrow X$, with convergence of the differentials on compact subsets by the Cauchy estimates in local holomorphic coordinates. Passing to the limit gives $V_{\omega,f}(r)\geq c_3r^{2p}$ for every $r>0$, so $f$ is non-degenerate. The boundedness of its differential gives $V_{\omega,f}(r)\leq C_1r^{2p}$. This yields: $\displaystyle I_{\omega,f}(r)\leq C_2r\operatorname{Area}_{\mathrm{eucl}}(\Sp_r)\leq C_3r^{2p}\leq\frac{C_3}{c_3}V_{\omega,f}(r)$. Thus $X$ is not $p$-cyclically hyperbolic.
\end{proof}
\begin{cor}
Let $(X,\omega)$ be a compact Hermitian manifold. If there exists a holomorphic map $\Phi:\C^{p+1}\longrightarrow X$ with bounded differential such that $\limsup_{r\longrightarrow+\infty}r^{-2p-2}V_{\omega,\Phi}(r)>0$, then $X$ is not $p$-cyclically hyperbolic.
\end{cor}
\begin{proof}
Boundedness of the differential gives a uniform upper bound for the eigenvalues of the Hermitian matrix $h$ of $\Phi^*\omega$. Consequently $\det h\leq C\sigma_p(h)$, and the conclusion follows from the preceding proposition.
\end{proof}
\hspace{2pt} The positive mean-density hypothesis in the preceding proposition is not a consequence of subexponential growth, even for maps with bounded differential. Indeed, consider the holomorphic map $\Phi:\C^{p+1}\longrightarrow(\CP^1)^{p+1}$ defined by $\displaystyle\Phi(z_1,\ldots,z_{p+1})=([1:e^{z_1}],\ldots,[1:e^{z_{p+1}}])$. Endow $(\CP^1)^{p+1}$ with the product Fubini--Study metric $\omega$. Writing $z_j=x_j+iy_j$ and putting $\displaystyle b(t):=\frac{e^{2t}}{(1+e^{2t})^2}$, the Hermitian matrix of $\Phi^*\omega$ is, up to a fixed positive normalization constant, given by: $\displaystyle h=\operatorname{diag}(b(x_1),\ldots,b(x_{p+1}))$. Since $b$ is bounded, $\Phi$ has bounded differential. Moreover, by the product result established above, $\Phi$ satisfies both conditions of subexponential growth. The integrability of $b$ on $\R$, together with Fubini's theorem, yields constants $c,C>0$ such that $cr^{p+1}\leq V_{\omega,\Phi}(r)\leq Cr^{p+1}$, $\forall r\gg1$. In particular: $\displaystyle\lim_{r\longrightarrow+\infty}\frac{V_{\omega,\Phi}(r)}{r^{2p+2}}=0$. We now show that $\Phi$ does not satisfy the mean-density hypothesis of the preceding proposition either. Since $h$ is diagonal, we have: $\displaystyle\sigma_p(h)=C_p\sum_{j=1}^{p+1}\prod_{k\neq j}b(x_k)$, where $C_p>0$ is a fixed normalization constant. For each $j\in\{1,\ldots,p+1\}$, the corresponding product depends only on the $p$ real variables $(x_k)_{k\neq j}$. Integrating first with respect to the remaining $p+2$ real variables and using the integrability of $b$, we obtain, uniformly with respect to $a\in\C^{p+1}$:
\[
\int_{\B_r(a)}\prod_{k\neq j}b(x_k)\,dV_{\mathrm{eucl}}\leq C r^{p+2}\left(\int_{\R}b(t)\,dt\right)^p\leq C'r^{p+2}.
\]
Summing over $j\in\{1,\ldots,p+1\}$ gives: $\displaystyle\sup_{a\in\C^{p+1}}\frac{1}{r^{2p+2}}\int_{\B_r(a)}\sigma_p(h)\,dV_{\mathrm{eucl}}\leq\frac{C''}{r^p}\underset{r\longrightarrow+\infty}{\longrightarrow}0$. Thus neither of the mean-density hypotheses in the preceding proposition and corollary follows from the combination of boundedness of the differential and subexponential growth.

\hspace{2pt} \textbf{Polynomial reparametrization.}
Instead of requiring that an affine slice itself satisfy condition~(\textit{i}), one can try to repair its boundary-to-volume ratio by a nonlinear holomorphic reparametrization. The following proposition establishes such a mechanism in the general Hermitian setting.

\begin{prop}
Let $(X,\omega)$ be a compact Hermitian manifold and let $f:\C^p\longrightarrow X$ be holomorphic and non-degenerate at some point. Suppose that one of the following conditions holds:
\begin{enumerate}
\item The volume function satisfies $V_{\omega,f}(2r)\leq DV_{\omega,f}(r)$ for some $D>0$ and all sufficiently large $r$, and there exist constants $C>0$ and $0\leq\alpha<2$ such that $E_{\omega,f}(r)\leq Cr^\alpha V_{\omega,f}(r)$ for all sufficiently large $r$.
\item The quantities $\displaystyle\gamma_V:=\liminf_{r\longrightarrow+\infty}\frac{\log V_{\omega,f}(r)}{\log r}$ and $\displaystyle\gamma_E:=\limsup_{r\longrightarrow+\infty}\frac{\log E_{\omega,f}(r)}{\log r}$ are finite and satisfy $\gamma_E-\gamma_V<2$.
\end{enumerate}
Then $X$ is not $p$-cyclically hyperbolic.
\end{prop}
\begin{proof}
Under either hypothesis, there exists a positive non-decreasing function $W$ on $[0,+\infty)$ satisfying a doubling estimate for sufficiently large radii, and constants $C>0$, $0\leq\alpha<2$ such that, for all sufficiently large $r$: $\displaystyle W(r)\leq CV_{\omega,f}(r)$, $\displaystyle E_{\omega,f}(r)\leq Cr^\alpha W(r)$. Indeed, under the first hypothesis, take $W(r)=V_{\omega,f}(\max\{1,r\})$. Under the second hypothesis, $\gamma_V\geq0$. Choose $a\geq0$ and $b>\gamma_E$ with $b-a<2$, so that $V_{\omega,f}(r)\geq cr^a$ and $E_{\omega,f}(r)\leq Cr^b$ for large $r$. This is possible by choosing $a<\gamma_V$ sufficiently close to $\gamma_V$ if $\gamma_V>0$, and $a=0$ otherwise. We can then take $W(r)=(1+r)^a$ and $\alpha=\max\{0,b-a\}$. Choose an integer $d\geq2$ sufficiently large that $\kappa:=2-2/d>\alpha$. Consider $P_d:\C^p\longrightarrow\C^p$ defined by $P_d(z)=(z_1^d,\ldots,z_p^d)$. For $U\in{\rm U}(p)$, put $\varphi_U:=f\circ U\circ P_d$. Since $P_d$ is surjective and generically a local biholomorphism, $\varphi_U$ is non-degenerate. Setting $c_d:=p^{-(d-1)/2}$, we have $\B_{c_dr^d}\subset UP_d(\B_r)\subset\B_{r^d}$, by the inequalities $\sum_{j=1}^p|z_j|^{2d}\leq(\sum_{j=1}^p|z_j|^2)^d$ and $\sum_{j=1}^p|(U^*w)_j|^{2/d}\leq p^{1-1/d}|w|^{2/d}$. Since all the $d^p$ inverse images of a point off the branch locus have the same Euclidean norm, the area formula yields: $\displaystyle d^pV_{\omega,f}(c_dr^d)\leq V_{\omega,\varphi_U}(r)\leq d^pV_{\omega,f}(r^d)$. Let $h$ denote the Hermitian matrix of $f^*\omega$ and let $J_d(z)=d\operatorname{diag}(z_1^{d-1},\ldots,z_p^{d-1})$. We have $h_{\varphi_U}(z)=J_d(z)^*U^*h(w)UJ_d(z)$, where $w=UP_d(z)$. Outside the branch locus and the preimage of the critical locus of $f$, the determinant and inverse matrix formulas yield:
\[
\sigma_{p-1}(h_{\varphi_U}(z))=|\det J_d(z)|^2\sum_{j=1}^p\frac{(\operatorname{cof}(U^*h(w)U))_{j\bar j}}{d^2|z_j|^{2d-2}}.
\]
Since the cofactor matrix is positive semidefinite, each diagonal entry is bounded above by its trace, which equals $\sigma_{p-1}(h(w))$. Changing variables, and using $|z_j|^{-2d+2}=|(U^*w)_j|^{-\kappa}$, we obtain: $\displaystyle E_{\omega,\varphi_U}(r)\leq d^{p-2}\int_{\B_{r^d}}\sigma_{p-1}(h(w))\sum_{j=1}^p|(U^*w)_j|^{-\kappa}\,dV_{\mathrm{eucl}}(w)$. The exceptional loci are proper analytic subsets and hence do not affect the area formula. Let $dU$ denote the normalized Haar measure on ${\rm U}(p)$. By unitary invariance, for every $w\neq0$:
\[
\int_{{\rm U}(p)}\sum_{j=1}^p|(U^*w)_j|^{-\kappa}\,dU=C_{p,\kappa}|w|^{-\kappa},\qquad C_{p,\kappa}<+\infty.
\]
For $p\geq2$, finiteness follows from the fact that the squared modulus of a coordinate of a uniformly distributed point on the unit sphere of $\C^p$ has density $(p-1)(1-t)^{p-2}$ on $(0,1)$, and from $\kappa<2$. The case $p=1$ is immediate. Therefore Tonelli's theorem gives:
\[
\int_{{\rm U}(p)}\int_{\C^p}\frac{\sigma_{p-1}(h(w))}{W(|w|)}\sum_{j=1}^p|(U^*w)_j|^{-\kappa}\,dV_{\mathrm{eucl}}(w)\,dU=C_{p,\kappa}\int_{\C^p}\frac{\sigma_{p-1}(h(w))}{W(|w|)|w|^\kappa}\,dV_{\mathrm{eucl}}(w).
\]
The last integral is finite near zero by smoothness of $h$, positivity and monotonicity of $W$, and $\kappa<2\leq2p$. For sufficiently large integers $k$, the doubling estimate gives:
\[
\int_{\{2^k\leq|w|<2^{k+1}\}}\frac{\sigma_{p-1}(h(w))}{W(|w|)|w|^\kappa}\,dV_{\mathrm{eucl}}(w)\leq\frac{E_{\omega,f}(2^{k+1})}{2^{k\kappa}W(2^k)}\leq C2^{k(\alpha-\kappa)}.
\]
Since $\alpha-\kappa<0$, the integral at infinity is finite as well. Thus, for almost every $U\in{\rm U}(p)$, the integral of $\sigma_{p-1}(h(w))W(|w|)^{-1}\sum_j|(U^*w)_j|^{-\kappa}$ over $\C^p$ is finite. Fix such a $U$. By monotonicity of $W$, the preceding energy estimate gives $E_{\omega,\varphi_U}(r)\leq C_UW(r^d)$. By the doubling property of $W$, the bound $W\leq CV_{\omega,f}$ and the lower volume estimate for $\varphi_U$, we infer that: $\displaystyle E_{\omega,\varphi_U}(r)\leq C'_UW(c_dr^d)\leq C''_UV_{\omega,f}(c_dr^d)\leq C'''_UV_{\omega,\varphi_U}(r)$ for large $r$. The general Hermitian boundary estimate now gives $I_{\omega,\varphi_U}(r)\leq C(1+r)V_{\omega,\varphi_U}(r)$, so condition~(\textit{i}) holds.

Finally, under either hypothesis, $f$ has polynomial upper volume bounds along a sequence of radii tending to infinity. Thus there exist $(R_j)_j$ tending to $+\infty$ and constants $C,N>0$ with $V_{\omega,f}(R_j)\leq CR_j^N$. Setting $r_j:=R_j^{1/d}$ gives $V_{\omega,\varphi_U}(r_j)\leq d^pV_{\omega,f}(R_j)\leq Cd^pr_j^{dN}$, which establishes condition~(\textit{ii}).
\end{proof}
\hspace{2pt} In particular, for a slice satisfying the doubling estimate, it suffices to prove the weaker energy bound $E_{\omega,f}(r)\leq Cr^\alpha V_{\omega,f}(r)$ with $\alpha<2$, rather than condition~(\textit{i}) itself. The reparametrization reduces this energy bound to $E_{\omega,\varphi_U}(r)\leq CV_{\omega,\varphi_U}(r)$ and consequently works for arbitrary Hermitian metrics.

\hspace{2pt} \textbf{The separated-variable case.}
For product maps of entire curves, the separation of the variables allows one to obtain stronger conclusions, including a direct slicing theorem under a doubling assumption.
\begin{prop}
Let $(X_j,\omega_j)$, $1\leq j\leq m$, be compact Hermitian manifolds and let $f_j:\C\longrightarrow X_j$ be nonconstant holomorphic maps. Equip $X:=X_1\times\cdots\times X_m$ with the product Hermitian metric $\omega$ and consider $\Phi:\C^m\longrightarrow X$, $\Phi(z_1,\ldots,z_m)=(f_1(z_1),\ldots,f_m(z_m))$. Suppose that $\Phi$ satisfies condition~$(i)$. Then:
\begin{enumerate}
\item If $\Phi$ has at most polynomial volume growth, then $X$ is not $p$-cyclically hyperbolic for any $1\leq p\leq m$.
\item If $V_{\omega,\Phi}$ satisfies a doubling estimate, then, for every $1\leq p\leq m$ and every injective affine complex-linear map $L:\C^p\longrightarrow\C^m$, the map $\Phi\circ L$ is non-degenerate and satisfies conditions~$(i)$ and~$(ii)$.
\end{enumerate}
\end{prop}
\begin{proof}
Write $f_j^*\omega_j=\dfrac{i}{2}a_j(z_j)\,dz_j\wedge d\bar z_j$ and put $\displaystyle A_j(r):=\int_{|z_j|<r}a_j(z_j)\,dA(z_j)$. The Hermitian matrix of $\Phi^*\omega$ is diagonal, with entries $a_1(z_1),\ldots,a_m(z_m)$. Furthermore, although the metrics $\omega_j$ need not be K\"ahler, each summand of $\Phi^*\omega$ is the pullback of a closed two-form from a one-dimensional domain. Hence $\Phi^*\omega$ is closed and the divergence identity applies.

\textit{Proof of $(1)$.} When $m=1$ the assertion follows immediately from the hypotheses. Suppose that $m\geq2$. For each $i\in\{1,\ldots,m\}$, let $V_i(r)$ denote the volume function of the product map obtained by omitting $f_i$, and set $\displaystyle H_i(r):=\int_0^r tV_i(t)\,dt$. Integrating each cofactor over the omitted coordinate and using Fubini's theorem gives $\displaystyle E_{\omega,\Phi}(r)=2\pi\sum_{i=1}^m H_i(r)$. Since $V_{\omega,\Phi}(r)\leq A_i(r)V_i(r)$, condition~(\textit{i}) implies: $\displaystyle H_i(r)\leq CrA_i(r)V_i(r)=CA_i(r)H_i'(r)$ for sufficiently large $r$. Consequently $H_i'(r)/H_i(r)\geq c/A_i(r)$. Since $A_i(r)V_i(r)\leq V_{\omega,\Phi}(\sqrt2r)$ and $A_i$ is bounded below by a positive constant for large $r$, the polynomial growth hypothesis implies $V_i(r)\leq Cr^N$, hence $H_i(r)\leq C'r^{N+2}$. Integrating the differential inequality between a fixed sufficiently large $r_0$ and $r$, and using monotonicity of $A_i$, gives:
\[
\frac{c(r-r_0)}{A_i(r)}\leq c\int_{r_0}^r\frac{dt}{A_i(t)}\leq\log H_i(r)-\log H_i(r_0)\leq C_1+C_2\log r.
\]
Thus $A_i(r)\geq c_i r/\log r$ for sufficiently large $r$. Choose $b_i\in\C$ with $df_i(b_i)\neq0$ and put $\widehat{f}_i(z):=f_i(z^2+z+b_i)$. This map is non-degenerate at the origin. For sufficiently large $r$, both solutions of $z^2+z+b_i=w$ lie in $|z|<r$ whenever $|w|<cr^2$, for some fixed $c>0$, as is seen directly from the quadratic formula. The degree-two area formula therefore gives:
\[
V_{\omega_i,\widehat f_i}(r)\geq2A_i(cr^2)\geq C_i\frac{r^2}{\log r}.
\]
Moreover, since $\displaystyle\prod_{j=1}^mA_j(r)\leq V_{\omega,\Phi}(\sqrt mr)$ and the $A_j$ are bounded below for large $r$, each $A_i$ has at most polynomial growth. The upper estimate $V_{\omega_i,\widehat f_i}(r)\leq2A_i(Cr^2)$ for large $r$ gives polynomial growth, and hence condition~(\textit{ii}), for $\widehat f_i$. Since $I_{\omega_i,\widehat f_i}(r)=4\pi r^2$, the lower area estimate gives condition~(\textit{i}). Applying the product proposition established above to any collection of $p$ such maps, and fixing the remaining factors of $X$, proves the assertion.

\textit{Proof of $(2)$.} We have: $\displaystyle\prod_{j=1}^mA_j(r/\sqrt m)\leq V_{\omega,\Phi}(r)\leq\prod_{j=1}^mA_j(r)$. By iterating the doubling estimate, we obtain $\displaystyle\prod_{j=1}^mA_j(2r)\leq V_{\omega,\Phi}(2\sqrt mr)\leq CV_{\omega,\Phi}(r)\leq C\prod_{j=1}^mA_j(r)$ for large $r$. Since each $A_j$ is non-decreasing and positive, it follows that each satisfies a doubling estimate $A_j(2r)\leq CA_j(r)$. In particular, for every fixed $\lambda>0$, $A_j(\lambda r)$ is bounded above and below by fixed positive multiples of $A_j(r)$ for sufficiently large $r$. By integrating a cofactor contribution over a product of discs of radius $r/\sqrt m$, we obtain, for every $i$:
\[
I_{\omega,\Phi}(r)=4E_{\omega,\Phi}(r)\geq cr^2\prod_{j\neq i}A_j(r/\sqrt m)\geq c'r^2\prod_{j\neq i}A_j(r).
\]
Combining this with condition~(\textit{i}) and the upper bound for $V_{\omega,\Phi}$ gives $A_i(r)\geq c_i r$ for all sufficiently large $r$. Let $L(w)=Bw+b_0$ be injective and denote the rows of $B$ by $\ell_1,\ldots,\ell_m$. Put $\varphi:=\Phi\circ L$, so that: $\displaystyle h_\varphi(w)=B^*\operatorname{diag}\bigl(a_j(\ell_j(w)+(b_0)_j)\bigr)_{j=1}^mB$. For $0\leq k\leq p$, denote by $\mathcal{J}_k$ the set of subsets $J\subset\{1,\ldots,m\}$ of cardinality $k$ for which the rows $(\ell_j)_{j\in J}$ are linearly independent. By the Cauchy--Binet formula:
\[
\sigma_k(h_\varphi(w))=\sum_{J\in\mathcal{J}_k}\det(B_JB_J^*)\prod_{j\in J}a_j(\ell_j(w)+(b_0)_j),
\]
where $B_J$ is the submatrix formed by those rows, with the usual conventions for $k=0$. Since $B$ has rank $p$, some $p$ rows are independent, and the corresponding term is positive outside a proper analytic subset; hence $\varphi$ is non-degenerate. Completing the independent rows $(\ell_j)_{j\in J}$ to a system of complex-linear coordinates and using Fubini's theorem, we obtain:
\[
cr^{2(p-k)}\prod_{j\in J}A_j(r)\leq\int_{\B_r}\prod_{j\in J}a_j(\ell_j(w)+(b_0)_j)\,dV_{\mathrm{eucl}}\leq Cr^{2(p-k)}\prod_{j\in J}A_j(r),\quad\forall J\in\mathcal{J}_k, \forall r\gg 1.
\]
Indeed, in the new coordinates the ball contains and is contained in polydiscs of radii proportional to $r$, with fixed translations absorbed by changing the constants. The doubling estimates allow replacement of $A_j(\lambda r)$ by positive constant multiples of $A_j(r)$. Thus:
\[
c\sum_{J\in\mathcal{J}_p}\prod_{j\in J}A_j(r)\leq V_{\omega,\varphi}(r)\leq C\sum_{J\in\mathcal{J}_p}\prod_{j\in J}A_j(r)
E_{\omega,\varphi}(r)\leq Cr^2\sum_{J\in\mathcal{J}_{p-1}}\prod_{j\in J}A_j(r).
\]
For each $J\in\mathcal{J}_{p-1}$, the rank of $B$ allows us to choose an index $i\notin J$ such that $J\cup\{i\}\in\mathcal{J}_p$. By the linear lower bound for $A_i$, we have $\displaystyle r^2\prod_{j\in J}A_j(r)\leq Cr\prod_{j\in J\cup\{i\}}A_j(r)$. Summing gives $E_{\omega,\varphi}(r)\leq CrV_{\omega,\varphi}(r)$ for large $r$. Since $\varphi^*\omega=L^*(\Phi^*\omega)$ is closed, the divergence identity yields condition~(\textit{i}). Finally, each $A_j$ has polynomial upper growth by its doubling estimate, so the upper volume bound for $\varphi$ gives condition~(\textit{ii}).
\end{proof}

\hspace{2pt} These results identify the essential difficulty in Problem~2 of \cite{khelifati2026deformations}. Non-degeneracy and condition~(\textit{ii}) can be preserved on almost every parallel affine slice, but the boundary estimate in condition~(\textit{i}) can fail for generic directions. Selection of centres followed by passage to a limit, as well as polynomial reparametrization, yields lower-dimensional witnesses under additional quantitative hypotheses, and the separated-variable case admits stronger results. To settle the general monotonicity conjecture, it remains to construct a lower-dimensional holomorphic map preserving sufficient volume relative to the $(p-1)$-dimensional minors of its pullback metric, without imposing these additional hypotheses.

\subsection{The link between \textit{p}-cyclic hyperbolicity and \textit{p}-measure hyperbolicity}
\hspace{2pt} For $p=1$, two classical notions of hyperbolicity coincide on compact complex manifolds. On the one hand, Kobayashi hyperbolicity is defined by the non-degeneracy of the Kobayashi pseudometric. On the other hand, Brody hyperbolicity is characterized by the absence of non-constant entire curves. Brody's theorem asserts that these two notions are equivalent for compact complex manifolds \cite{brody1978compact}; see also \cite{demailly2020recent}. The nontrivial implication is based on Brody's reparametrization lemma, which transforms a sequence of holomorphic discs with unbounded derivatives into a non-constant entire curve \cite[Lemma 2.1]{brody1978compact}.

\hspace{2pt} This naturally raises the question of whether an analogous relationship holds in higher dimensions between $p$-measure hyperbolicity, defined through the non-degeneracy of the $p$-dimensional Kobayashi--Eisenman pseudometric, and $p$-cyclic hyperbolicity, defined by the absence of non-degenerate entire maps $f:\C^p\longrightarrow X$ satisfying the subexponential growth conditions of Definition~\ref{1}. We first recall the former notion and then compare the two.

\begin{dfn}
Let $X$ be a complex manifold with $\dim_\C X=n$, and let $1\leq p\leq n$. Let $\B^p\subset\C^p$ denote the unit ball and set$:$ $\displaystyle\tau_0=\frac{\partial}{\partial t_1}\wedge\cdots\wedge\frac{\partial}{\partial t_p}\in\Lambda^p T_0^{1,0}\C^p$. For a decomposable $p$-vector $\xi\in\Lambda^p T_x^{1,0}X$, the \textbf{p-dimensional Kobayashi--Eisenman infinitesimal pseudometric} is defined by: $\displaystyle e_X^p(\xi):=\inf\left\{\lambda>0\mid\exists\,f\in\mathcal{O}(\B^p,X),\ f(0)=x,\ \lambda\,\Lambda^p df_0(\tau_0)=\xi\right\}$. We say that $X$ is \textbf{$p$-measure hyperbolic} if $e_X^p$ is locally uniformly positive definite on the tautological line bundle over the Grassmannian bundle of $p$-dimensional complex subspaces of $T^{1,0}X$. More explicitly, given a Hermitian metric $\omega$ on $X$, for every $x\in X$ there exist a neighbourhood $U$ of $x$ and a constant $c_U>0$ such that: $\displaystyle e_X^p(\xi)\geq c_U|\xi|_\omega$, $\forall y\in U$, $\forall\xi\in\Lambda^p T_y^{1,0}X$ decomposable, where $|\cdot|_\omega$ denotes the induced norm on $\Lambda^p T^{1,0}X$. This property is independent of the choice of $\omega$ \cite{eisenman1970intrinsic,demailly2020recent}.
\end{dfn}
\hspace{2pt} For $p=1$, the pseudometric $e_X^1$ is the \textit{Kobayashi--Royden infinitesimal pseudometric}. For $p=n$, one obtains the \textit{Kobayashi--Eisenman volume pseudometric}. The terminology and the higher-dimensional construction originate in the work of D. Eisenman \cite{eisenman1970intrinsic}.
\begin{rmk}
The infinitesimal Kobayashi--Eisenman pseudometric is monotone under holomorphic maps. More precisely, if $F:Y\longrightarrow X$ is holomorphic, $y\in Y$, and $\xi\in\Lambda^pT_yY$ is decomposable, then: $e_X^p\bigl(\Lambda^p dF_y(\xi)\bigr)\leq e_Y^p(\xi)$. Indeed, if $g:\B^p\longrightarrow Y$ satisfies $g(0)=y$, then $F\circ g:\B^p\longrightarrow X$ satisfies $(F\circ g)(0)=F(y)$ and: $\Lambda^p d(F\circ g)_0(\tau_0)=\Lambda^p dF_y\bigl(\Lambda^p dg_0(\tau_0)\bigr)$, which gives the inequality by taking the infimum in the definition of $e_X^p$ \cite[(2.2p)]{demailly2020recent}. \label{6}
\end{rmk}
\begin{prop}
Let $X$ be a compact complex manifold and let $1\leq p\leq\dim_{\C}X$. If $X$ is $p$-measure hyperbolic, then there exists no non-degenerate holomorphic map $f:\C^p\longrightarrow X$. In particular, $X$ is $p$-cyclically hyperbolic. \label{7}
\end{prop}
\begin{proof}
Assume that $X$ is $p$-measure hyperbolic. Since $X$ is compact, there exist a Hermitian metric $\omega$ on $X$ and a constant $c>0$ such that $e_X^p(\xi)\geq c\,|\xi|_\omega$ for every decomposable $p$-vector $\xi$. Suppose, by contradiction, that there exists a non-degenerate holomorphic map $f:\C^p\longrightarrow X$. Up to composing $f$ with a translation, we may assume $\operatorname{rank}_\C df_0=p$. Hence $\bigl|\Lambda^p df_0(\tau_0)\bigr|_\omega>0$. Define $f_R:\B^p\longrightarrow X$ by $f_R(z):=f(Rz)$, for $R>0$. By the monotonicity of the Kobayashi--Eisenman pseudometric in Remark~\ref{6}, we have: $e_X^p\bigl(\Lambda^p df_R(0)(\tau_0)\bigr)\leq e_{\B^p}^p(\tau_0)=:C_p<+\infty$. On the other hand: $\displaystyle\Lambda^p df_R(0)(\tau_0)=R^p\Lambda^p df_0(\tau_0)$. Therefore: $cR^p\bigl|\Lambda^p df_0(\tau_0)\bigr|_\omega\leq e_X^p\bigl(\Lambda^p df_R(0)(\tau_0)\bigr)\leq C_p$. Since $\bigl|\Lambda^p df_0(\tau_0)\bigr|_\omega>0$, the left-hand side tends to $+\infty$ as $R\to+\infty$, which is a contradiction. Thus there is no non-degenerate holomorphic map $\C^p\longrightarrow X$. In particular, there is no such map satisfying the subexponential growth conditions of Definition~\ref{1}. Hence $X$ is $p$-cyclically hyperbolic.
\end{proof}
\hspace{2pt} The converse of Proposition~\ref{7} fails for every $p\geq2$:
\begin{prop}
For every integer $n\geq2$, there exists a compact complex manifold $X$ of dimension $n$ which is $p$-cyclically hyperbolic but not $p$-measure hyperbolic for every $2\leq p\leq n$. 
\end{prop}
\begin{proof}
Let $E$ be an elliptic curve and, for each $2\leq k\leq n$, let $C_k$ be a compact Riemann surface of genus $g_k\geq2$. Set $X=E\times C_2\times\cdots\times C_n$, then $\dim_{\C}X=n$. We first show that $X$ is $p$-cyclically hyperbolic for every $2\leq p\leq n$. Let $f=(f_E,f_2,\ldots,f_n):\C^p\longrightarrow X$ be holomorphic. Fix $2\leq k\leq n$ and fix all variables except $z_j$, where $1\leq j\leq p$. Then the map $z_j\longmapsto f_k(z_1,\ldots,z_j,\ldots,z_p)$ is an entire map $\C\longrightarrow C_k$. Since $C_k$ has genus at least $2$, it is Brody hyperbolic, and hence $f_k$ is constant on $\C^p$. Hence $df_k\equiv0$ for every $2\leq k\leq n$. Consequently, $\operatorname{rank}_{\C}(df)\leq1$ everywhere. Since $p\geq2$, there is no non-degenerate holomorphic map $\C^p\longrightarrow X$. Thus $X$ is $p$-cyclically hyperbolic for every $2\leq p\leq n$.

We now fix $p$ with $2\leq p\leq n$, and show that $X$ is not $p$-measure hyperbolic. Let $\pi:\C\longrightarrow E$ be the universal covering map. For each $2\leq k\leq p$, choose a point $q_k\in C_k$ and a holomorphic map $g_k:\D\longrightarrow C_k$ such that $g_k(0)=q_k$ and $g_k'(0)\neq0$. Such maps exist by taking sufficiently small coordinate discs in the respective curves. Fix arbitrary points $q_{p+1}\in C_{p+1},\ldots,q_n\in C_n$ when $p<n$. For every positive integer $j$, define $F_j:\B^p\longrightarrow X$ by:
\[
F_j(z_1,\ldots,z_p)=\bigl(\pi(jz_1),g_2(z_2),\ldots,g_p(z_p),q_{p+1},\ldots,q_n\bigr).
\]
Then $\Lambda^p dF_j(0)(\tau_0)\neq0$. Moreover, with respect to any fixed Hermitian metric $\omega$ on $X$, there exists a constant $A>0$, independent of $j$, such that: $\displaystyle\bigl|\Lambda^p dF_j(0)(\tau_0)\bigr|_\omega=Aj$. Indeed, the differential in the elliptic factor is multiplied by $j$, whereas the differentials in the factors $C_2,\ldots,C_p$ are fixed and non-zero; the remaining factors are constant. In particular, we have: $\displaystyle\bigl|\Lambda^p dF_j(0)(\tau_0)\bigr|_\omega\longrightarrow+\infty$. If $X$ were $p$-measure hyperbolic, there would exist a constant $c>0$ such that: $e_X^p(\xi)\geq c|\xi|_\omega$ for every decomposable $p$-vector $\xi$. Applying this to $\xi_j=\Lambda^p dF_j(0)(\tau_0)$ and using the monotonicity of $e_X^p$, we would obtain:
\[
c\bigl|\Lambda^p dF_j(0)(\tau_0)\bigr|_\omega\leq e_X^p\bigl(\Lambda^p dF_j(0)(\tau_0)\bigr)\leq e_{\B^p}^p(\tau_0)=C_p,
\]
contradicting $\bigl|\Lambda^p dF_j(0)(\tau_0)\bigr|_\omega\longrightarrow+\infty$. Therefore $X$ is not $p$-measure hyperbolic.
\end{proof}
\begin{rmk}
The preceding example illustrates a fundamental difficulty in extending Brody's reparametrization argument to higher dimensions. Equip $X=E\times C_2\times\cdots\times C_n$ with a product Hermitian metric. Since the images of the standard coordinate vectors under $dF_j(0)$ are mutually orthogonal, the singular values of $dF_j(0)$ are, up to ordering: $\sigma_{j,1}=j\sigma_1$, $\sigma_{j,k}=\sigma_k$, $2\leq k\leq p$, for some fixed positive constants $\sigma_1,\ldots,\sigma_p$. Consequently:
\[
\bigl|\Lambda^p dF_j(0)(\tau_0)\bigr|_\omega=\prod_{k=1}^p\sigma_{j,k}=j\prod_{k=1}^p\sigma_k\underset{j\longrightarrow+\infty}{\longrightarrow}+\infty.
\]
More precisely, consider the rescaled maps $\widehat{F}_j(\zeta_1,\ldots,\zeta_p):=F_j(\zeta_1/j,\zeta_2,\ldots,\zeta_p)$, defined on the domains $\displaystyle\Omega_j:=\left\{(\zeta_1,\ldots,\zeta_p)\in\C^p:\frac{|\zeta_1|^2}{j^2}+\sum_{k=2}^p|\zeta_k|^2<1\right\}$. These maps are given by: $\displaystyle\widehat{F}_j(\zeta_1,\ldots,\zeta_p)=\bigl(\pi(\zeta_1),g_2(\zeta_2),\ldots,g_p(\zeta_p),q_{p+1},\ldots,q_n\bigr)$. However, the domains $\Omega_j$ exhaust $\C\times\B^{p-1}$ rather than $\C^p$. Thus this reparametrization does not produce a non-degenerate entire map from $\C^p$. For $p=1$, this difficulty does not arise: there is only one singular direction, and Brody's reparametrization lemma converts derivative blow-up into a non-constant entire curve \cite[Lemma~2.1]{brody1978compact}. For $p\geq2$, despite the existence of higher-dimensional reparametrization results \cite{nguyen2004higher}, the blow-up of the $p$-Jacobian does not ensure simultaneous expansion in all $p$ complex directions. Indeed, the $p$-Jacobian records only the product of the singular values, which may become arbitrarily large while some singular values remain bounded or even tend to zero. The preceding example therefore shows that degeneration of the Kobayashi--Eisenman pseudometric does not, in general, imply the existence of a non-degenerate holomorphic map from $\C^p$.

\smallskip
\noindent More generally, the same example reveals an obstruction to a metric characterization of $p$-cyclic hyperbolicity of the Kobayashi type. Suppose that to every compact complex manifold $Y$ one associates a finite non-negative infinitesimal pseudometric $\mathfrak{m}_Y^p$ on decomposable $p$-vectors, satisfying the following two natural properties:
\begin{enumerate}
    \item \textit{Homogeneity:} $\mathfrak{m}_Y^p(\lambda\xi)=|\lambda|\mathfrak{m}_Y^p(\xi)$ for every $\lambda\in\C$ and every decomposable $p$-vector $\xi$.
    \item \textit{Contractivity under holomorphic maps:} for every holomorphic map $G:Y\longrightarrow Z$, every $y\in Y$ and every decomposable $p$-vector $\xi\in\Lambda^p T_y^{1,0}Y$, we have: $\displaystyle\mathfrak{m}_Z^p\bigl(\Lambda^p dG_y(\xi)\bigr)\leq\mathfrak{m}_Y^p(\xi)$.
\end{enumerate}
Consider again the $p$-cyclically hyperbolic manifold $X=E\times C_2\times\cdots\times C_n$, with $2\leq p\leq n$. For every integer $j\geq2$, let $[j]:E\longrightarrow E$ denote the multiplication-by-$j$ endomorphism of the elliptic curve and consider the holomorphic self-map $G_j:X\longrightarrow X$, $G_j=([j],\operatorname{id}_{C_2},\ldots,\operatorname{id}_{C_n})$. Fix a point $x=(0_E,q_2,\ldots,q_n)\in X$ and $\xi=v_1\wedge\cdots\wedge v_p\in\Lambda^p T_x^{1,0}X\setminus\{0\}$ decomposable, where $v_1\in T_{0_E}^{1,0}E$ and $v_k\in T_{q_k}^{1,0}C_k$ for every $2\leq k\leq p$. Since $G_j(x)=x$ and $d([j])_{0_E}=j\operatorname{id}$, we have $\Lambda^p d(G_j)_x(\xi)=j\xi$. By homogeneity and contractivity, we obtain:
\[
j\mathfrak{m}_X^p(\xi)=\mathfrak{m}_X^p(j\xi)=\mathfrak{m}_X^p\bigl(\Lambda^p d(G_j)_x(\xi)\bigr)\leq\mathfrak{m}_X^p(\xi).
\]
Since $j>1$, this implies $\mathfrak{m}_X^p(\xi)=0$, although $\xi\neq0$ and $X$ is $p$-cyclically hyperbolic. Consequently, for $p\geq2$, no infinitesimal pseudometric satisfying both homogeneity and contractivity under holomorphic maps can characterize $p$-cyclic hyperbolicity through its positive definiteness on decomposable $p$-vectors.

This obstruction reflects a fundamental difference between Kobayashi hyperbolicity and higher-dimensional cyclic hyperbolicity. The latter is compatible with the existence of entire holomorphic maps of rank strictly less than $p$, as well as with arbitrarily large infinitesimal $p$-dimensional Jacobians of holomorphic maps defined on the unit ball.
\end{rmk}

\section{Deformations of \textit{p}-cyclically hyperbolic manifolds}
\hspace{2pt} We now turn to the behaviour of $p$-cyclic hyperbolicity under holomorphic deformations. Let $\pi:\mathcal{X}\longrightarrow S$ be a holomorphic family of compact complex manifolds, where $S$ is a connected complex manifold (generally considered as an open ball around the origin in some $\C^N$) and $\pi$ is a proper holomorphic submersion. We write: $X_s:=\pi^{-1}(s)$, $s\in S$, for the \textbf{fiber} over $s$. By Ehresmann's theorem~\cite{ehresmann1947espaces}, all fibers are diffeomorphic as smooth manifolds, although their complex structures may vary with $s$. We are interested in the subset:
\[
S_p^{\mathrm{hyp}}:=\{s\in S\mid X_s\text{ is }p\text{-cyclically hyperbolic}\}\subset S.
\]
The question of deformation invariance of $p$-cyclic hyperbolicity can then be formulated in terms of the topology of this locus. We say that $p$-cyclic hyperbolicity is \textbf{open under deformations} if, for every such family $\pi:\mathcal{X}\longrightarrow S$, the subset $S_p^{\mathrm{hyp}}$ is open in $S$. Equivalently, if one fiber $X_{s_0}$ is $p$-cyclically hyperbolic, then all fibers $X_s$ with $s$ sufficiently close to $s_0$ are $p$-cyclically hyperbolic. Similarly, we say that $p$-cyclic hyperbolicity is \textbf{closed under deformations} if $S_p^{\mathrm{hyp}}$ is closed in $S$. Equivalently, whenever $s_\nu\to s_0$ and every $X_{s_\nu}$ is $p$-cyclically hyperbolic, the limiting fiber $X_{s_0}$ is also $p$-cyclically hyperbolic.

\subsection{Non-closedness by deformations}
\hspace{2pt} We begin with the closedness question. The corresponding question for Kobayashi hyperbolicity was raised by Kobayashi in \cite[Problem~9]{kobayashi1970hyperbolic}: is the hyperbolicity of a compact complex manifold preserved under small deformations? R. Brody and M. Green gave a negative answer by constructing a smooth family of compact hypersurfaces in $\CP^3$ over a disc $\pi:\mathcal{X}\longrightarrow\Delta$,
such that the fibers $X_t:=\pi^{-1}(t)$ are Kobayashi hyperbolic for every $t\neq0$, whereas the central fiber $X_0$ is Kobayashi non-hyperbolic~\cite{brody1977family}. More precisely, the family is given by the following parametrization: $x_0^d+\cdots+x_3^d+(tx_0x_1)^{\frac{d}{2}}+(tx_0x_2)^{\frac{d}{2}}=0$. They prove that these varieties are hyperbolic for $d\geq 50$ even and sufficiently general $t\neq 0$. But for $t=0$ it is a Fermat hypersurface which contains lines, and so is Kobayashi non-hyperbolic. 

\hspace{2pt} Thus the locus of Kobayashi hyperbolic fibers need not be closed in a deformation family. The Brody--Green construction is also discussed from the deformation-theoretic point of view by M. Wright~\cite{wright1977kobayashi}. The same phenomenon occurs for every $p$:
\begin{thm}
For every $p\geq1$, $p$-cyclic hyperbolicity is not closed under deformations. More precisely, for every $p\geq2$, there exists a holomorphic family $\pi_p:\mathcal{Y}_p\longrightarrow\Delta$ of compact complex manifolds such that no fiber is Kobayashi hyperbolic, the fibers $Y_{p,t}$ are $p$-cyclically hyperbolic for every $t\neq0$, while $Y_{p,0}$ is not $p$-cyclically hyperbolic.
\end{thm}
\begin{proof}
For $p=1$, this is precisely the classical example of R.~Brody and M.~Green presented above, since $1$-cyclic hyperbolicity coincides with Kobayashi hyperbolicity by Remark~\ref{4}.

We now assume $p\geq2$. Let $\pi:\mathcal{X}\longrightarrow\Delta$ be the Brody--Green family as above, and let $\T$ be a complex torus of dimension $p-1$. Consider the product family $\pi_p:\mathcal{Y}_p:=\mathcal{X}\times\T\longrightarrow\Delta$, defined by $\pi_p(x,y)=\pi(x)$, whose fibers are $Y_{p,t}=X_t\times\T$. Since $\T$ admits non-constant entire curves, no fiber $Y_{p,t}$ is Kobayashi hyperbolic. For $t\neq0$, let $F=(F_1,F_2):\C^p\longrightarrow X_t\times\T$ be a holomorphic map. Since $X_t$ is Kobayashi hyperbolic, $F_1$ is constant. Consequently, $\operatorname{rank}_{\C}dF=\operatorname{rank}_{\C}dF_2\leq p-1$. Thus $Y_{p,t}$ admits no non-degenerate holomorphic map from $\C^p$, and hence is $p$-cyclically hyperbolic. It remains to consider the central fiber. Since $X_0$ is not Kobayashi hyperbolic, Remark~\ref{4} ensures the existence of a non-constant holomorphic map $h:\C\longrightarrow X_0$ having subexponential growth with respect to a Hermitian metric $\omega_0$ on $X_0$. We first observe that, after a translation of the source, we may assume that $h$ is non-degenerate at the origin without losing either of the subexponential growth conditions. Indeed, since $I_{\omega_0,h}(r)=4\pi r^2$, condition~(\textit{i}) yields a constant $c>0$ such that $V_{\omega_0,h}(r)\geq cr$ for all sufficiently large $r$. Choose $a\in\C$ such that $dh_a\neq0$ and put $h_a(z):=h(z+a)$. For every $r>|a|$, we have: $\displaystyle V_{\omega_0,h}(r-|a|)\leq V_{\omega_0,h_a}(r)\leq V_{\omega_0,h}(r+|a|)$. The lower bound implies that $V_{\omega_0,h_a}(r)\geq c(r-|a|)\geq cr/2$ for all sufficiently large $r$. Since $I_{\omega_0,h_a}(r)=4\pi r^2$, the map $h_a$ satisfies condition~(\textit{i}). Moreover, the upper bound, together with condition~(\textit{ii}) for $h$, yields: $\displaystyle 0\leq\liminf_{r\longrightarrow+\infty}\frac{\log V_{\omega_0,h_a}(r)}{r}\leq\liminf_{r\longrightarrow+\infty}\frac{\log V_{\omega_0,h}(r+|a|)}{r}=0$. Thus $h_a$ also satisfies condition~(\textit{ii}). Replacing $h$ by $h_a$, we may therefore assume that $dh_0\neq0$. Let $q:\C^{p-1}\longrightarrow\T$ be the universal covering map and endow $\T$ with a flat Hermitian metric $\omega_\T$. As established above for complex tori, $q$ is everywhere non-degenerate, satisfies both conditions of subexponential growth and has polynomial volume growth. In particular: $\displaystyle\lim_{r\longrightarrow+\infty}\frac{\log V_{\omega_\T,q}(r)}{r}=0$. Since $h$ satisfies condition~(\textit{ii}), we obtain: $\displaystyle\liminf_{r\longrightarrow+\infty}\frac{\log V_{\omega_0,h}(r)+\log V_{\omega_\T,q}(r)}{r}=0$. Consequently, by the product proposition~\ref{13}, the holomorphic map $H=(h,q):\C\times\C^{p-1}\longrightarrow X_0\times\T$ is non-degenerate at the origin and has subexponential growth with respect to the product Hermitian metric $\omega=\operatorname{pr}_{X_0}^*\omega_0+\operatorname{pr}_{\T}^*\omega_\T$. Hence $Y_{p,0}=X_0\times\T$ is not $p$-cyclically hyperbolic.
\end{proof}

\subsection{Non-openness by deformations}
\hspace{2pt} The case $p=1$ is completely understood. In this case, $p$-cyclic hyperbolicity coincides with Kobayashi hyperbolicity. R. Brody proved that Kobayashi hyperbolicity is open under deformations of compact complex manifolds, thereby answering in the affirmative a question of S.~Kobayashi \cite[Problem~10]{kobayashi1970hyperbolic}. His proof combines a semicontinuity property of a natural functional on the base of the deformation with the reparametrization lemma \cite[Lemma~2.1]{brody1978compact}. Fix a Hermitian metric on the total space $\mathcal{X}$, and let $\Delta\subset\C$ denote the unit disc. R. Brody considers the function $D:S\longrightarrow(0,+\infty]$, $D(s):=\sup_{f\in\mathcal{O}(\Delta,X_s)}|f'(0)|$. He proves the following result:
\begin{thm}\cite{brody1978compact}
Let $\pi:\mathcal{X}\longrightarrow S$ be a holomorphic family of compact complex manifolds. Then $D$ is continuous on $S$ and$:$ $D(s)<+\infty \Longleftrightarrow X_s$ is Kobayashi hyperbolic.
\end{thm}
\hspace{2pt} The second statement is a consequence of the Brody criterion, which asserts that a compact complex manifold is Kobayashi hyperbolic if and only if it admits no non-constant entire curve. The implication from $D(s)=+\infty$ to the existence of such a curve is precisely where Brody's reparametrization lemma enters. Starting with holomorphic discs whose derivatives at the origin become arbitrarily large, the lemma produces suitable reparametrizations which, after extraction, converge to a non-constant entire map $\C\longrightarrow X_s$. Conversely, if $X_s$ admits a non-constant entire curve, then its restrictions to increasingly large discs, followed by suitable rescalings, show that $D(s)=+\infty$. Consequently, Brody's theorem immediately yields:
\begin{cor}
Kobayashi hyperbolicity is \textbf{open} under small deformations.
\end{cor}
\hspace{2pt} The continuity of $D$ is closely related to the semicontinuity properties of the infinitesimal Kobayashi metric. The upper semicontinuity arising from the deformation of holomorphic discs was first established by H.-L. Royden \cite{royden1971remarks}, without proof. M. Kalka and M. Wright subsequently obtained the corresponding deformation results independently \cite{kalka1976deformation,wright1977kobayashi}. The essential additional ingredient in Brody's argument is the opposite semicontinuity, which follows from his reparametrization lemma \cite[Lemma~2.1]{brody1978compact}. This prevents the quantity $D(s)$ from becoming unbounded along a sequence $s\longrightarrow s_0$ when $D(s_0)<+\infty$, and is precisely what yields openness of Kobayashi hyperbolicity.

\hspace{2pt} For $p\geq2$, this strategy does not extend directly to $p$-cyclic hyperbolicity. One might try to replace $D$ by a functional involving the $p$-dimensional Kobayashi--Eisenman pseudometric. However, as discussed above, such an invariant cannot characterize $p$-cyclic hyperbolicity: $p$-measure hyperbolicity implies $p$-cyclic hyperbolicity, whereas the converse fails even for compact Kähler manifolds. Thus, degeneration of a $p$-dimensional infinitesimal invariant is not by itself sufficient to address the deformation problem.

There is nevertheless a genuine higher-dimensional analogue of Brody's reparametrization lemma, due to D. Nguyen \cite{nguyen2004higher}. The difficulty is therefore not the absence of a higher-dimensional reparametrization procedure. Rather, Nguyen's result does not provide the estimates required to control the subexponential volume-growth condition appearing in the definition of $p$-cyclic hyperbolicity. Indeed, if $\sigma_1\geq\cdots\geq\sigma_p>0$ are the singular values of the differential of a non-degenerate holomorphic map $\C^p\to X$, then its $p$-dimensional Jacobian controls only the product $\sigma_1\cdots\sigma_p$. This product may become large because of the growth of a single singular value while the remaining singular values stay bounded. Consequently, controlling the $p$-dimensional Jacobian alone does not give the separate control of the different complex directions that is needed to obtain the volume-growth estimates entering the definition of $p$-cyclic hyperbolicity. Thus, although Nguyen's theorem provides a higher-dimensional reparametrization procedure, it does not yield a criterion analogous to Brody's theorem that would imply deformation openness of $p$-cyclic hyperbolicity.

\hspace{2pt} We first establish a product construction that will be used in the proof of the main result. We show that subexponential growth is preserved when taking the product of a non-degenerate holomorphic map from $\C^2$ with the universal covering map of a complex torus.

\begin{lem}
Let $X$ be a compact complex surface, and let $q\geq1$ be an integer. Suppose that there exists a non-degenerate holomorphic map $f:\C^2\longrightarrow X$ with subexponential growth. Then the holomorphic map $G:\C^{q+2}\longrightarrow X\times\T^q$, $G(z,w)=(f(z),[w])$, also has subexponential growth, with respect to the product Hermitian metric on $X\times\T^q$. \label{3}
\end{lem}
\begin{proof}
We equip $X\times\T^q$ with the product Hermitian metric $\Omega=\omega_X+\omega_\T$, where $\omega_\T$ is induced by a flat metric on $\T^q$. We choose unitary coordinates on the universal cover $\C^q$ so that the lift of $\omega_\T$ is the standard Euclidean Hermitian form $\omega_{\mathrm{eucl}}$. Write $\alpha=f^*\omega_X$, and let $M(z)$ be the Hermitian matrix representing $\alpha$ in the standard coordinates on $\C^2$. The pullback of $\Omega$ by $G$ is represented by the block diagonal matrix:
\[
K(z)=
\begin{pmatrix}
M(z)&0\\
0&I_q
\end{pmatrix}.
\]
In particular, we have:
\[
\operatorname{cof}(K)=
\begin{pmatrix}
\operatorname{cof}(M)&0\\
0&(\det M)I_q
\end{pmatrix}.
\]
Since $f$ is non-degenerate, $G$ is also non-degenerate. We first compare the volume functions. Since $\alpha$ is supported on the $\C^2$-factor and $\omega_{\mathrm{eucl}}$ is the standard Euclidean Hermitian form on the $\C^q$-factor, we have: $\displaystyle\frac{G^*\Omega^{q+2}}{(q+2)!}=\frac{\alpha^2}{2!}\wedge\frac{\omega_{\mathrm{eucl}}^q}{q!}$. Integrating first in the $w$-variable gives:
\begin{equation}
V_{\Omega,G}(r)=c_q\int_{\B_r^2}(r^2-|z|^2)^q\,dV_{\omega_X,f}(z), \label{19}
\end{equation}
where $dV_{\omega_X,f}=\alpha^2/2!$ and $c_q>0$ is a dimensional constant. Since $(r^2-|z|^2)^q\leq r^{2q}$ on $\B_r^2$, we obtain: $V_{\Omega,G}(r)\leq Cr^{2q}V_{\omega_X,f}(r)$. On the other hand, restricting the integral in \eqref{19} to $\B_{r/2}^2$, where $r^2-|z|^2\geq3r^2/4$, yields:
\begin{equation}
V_{\Omega,G}(r)\geq cr^{2q}V_{\omega_X,f}(r/2). \label{20}
\end{equation}
\hspace{2pt} We next establish the boundary growth estimate. Using the expression for $\operatorname{cof}(K)$, we get:
\[
\operatorname{cof}(K)(\nu,\nu)=\frac{1}{r^2}\left(\operatorname{cof}(M)(z,z)+(\det M)|w|^2\right).
\]
For $z\in\B_r^2$, set $s(z)=\sqrt{r^2-|z|^2}$. We parametrize the sphere $\Sp_r^{q+2}$ by: $(z,\xi)\longmapsto (z,s(z)\xi)$, $z\in\B_r^2$, $\xi\in\Sp_1^q$. The Jacobian of this parametrization gives: $dS_{\mathrm{eucl}}=c'_q r\,s(z)^{2q-2}\,dV_{\C^2}(z)\,d\sigma(\xi)$, where $c'_q>0$ is a dimensional constant and $d\sigma$ is the standard surface measure on $\Sp_1^q$. Indeed, the angular directions contribute the factor $s(z)^{2q-1}$, while the determinant in the four base directions contributes the factor $r/s(z)$. Substituting these expressions into the boundary integral formula and integrating in $\xi$, we obtain:
\begin{equation}
I_{\Omega,G}(r)\leq C\left(V_{\Omega,G}(r)+Z_q(r)\right), \label{21}
\end{equation}
where $\displaystyle Z_q(r)=\int_{\B_r^2}(r^2-|z|^2)^{q-1}\operatorname{cof}(M)(z,z)\,dV_{\C^2}(z)$. Here the term involving $(\det M)|w|^2$ gives a constant multiple of $V_{\Omega,G}(r)$, by \eqref{19}. We now estimate $Z_q(r)$ in terms of $I_{\omega_X,f}$. Applying polar coordinates in $\C^2$ and using the boundary integral formula for $f$, we have:
\[
I_{\omega_X,f}(t)=2t\int_{\Sp_t^3}\operatorname{cof}(M)(\nu_t,\nu_t)\,dS_{\mathrm{eucl}}=\frac{2}{t}\int_{\Sp_t^3}\operatorname{cof}(M)(z,z)\,dS_{\mathrm{eucl}},
\]
where $\nu_t=z/t$ is the Euclidean unit normal to $\Sp_t^3$. Consequently, we obtain:
\begin{equation}
Z_q(r)=\frac{1}{2}\int_0^r t(r^2-t^2)^{q-1}I_{\omega_X,f}(t)\,dt. \label{22}
\end{equation}
There exist constants $C>0$ and $r_0>0$ such that: $I_{\omega_X,f}(t)\leq CtV_{\omega_X,f}(t)$ for every $t\geq r_0$ (since $f$ has subexponential growth). The contribution to \eqref{22} from $0\leq t\leq r_0$ is $O(r^{2q-2})$. Indeed, $M$ and hence $\operatorname{cof}(M)$ are bounded on the compact ball $\overline{\B}_{r_0}^2$, so $\operatorname{cof}(M)(z,z)=O(|z|^2)$ there. It follows from the boundary integral formula that $I_{\omega_X,f}(t)=O(t^4)$ as $t\to0$, and in particular the integral of $tI_{\omega_X,f}(t)$ over $[0,r_0]$ is finite. Since $(r^2-t^2)^{q-1}\leq r^{2q-2}$, the claimed estimate follows. For the remaining contribution, we obtain:
\[
\begin{aligned}
Z_q(r)&\leq Cr^{2q-2}+C\int_{r_0}^r t^2(r^2-t^2)^{q-1}V_{\omega_X,f}(t)\,dt\\
&\leq Cr^{2q-2}+Cr\int_0^r t(r^2-t^2)^{q-1}V_{\omega_X,f}(t)\,dt.
\end{aligned}
\]
On the other hand, integration by parts in \eqref{19}, using $V_{\omega_X,f}(t)=\int_{\B_t^2}dV_{\omega_X,f}$, yields:
\begin{equation}
V_{\Omega,G}(r)=2qc_q\int_0^r t(r^2-t^2)^{q-1}V_{\omega_X,f}(t)\,dt. \label{23}
\end{equation}
Indeed, the boundary term at $t=r$ vanishes because $(r^2-t^2)^q=0$, while the boundary term at $t=0$ vanishes because $V_{\omega_X,f}(0)=0$. It follows that: $Z_q(r)\leq Cr^{2q-2}+CrV_{\Omega,G}(r)$.

\hspace{2pt} Since $f$ is non-degenerate, there exists a point at which its differential has rank two. The density $dV_{\omega_X,f}$ is therefore strictly positive on a neighbourhood of that point. Consequently, $V_{\omega_X,f}(r/2)$ is bounded below by a positive constant for all sufficiently large $r$. By \eqref{20}, this gives $V_{\Omega,G}(r)\geq cr^{2q}$ for all sufficiently large $r$. In particular, $r^{2q-2}\leq CrV_{\Omega,G}(r)$ for such $r$, and hence: $Z_q(r)\leq CrV_{\Omega,G}(r)$. Combining this estimate with \eqref{21}, we obtain:
\begin{equation}
I_{\Omega,G}(r)\leq CrV_{\Omega,G}(r). \label{24}
\end{equation}
\hspace{2pt} It remains to verify the second condition in the definition of subexponential growth. Set:
\[
F_{\omega_X,f}(r)=\int_0^rV_{\omega_X,f}(t)\,dt,\qquad F_{\Omega,G}(r)=\int_0^rV_{\Omega,G}(t)\,dt.
\]
The upper bound following from \eqref{19} gives: $\displaystyle F_{\Omega,G}(r)\leq C\int_0^r t^{2q}V_{\omega_X,f}(t)\,dt\leq Cr^{2q}F_{\omega_X,f}(r)$. Fix $\lambda>0$. Since $f$ satisfies the second subexponential growth condition, applied with $2\lambda$, there exists a sequence $r_j\longrightarrow+\infty$ such that: $\displaystyle\frac{r_j}{2\lambda}-\log F_{\omega_X,f}(r_j)\longrightarrow+\infty$. Using the preceding comparison, we obtain:
\[
\begin{aligned}
\frac{r_j}{\lambda}-\log F_{\Omega,G}(r_j)
&\geq \frac{r_j}{\lambda}-\log F_{\omega_X,f}(r_j)-2q\log r_j-C\\
&=\frac{r_j}{2\lambda}+\left(\frac{r_j}{2\lambda}-\log F_{\omega_X,f}(r_j)\right)-2q\log r_j-C\longrightarrow+\infty.
\end{aligned}
\]
Therefore: $\displaystyle\limsup_{r\to+\infty}\left(\frac{r}{\lambda}-\log F_{\Omega,G}(r)\right)=+\infty$. This proves condition~(\textit{ii}) of subexponential growth for $G$. Together with \eqref{24}, this completes the proof.
\end{proof}
\hspace{2pt} We prove that $p$-cyclic hyperbolicity is not open under holomorphic deformations for any integer $p\geq2$, independently of the dimension of the fibers. More precisely:
\begin{thm}
For every pair of integers $n\geq p\geq2$, there exists a holomorphic family $\pi:\mathcal{Y}\longrightarrow S$ of compact complex manifolds of dimension $n$, parametrized by a neighbourhood $S$ of $0$ in $\C$, such that $Y_0$ is $p$-cyclically hyperbolic, whereas $Y_t$ is not $p$-cyclically hyperbolic for every $t\neq0$.
\end{thm}
\begin{proof}
We first recall the deformation constructed by G. Dloussky in \cite[Section~4.3.2]{dloussky2014from}. In the case $J=\{0,1\}$, it gives a holomorphic family of compact complex surfaces with $b_2=2$, parametrized by a neighbourhood of $(0,0)$ in the $(a_0,a_1)$-plane. The central fiber is an Inoue--Hirzebruch surface with two singular rational curves, the two coordinate axes correspond to intermediate surfaces away from the origin, and the fibers corresponding to parameters outside the coordinate axes are Enoki surfaces. In particular, restricting this family to the diagonal $a_0=a_1=t$, and shrinking the parameter disc if necessary, we obtain a holomorphic family $\pi_X:\mathcal{X}\longrightarrow S$ such that $X_0$ is an Inoue--Hirzebruch surface and $X_t$ is an Enoki surface for every $t\in S\setminus\{0\}$. By the proof of Proposition~\ref{10}, the central fiber $X_0$ satisfies the stronger property that there is no non-degenerate holomorphic map $\C^2\longrightarrow X_0$. On the other hand, Proposition~\ref{9} shows that every Enoki surface admits a non-degenerate holomorphic map $\C^2\longrightarrow X_t$ with subexponential growth.

\hspace{2pt} Fix integers $n\geq p\geq2$, and set $q=p-2$ and $s=n-p$. Let $\T^q=\C^q/\Lambda$ be a complex torus of dimension $q$, where $\T^0$ is understood to be a point. Let $Z^s$ be a compact Kobayashi hyperbolic manifold of dimension $s$. For $s\geq1$, we may take $Z^s$ to be the product of $s$ compact Riemann surfaces of genus at least two; when $s=0$, we interpret $Z^0$ as a point. We consider the product family: $\mathcal{Y}=\mathcal{X}\times\T^q\times Z^s$ with projection $\pi:\mathcal{Y}\longrightarrow S$ induced by $\pi_X$. Its fibers are $Y_t=X_t\times\T^q\times Z^s$, and have complex dimension $2+q+s=n$.

\hspace{2pt} We first show that the central fiber is $p$-cyclically hyperbolic. Suppose, by contradiction, that there exists a non-degenerate holomorphic map $F:\C^p\longrightarrow X_0\times\T^q\times Z^s$. Write $F=(f,h_1,h_2)$ according to the three factors. Since $Z^s$ is Kobayashi hyperbolic, the map $h_2:\C^p\longrightarrow Z^s$ is constant. Consequently, the map $(f,h_1):\C^p\longrightarrow X_0\times\T^q$ is still non-degenerate. Since $\C^p$ is simply connected, the torus component $h_1$ lifts through the universal covering map $\C^q\longrightarrow\T^q$ to a holomorphic map $\widetilde{h}_1:\C^p\longrightarrow\C^q$. Choose a point $a\in\C^p$ at which $F$ has rank $p$. Then $dF_a=(df_a,d\widetilde{h}_{1,a},0)$ is injective. In particular, $df_a$ is injective on $\operatorname{Ker}d\widetilde{h}_{1,a}$. Since $\operatorname{rank}_{\C}d\widetilde{h}_{1,a}\leq q=p-2$, we have $\dim_{\C}\operatorname{Ker}d\widetilde{h}_{1,a}\geq p-(p-2)=2$. We may therefore choose a complex two-dimensional subspace $E\subset\operatorname{Ker}d\widetilde{h}_{1,a}$. The restriction $df_{a|E}$ is injective and, since both $E$ and $T_{f(a)}X_0$ have complex dimension two, it is an isomorphism. It follows that the restriction of $f$ to the affine plane $a+E$ defines a non-degenerate holomorphic map $f_{|a+E}:a+E\simeq\C^2\longrightarrow X_0$, contradicting the stronger property of $X_0$ recalled above. We conclude that there is no non-degenerate holomorphic map $\C^p\longrightarrow Y_0$, and hence $Y_0$ is $p$-cyclically hyperbolic. It remains to show that the non-central fibers are not $p$-cyclically hyperbolic. For every $t\neq0$, the surface $X_t$ is an Enoki surface. By Proposition~\ref{9}, there exists a non-degenerate holomorphic map $f_t:\C^2\longrightarrow X_t$ with subexponential growth.

\hspace{2pt} If $p=2$, we regard $f_t$ as a map into $Y_t=X_t\times Z^s$ by fixing an arbitrary point $z_0\in Z^s$. The resulting map $\Phi_t:\C^2\longrightarrow Y_t$, $\Phi_t(z)=(f_t(z),z_0)$ is non-degenerate and has the same growth functions as $f_t$, with respect to the product Hermitian metric on $Y_t$. Thus $Y_t$ is not $2$-cyclically hyperbolic.

\hspace{2pt} Suppose now that $p>2$, so that $q=p-2\geq1$. Applying Lemma~\ref{3} to $f_t$, we obtain a non-degenerate holomorphic map $G_t:\C^p\longrightarrow X_t\times\T^{p-2}$, $G_t(z,w)=(f_t(z),[w])$ with subexponential growth. Fixing an arbitrary point $z_0\in Z^s$, we define $\Phi_t:\C^p\longrightarrow Y_t$, $\Phi_t(z,w)=(f_t(z),[w],z_0)$. Equip $Y_t$ with the product Hermitian metric induced by the metrics chosen on its factors. Since the component of $\Phi_t$ into $Z^s$ is constant, its pullback Hermitian form is precisely the pullback form used for $G_t$. Thus $\Phi_t$ has the same volume and boundary growth functions as $G_t$, and in particular has subexponential growth. It follows that $Y_t$ is not $p$-cyclically hyperbolic for every $t\neq0$.
\end{proof}

\appendix
\section{Kobayashi non-hyperbolicity of certain \texorpdfstring{$X_k=\#_k\left(\Sp^3\times\Sp^3\right)$}{}}
\label{app:connected-sums}

\hspace{2pt} Throughout this appendix, we use the convention that $\CP(E)$ parametrizes one-dimensional vector subspaces of the fibers of a vector bundle $E$. In particular, $\mathcal{O}_{\CP(E)}(1)$ denotes the dual of the tautological line bundle.

\hspace{2pt} The strategy is to exhibit rational curves with normal bundle $\mathcal{O}_{\CP^1}(-1)^{\oplus2}$ on the smooth threefolds that are contracted in the conifold transitions. We then show that, in each construction, at least one such curve remains disjoint from the exceptional curves. Such a curve lies in the regular locus of the resulting nodal threefold and persists under smoothing.

\begin{itemize}
\item \textbf{Persistence of $(-1,-1)$-curves under smoothing.} We begin with the deformation-theoretic statement used throughout the appendix.
\begin{lem}\label{lem:persistence-minus-one-curves}
Let $\pi:\mathcal{Y}\longrightarrow\Delta$ be a one-parameter smoothing of a compact complex threefold $Y_0$ with ordinary double points, where $\Delta$ is a sufficiently small disc in $\C$. Let $C\subset Y_0^{\mathrm{reg}}$ be a smooth rational curve such that $N_{C/Y_0}\simeq\mathcal{O}_{\CP^1}(-1)\oplus\mathcal{O}_{\CP^1}(-1)$. Then, after possibly shrinking $\Delta$, every nearby smooth fiber $Y_t$ contains a smooth rational curve $C_t$ deforming $C$. In particular, $Y_t$ is not Kobayashi hyperbolic.
\end{lem}
\begin{proof}
Since $\pi$ is flat and $C$ is contained in the smooth locus of $Y_0$, there exists an open neighbourhood $U$ of $C$ in $\mathcal{Y}$ which is smooth and on which $\pi$ is a holomorphic submersion. The normal bundles of $C$ in $Y_0$ and in $\mathcal{Y}$ therefore fit into the exact sequence: $\displaystyle 0\longrightarrow N_{C/Y_0}\longrightarrow N_{C/\mathcal{Y}}\longrightarrow N_{Y_0/\mathcal{Y}}|_C\longrightarrow0$. Since $N_{Y_0/\mathcal{Y}}|_C\simeq\mathcal{O}_C$, this sequence becomes: $\displaystyle 0\longrightarrow\mathcal{O}_{\CP^1}(-1)^{\oplus2}\longrightarrow N_{C/\mathcal{Y}}\longrightarrow\mathcal{O}_{\CP^1}\longrightarrow0$. The extension splits because $\operatorname{Ext}^1\bigl(\mathcal{O}_{\CP^1},\mathcal{O}_{\CP^1}(-1)^{\oplus2}\bigr)=H^1\bigl(\CP^1,\mathcal{O}_{\CP^1}(-1)^{\oplus2}\bigr)=0$. Thus: $\displaystyle N_{C/\mathcal{Y}}\simeq\mathcal{O}_{\CP^1}\oplus\mathcal{O}_{\CP^1}(-1)^{\oplus2}$. In particular, $H^1(C,N_{C/\mathcal{Y}})=0$ and $h^0(C,N_{C/\mathcal{Y}})=1$. Let $\mathscr{D}(U)$ denote the Douady space of compact analytic subspaces of $U$ \cite{douady1966probleme}. By Kodaira's deformation theorem for compact complex submanifolds \cite{kodaira1962completeness}, the vanishing of $H^1(C,N_{C/\mathcal{Y}})$ implies that $\mathscr{D}(U)$ is smooth at $[C]$, with tangent space naturally identified with $H^0(C,N_{C/\mathcal{Y}})$. In particular, $\mathscr{D}(U)$ is one-dimensional in a neighbourhood of $[C]$. Let $W$ be a sufficiently small neighbourhood of $[C]$ in $\mathscr{D}(U)$ and let $\mathscr{C}\subset W\times U$ denote the restriction of the universal family to $W$. Since the central member $C$ is smooth and connected, after shrinking $W$, the projection $\mathscr{C}\longrightarrow W$ is a proper holomorphic submersion with connected fibers. By Ehresmann's theorem, its fibers are diffeomorphic to $C\simeq\CP^1$, and hence are smooth rational curves. For every $s\in W$, the restriction of $\pi$ to the corresponding compact connected curve $C_s$ is constant by the maximum principle. Thus the family $\mathscr{C}$ induces a holomorphic map $\varphi:W\longrightarrow\Delta$, characterized by $C_s\subset Y_{\varphi(s)}$. The holomorphicity of $\varphi$ follows from the existence of local holomorphic sections of the submersion $\mathscr{C}\longrightarrow W$. In particular, by the universal property of the relative Douady space $\mathscr{D}(\mathcal{Y}/\Delta)$ \cite{pourcin1969douady}, this family determines a holomorphic map $W\longrightarrow\mathscr{D}(\mathcal{Y}/\Delta)$ over $\Delta$. Under the identification $T_{[C]}W\simeq H^0(C,N_{C/\mathcal{Y}})$, the differential of $\varphi$ at $[C]$ is precisely the map induced by the normal-bundle projection $N_{C/\mathcal{Y}}\longrightarrow\mathcal{O}_C$, namely:
\[
d\varphi_{[C]}:H^0(C,N_{C/\mathcal{Y}})\longrightarrow H^0(C,\mathcal{O}_C)\simeq T_0\Delta.
\]
The cohomology sequence associated with the preceding exact sequence shows that this map is surjective, since $H^1(C,N_{C/Y_0})=0$. As both spaces are one-dimensional, $d\varphi_{[C]}$ is an isomorphism. The holomorphic inverse function theorem therefore implies that, after shrinking $W$ and $\Delta$, the map $\varphi:W\longrightarrow\Delta$ is a biholomorphism. Consequently, for every sufficiently small $t\in\Delta$, the fiber $Y_t$ contains the smooth rational curve $C_t$ corresponding to $\varphi^{-1}(t)$. Equivalently, the relative Douady space admits a local holomorphic section over $\Delta$ passing through $[C]$. In particular, every nearby smooth fiber $Y_t$ contains a non-constant holomorphic image of $\CP^1$, and hence is not Kobayashi hyperbolic.
\end{proof}
\hspace{2pt} We will repeatedly use the following normal-bundle observation. Suppose that $Z$ is a smooth complex fourfold, $Y\subset Z$ is a smooth anticanonical hypersurface, and $C\simeq\CP^1$ is a smooth curve in $Y$. By adjunction, $K_Y\simeq\mathcal{O}_Y$. Applying adjunction to the embedding $C\hookrightarrow Y$, we get: $\displaystyle K_C\simeq K_Y|_C\otimes\det N_{C/Y}$. Consequently, the rank-two normal bundle $N_{C/Y}$ satisfies $\det N_{C/Y}\simeq K_C\otimes K_Y^{-1}|_C\simeq\mathcal{O}_{\CP^1}(-2)$, hence $\deg N_{C/Y}=-2$. By the Birkhoff--Grothendieck splitting theorem, there exist integers $a,b\in\Z$ such that $N_{C/Y}\simeq\mathcal{O}_{\CP^1}(a)\oplus\mathcal{O}_{\CP^1}(b)$, with $a+b=-2$. If $H^0(C,N_{C/Y})=0$, then necessarily $a,b\leq-1$, which forces $a=b=-1$. Thus: $\displaystyle H^0(C,N_{C/Y})=0\Longleftrightarrow N_{C/Y}\simeq\mathcal{O}_{\CP^1}(-1)^{\oplus2}$.

\item \textbf{The tetra-quadric construction.} We first consider the tetra-quadric $Z=(\CP^1)^4$. Let $H_i$ denote the pullback of the hyperplane class from the $i$-th factor. A general anticanonical hypersurface $Y\subset Z$ is a smooth Calabi--Yau threefold of multidegree $(2,2,2,2)$, since $-K_Z\simeq
\mathcal{O}_Z(2,2,2,2)$. For each $i\in\{1,2,3,4\}$, consider the projection $p_i:(\CP^1)^4\longrightarrow(\CP^1)^3$ obtained by forgetting the $i$-th factor. Its fibers are rational curves of degree $e_i=(0,\ldots,0,1,0,\ldots,0)$, where the nonzero entry is in the $i$-th position. We determine the number of fibers of $p_i$ that are contained in a general anticanonical hypersurface $Y$. Fix $i$, and write $B_i=(\CP^1)^3$ for the base of $p_i$. Restricting the defining equation of $Y$ to a fiber of $p_i$ gives a homogeneous polynomial of degree two on that fiber. Such a polynomial vanishes identically if and only if its three coefficients vanish. These coefficients are sections of $\mathcal{O}_{B_i}(2,2,2)$. For a general hypersurface, their common zero locus consists of finitely many reduced points. Its cardinality is the top intersection number: $\displaystyle\int_{B_i}(2H_j+2H_k+2H_\ell)^3$, $\{j,k,\ell\}=\{1,2,3,4\}\setminus\{i\}$. Since: $H_j^2=H_k^2=H_\ell^2=0$, and $\displaystyle\int_{B_i}H_jH_kH_\ell=1$, we obtain: $\displaystyle\int_{B_i}(2H_j+2H_k+2H_\ell)^3=6\cdot2^3=48$. Thus each of the four projections contributes exactly $48$ fibers, and the total number of fiber curves is $4\cdot48=192$. We next compute the normal bundle of each such curve. Fix one of these curves $C$, say a fiber of $p_i$. Its normal bundle in $Z$ is trivial: $N_{C/Z}\simeq\mathcal{O}_{\CP^1}^{\oplus3}$. Choose local coordinates $z_1,z_2,z_3$ on the base near the point $b\in B_i$ over which $C$ lies, and homogeneous coordinates $[u:v]$ on the fiber. The defining equation of $Y$, near $C$, can be written as $F(z,u,v)=s_0(z)u^2+s_1(z)uv+s_2(z)v^2$. Since $C\subset Y$, we have $s_0(b)=s_1(b)=s_2(b)=0$. For a general hypersurface, the common zero of the three coefficient sections is transverse. Hence the differentials $ds_0(b)$, $ds_1(b)$, $ds_2(b)$ are linearly independent. The normal sequence: $0\longrightarrow N_{C/Y}\longrightarrow N_{C/Z}\longrightarrow N_{Y/Z}|_C\longrightarrow0$ therefore becomes: $0\longrightarrow N_{C/Y}\longrightarrow\mathcal{O}_{\CP^1}^{\oplus3}\overset{\varphi}{\longrightarrow}\mathcal{O}_{\CP^1}(2)\longrightarrow0$, where, after a linear change of basis in the source, $\varphi$ is the evaluation morphism defined by $u^2$, $uv$,and $v^2$. This is the standard evaluation sequence: $0\longrightarrow\mathcal{O}_{\CP^1}(-1)^{\oplus2}\longrightarrow\mathcal{O}_{\CP^1}^{\oplus3}\longrightarrow\mathcal{O}_{\CP^1}(2)\longrightarrow0$. It follows that: $N_{C/Y}\simeq\mathcal{O}_{\CP^1}(-1)^{\oplus2}$. We now address disjointness. Distinct fibers of the same projection are disjoint. For fibers belonging to two different projections, we use the generic non-intersection result for curves of distinct basic degrees in a general complete intersection Calabi--Yau threefold in a product of projective spaces; see Xu \cite[Proposition~4]{xu2013conifold}. In the present case, this applies to the five curve classes: $e_1$, $e_2$, $e_3$, $e_4$, and $e=(1,1,1,1)$. In particular, for a generic tetra-quadric, the four families of fiber curves are pairwise disjoint, and the additional curve in the diagonal class $e$ used in Xu's conifold transition is disjoint from all four families.

\hspace{2pt} Xu's conifold transition contracts five pairwise disjoint rational curves: one in each of the four basic classes $e_i$, together with one additional curve in the diagonal class $e$. Thus exactly one curve is contracted from each of the four families of $48$ fibers. Consequently: $192-4=188$ fiber curves remain in the regular locus of the resulting nodal threefold. Each of them has normal bundle $\mathcal{O}_{\CP^1}(-1)^{\oplus2}$ and is disjoint from the nodes. By Lemma~\ref{lem:persistence-minus-one-curves}, these curves persist under smoothing. The resulting smooth threefold is diffeomorphic to $X_{70}=\mathop{\#}_{70}(\Sp^3\times\Sp^3)$ by Xu's construction. It follows that the complex structure on $X_{70}$ obtained in this way is Kobayashi non-hyperbolic.

\item \textbf{The toric projective-bundle constructions.} We now treat the further examples arising from Xu's toric constructions. The ambient toric fourfolds in question admit descriptions as projective bundles over projective spaces, or as products of projective spaces. We count lines in the fibers of the corresponding projections that are contained in a general anticanonical hypersurface.

\hspace{2pt} The enumerative counts alone do not suffice: we must also verify that the counted curves are pairwise disjoint and disjoint from the other curves contracted in the conifold transition. We first carry out the enumerative calculations and then explain how the required disjointness follows from the incidence analysis in Xu \cite[Sections~3--4]{xu2012new}.

\item \textbf{The projective-line fiber cases: $B_2,B_3,B_4$.} Let: $B=\CP^3$, $E_a=\mathcal{O}_{\CP^3}(a)\oplus\mathcal{O}_{\CP^3}$, and $Z_a=\CP_{\CP^3}(E_a)$, where $a\in\{1,2\}$. The projection $\pi:Z_a\longrightarrow\CP^3$ has fibers isomorphic to $\CP^1$. With our lines convention: $-K_{Z_a}\simeq\mathcal{O}_{Z_a}(2)\otimes\pi^*\mathcal{O}_{\CP^3}(4+a)$. A section of this anticanonical bundle restricts to a quadratic polynomial on each fiber. The three coefficients of this quadratic are sections of the line bundles: $\mathcal{O}_{\CP^3}(4-a)$, $\mathcal{O}_{\CP^3}(4)$ and $\mathcal{O}_{\CP^3}(4+a)$, respectively. A fiber is contained in the anticanonical hypersurface precisely when all three coefficients vanish at the corresponding point of the base. For a general anticanonical section, these three sections meet transversely. The number of fibers contained in the hypersurface is therefore: $\displaystyle\int_{\CP^3}(4-a)H\cdot4H\cdot(4+a)H=4(16-a^2)$, where $H=c_1(\mathcal{O}_{\CP^3}(1))$. Thus we obtain:
\[
\begin{array}{c|c|c}
\text{Ambient fourfold}&a&\text{Number of fiber curves}\\
\hline
B_2&2&48\\
B_3&1&60.
\end{array}
\]
The third example is $B_4=\CP^1\times\CP^3$. The anticanonical bundle is: $-K_{B_4}\simeq\mathcal{O}_{\CP^1\times\CP^3}(2,4)$. For a general anticanonical hypersurface, its restriction to a fiber of the projection onto $\CP^3$ is a quadratic polynomial on $\CP^1$. Its three coefficients are sections of $\mathcal{O}_{\CP^3}(4)$. The number of fibers contained in the hypersurface is therefore: $\displaystyle\int_{\CP^3}(4H)^3=64$. We compute the normal bundles of these fiber curves. Let $C$ be one of the fibers contained in the anticanonical hypersurface $Y$. In each of the three ambient fourfolds, the normal bundle of a fiber in the ambient space is: $N_{C/Z}\simeq\mathcal{O}_{\CP^1}^{\oplus3}$. As in the tetra-quadric case, write the defining equation locally as $F(z;u,v)=s_0(z)u^2+s_1(z)uv+s_2(z)v^2$. At a fiber contained in $Y$, all three coefficients vanish. For a general anticanonical section, their common zero is transverse, so their differentials are linearly independent. The normal sequence is the evaluation sequence $0\longrightarrow N_{C/Y}\longrightarrow\mathcal{O}_{\CP^1}^{\oplus3}\overset{(u^2,uv,v^2)}{\longrightarrow}\mathcal{O}_{\CP^1}(2)\longrightarrow0$. Hence: $N_{C/Y}\simeq\mathcal{O}_{\CP^1}(-1)^{\oplus2}$. The coefficient line bundles in the $B_2$ and $B_3$ cases have positive degrees, and the same is true of the three coefficient line bundles in the $B_4$ case. Thus the relevant coefficient systems are globally generated, and the transversality assertions above hold for a general anticanonical hypersurface.

\item \textbf{The $C_1,C_2,C_3,C_4$ constructions.} We now consider the four toric fourfolds that are projective bundles over $\CP^2$. For $a\in\{2,1,-1,0\}$, put: $E_a=\mathcal{O}_{\CP^2}(a)^{\oplus2}\oplus\mathcal{O}_{\CP^2}$, and $Z_a=\CP_{\CP^2}(E_a)$. The projection $\pi:Z_a\longrightarrow\CP^2$ has fibers isomorphic to $\CP^2$. With our convention: $-K_{Z_a}\simeq\mathcal{O}_{Z_a}(3)\otimes\pi^*\mathcal{O}_{\CP^2}(3+2a)$. Set $\ell=3+2a$. A general anticanonical hypersurface $Y_a\subset Z_a$ is therefore defined by a section of $\mathcal{O}_{Z_a}(3)\otimes\pi^*\mathcal{O}_{\CP^2}(\ell)$. We count the lines in the fibers of $\pi$ that are contained in $Y_a$. Let $q:G=\operatorname{Gr}_{\CP^2}(2,E_a)\longrightarrow\CP^2$ be the relative Grassmannian parametrizing two-dimensional vector subspaces of the fibers of $E_a$. A point of $G$ corresponds to a line in a fiber $\CP^2$ of $Z_a$. Let $S$ be the tautological rank-two subbundle on $G$. The restriction of the defining cubic to the corresponding line is a binary cubic. Thus the condition that the line be contained in $Y_a$ is the vanishing of a section of $F_a=\operatorname{Sym}^3(S^*)\otimes q^*\mathcal{O}_{\CP^2}(\ell)$. This bundle has rank four, and $\dim G=2+\dim\operatorname{Gr}(2,3)=4$. For a general section, the zero locus is finite and its length is $\displaystyle\int_Gc_4(F_a)$. Since $E_a$ has rank three, the relative Grassmannian $G$ is naturally isomorphic to $\CP(E_a^*)$: a two-dimensional subspace of a three-dimensional vector space is the kernel of a nonzero linear functional. Write: $h=c_1(\mathcal{O}_{\CP^2}(1))$, $\xi=c_1(\mathcal{O}_{\CP(E_a^*)}(1))$. The tautological exact sequence gives: $0\longrightarrow S\longrightarrow q^*E_a\longrightarrow\mathcal{O}_{\CP(E_a^*)}(1)\longrightarrow0$. Thus $c_1(S^*)=\xi-2ah$, and $c_2(S^*)=\xi^2-2ah\xi+a^2h^2$. The projective-bundle formula yields: $q_*(\xi^2)=1$, $q_*(\xi^3)=2ah$ and $q_*(\xi^4)=3a^2h^2$. For the top Chern class, put: $u=c_1(S^*)=\xi-2ah$ and $v=c_2(S^*)=\xi^2-2ah\xi+a^2h^2$. If $x,y$ are the Chern roots of $S^*$, then the Chern roots of $\operatorname{Sym}^3(S^*)$ are: $3x$, $2x+y,$ $x+2y$, $3y$. After tensoring by a line bundle of first Chern class $\ell h$, the top Chern class is:
\[
c_4(F_a)=18u^2v+9v^2+6\ell h\,u^3+30\ell h\,uv+11\ell^2h^2u^2+10\ell^2h^2v.
\]
Substituting the expressions for $u$ and $v$, and applying the three pushforward identities above, gives: $q_*c_4(F_a)=3h^2\bigl(27a^2-28a\ell+7\ell^2\bigr)$. Since $\int_{\CP^2}h^2=1$, the number of lines is: $\displaystyle\int_Gc_4(F_a)=3\bigl(27a^2-28a\ell+7\ell^2\bigr)$. For the four values of $a$, we obtain:
\[
\begin{array}{c|c|c|c}
\text{Fourfold}&a&\ell=3+2a&
\displaystyle\int_Gc_4(F_a)\\
\hline
C_1&2&7&177\\
C_2&1&5&186\\
C_3&-1&1&186\\
C_4&0&3&189.
\end{array}
\]
\hspace{2pt} We justify that the counted lines are reduced and pairwise disjoint. The anticanonical sections are fiberwise cubic polynomials with coefficients in the summands of $\operatorname{Sym}^3(E_a^*)\otimes\mathcal{O}_{\CP^2}(\ell)$. The degrees of these summands are: $\ell$, $\ell-a$, $\ell-2a$, $\ell-3a$. For the four values of $a$ above, these degrees are respectively: $(7,5,3,1)$, $(5,4,3,2)$, $(1,2,3,4)$, $(3,3,3,3)$. They are all nonnegative. Hence the coefficient line bundles are globally generated, and the induced section of $F_a$ is general enough to be transverse. Its zero locus is therefore reduced and consists of precisely the number of points computed above. For disjointness within a fiber, observe that two distinct lines in $\CP^2$ always intersect. A plane cubic containing two distinct lines must be divisible by the product of their two linear equations. The remaining factor is a linear form. The locus of such cubics is therefore parametrized by two lines and a third line, and has dimension at most $2+2+2=6$ inside the projective space $\CP^9$ of plane cubics. It consequently has codimension at least three. Since the base of the family has dimension two, a general family of fiber cubics avoids this locus. Thus no fiber of a general $Y_a$ contains two distinct lines. Lines in distinct fibers are disjoint because the fibers of $\pi$ are disjoint.

\hspace{2pt} We also verify their normal bundles. Let $C$ be one of the lines counted above. Any infinitesimal deformation of $C$ in $Z_a$ remains in a fiber of $\pi$. Indeed, the degree of $\pi^*H$ on $C$ is zero, where $H$ is an ample divisor on the base, and this degree is preserved under deformation. A curve of degree zero with respect to the pullback of an ample divisor on the base is mapped to a point by $\pi$. Thus infinitesimal deformations of $C$ in $Y_a$ are precisely infinitesimal deformations of the corresponding line in the fiber cubic. The transversality of the zero locus of the section of $F_a$ implies that this line is isolated. Hence $H^0(C,N_{C/Y_a})=0$. Since $Y_a$ is anticanonical in $Z_a$, adjunction gives $\deg N_{C/Y_a}=-2$. It follows that $N_{C/Y_a}\simeq\mathcal{O}_{\CP^1}(-1)^{\oplus2}$. 

\hspace{2pt} It remains to exhibit fiber lines which are disjoint from the curves selected for contraction. For our purposes, it is not necessary to establish that every uncontracted fiber line is disjoint from the exceptional locus: the existence of a single such line suffices. We therefore restrict ourselves to the ambient fourfolds $B_2,B_3,B_4,C_1,C_4$, which already yield all the desired diffeomorphism types.

\smallskip
\noindent\textit{Preliminary observation.} Let $Z=\CP_B(E)$, where $B=\CP^d$ and $E$ is a direct sum of line bundles, and let $L\subset B$ be a projective line. An embedding of vector bundles $\mathcal{O}_L(b)\hookrightarrow E|_L$ with locally free quotient determines a smooth rational curve $D_b\subset Z$ which projects isomorphically onto $L$. Writing $H=c_1(\pi^*\mathcal{O}_B(1))$ and $\xi=c_1(\mathcal{O}_Z(1))$, we have: $\displaystyle(H\cdot D_b,\xi\cdot D_b)=(1,-b)$. On the other hand, if $F$ is a fiber line, then $(H\cdot F,\xi\cdot F)=(0,1)$. We shall use the following description of the normal bundle:
\[
N_{D_b/Z}\simeq\mathcal{O}_{\CP^1}(1)^{\oplus(d-1)}\oplus\operatorname{Hom}\bigl(\mathcal{O}_L(b),E|_L/\mathcal{O}_L(b)\bigr).
\]
Indeed, the second summand is the normal bundle of the section $D_b$ in $\pi^{-1}(L)$, while the first corresponds to the normal bundle of $L$ in $B$. The splitting follows by considering the linear projection onto $L$ from a complementary linear subspace of $B$: on its domain of definition, each summand of $E$ is the pullback of its restriction to $L$. The family of curves obtained by varying $L$ and the embedding $\mathcal{O}_L(b)\hookrightarrow E|_L$ is smooth, with tangent space naturally identified with $H^0(D_b,N_{D_b/Z})$. For an anticanonical section $P$ vanishing on $D_b$, its differential induces the normal map: $\displaystyle N_{D_b/Z}\longrightarrow\mathcal{O}_Z(-K_Z)|_{D_b}$. Suppose that the induced map on global sections: $\displaystyle H^0(D_b,N_{D_b/Z})\longrightarrow H^0(D_b,\mathcal{O}_Z(-K_Z)|_{D_b})$ is an isomorphism. Since the line bundle on the right is globally generated in all the cases considered below, the normal map is surjective, so the hypersurface $(P=0)$ is smooth along $D_b$. Moreover, the normal sequence gives $H^0(D_b,N_{D_b/Y})=0$, and the adjunction argument established above yields $N_{D_b/Y}\simeq\mathcal{O}_{\CP^1}(-1)^{\oplus2}$. The same isomorphism ensures, by the holomorphic implicit function theorem applied to the incidence space of curves and anticanonical sections, that $D_b$ persists under small variations of $P$. Since the incidence space is algebraic, its image in the anticanonical linear system is constructible. Hence, the existence of such a curve on a nonempty Euclidean-open subset implies its existence on a nonempty Zariski-open subset of the anticanonical linear system. 

\textit{The $B_2$ construction.} Recall that $B_2=\CP_{\CP^3}\bigl(\mathcal{O}_{\CP^3}(2)\oplus\mathcal{O}_{\CP^3}\bigr)$. Write $[u:v:s:t]$ for the homogeneous coordinates on the base, and denote the homogeneous fiber coordinates by $[x:y]$, corresponding respectively to the summands $\mathcal{O}(2)$ and $\mathcal{O}$. The anticanonical sections are polynomials of the form: $\displaystyle P=A x^2+Bxy+Cy^2$, where $A,B,C$ are homogeneous polynomials on the base of degrees $2,4,6$, respectively. Consider the two skew lines $L_0=(s=t=0)$ and $L_1=(u=v=0)$ in the base. Over $L_0$, take the section $D_0$ defined by $x=0$. Over $L_1$, take the section $D_{-1}$ induced by the embedding $\mathcal{O}_{L_1}(-1)\hookrightarrow\mathcal{O}_{L_1}(2)\oplus\mathcal{O}_{L_1}$ given by $(s^3,t)$. These curves are disjoint because their projections to the base are disjoint. Consider the anticanonical section:
\[
P=usx^2+(v^4+t^4+vs^2t)xy+(su^5+tu^3v^2-s^3t^3)y^2.
\]
It vanishes along both $D_0$ and $D_{-1}$. Along $D_0$, the normal map is given by:
\[
\mathcal{O}(1)^{\oplus2}\oplus\mathcal{O}(2)
\overset{(u^5,u^3v^2,v^4)}{\longrightarrow}\mathcal{O}(6).
\]
The induced map on global sections is an isomorphism, since multiplication by $u^5$, $u^3v^2$ and $v^4$ produces all seven degree-six monomials in $u,v$. Over $L_1$, the restriction of $P$ is $(tx-s^3y)t^3y$. Along $D_{-1}$, the normal map is therefore given by:
\[
\mathcal{O}(1)^{\oplus2}\oplus\mathcal{O}(4)
\overset{(s^7,s^5t^2,t^4)}{\longrightarrow}\mathcal{O}(8).
\]
Again, the induced map on global sections is an isomorphism, since the three components produce respectively the degree-eight monomials in which the exponent of $t$ belongs to $\{0,1\}$, $\{2,3\}$ and $\{4,5,6,7,8\}$. By the preliminary observation, applied simultaneously to these two curves, a general anticanonical hypersurface contains disjoint curves $D_0,D_{-1}$ having normal bundle $\mathcal{O}_{\CP^1}(-1)^{\oplus2}$ and projecting onto skew lines in the base. Recall that the $48$ fiber curves counted above correspond to the common zeros of the three coefficient polynomials of degrees $2,4,6$ on $\CP^3$. Since this common zero locus is finite, its intersection with any projective line contains at most six points: at least one of the three polynomials restricts nontrivially to that line. Consequently, at most twelve of the $48$ fiber curves can meet $D_0\cup D_{-1}$. There are therefore at least $36$ fiber curves disjoint from these two curves. Choose one such fiber curve $F$ for contraction together with $D_0$ and $D_{-1}$. Their numerical classes satisfy $[D_{-1}]=[D_0]+[F]$, and they generate $H_2(Y,\Z)$ by the Lefschetz hyperplane theorem. Thus the conifold-transition criterion recalled above applies. At least $35$ of the remaining fiber curves are disjoint from the exceptional locus and consequently persist under smoothing by Lemma~\ref{lem:persistence-minus-one-curves}.

\textit{The $B_3$ construction.} We now have $B_3=\CP_{\CP^3}\bigl(\mathcal{O}_{\CP^3}(1)\oplus\mathcal{O}_{\CP^3}\bigr)$, whose anticanonical sections have the form $P=Ax^2+Bxy+Cy^2$, with $\deg A=3$, $\deg B=4$ and $\deg C=5$. Over the line $L=(s=t=0)$, take $D_1=(y=0)$ and $D_0=(x=0)$ to be the sections corresponding to the two summands of the vector bundle. For $D_1$, consider the anticanonical section $P_1=(su^2+tv^2)x^2$. The induced map on global sections of the normal bundles is: $\displaystyle H^0\bigl(\mathcal{O}(1)^{\oplus2}\oplus\mathcal{O}(-1)\bigr)
\overset{(u^2,v^2,0)}{\longrightarrow}H^0(\mathcal{O}(3))$, which is an isomorphism. For $D_0$, consider instead the anticanonical section $P_0=(su^4+tu^2v^2)y^2+v^4xy$. Its normal map induces the isomorphism: $\displaystyle H^0\bigl(\mathcal{O}(1)^{\oplus3}\bigr)
\overset{(u^4,u^2v^2,v^4)}{\longrightarrow}H^0(\mathcal{O}(5))$. 

The preliminary observation implies that a general anticanonical hypersurface contains curves of both types having normal bundle $\mathcal{O}_{\CP^1}(-1)^{\oplus2}$. These curves are disjoint: the curves of the first type lie in the distinguished section $(y=0)$, whereas the curves of the second type arise from embeddings $\mathcal{O}_L\hookrightarrow\mathcal{O}_L(1)\oplus\mathcal{O}_L$ whose second component is a non-zero constant, and hence avoid that distinguished section. The common zero locus of the three coefficient polynomials of degrees $3,4,5$ meets any line in the base in at most five points. Thus at most ten of the $60$ fiber curves can meet $D_0\cup D_1$. We may consequently choose a fiber curve $F$ disjoint from both curves and contract the three curves $F,D_0,D_1$. Their classes generate $H_2(Y,\Z)$ and satisfy the relation $[D_0]=[D_1]+[F]$. At least $49$ remaining fiber curves avoid the contracted locus and persist under smoothing.

\smallskip
\noindent\textit{Normal bundles of the enumerated fiber lines.} Let $Z=\CP_{\CP^2}(E_a)$, let $Y\subset Z$ be a general anticanonical hypersurface, and let $C\subset Y$ be one of the enumerated lines contained in the fiber $Z_b:=\pi^{-1}(b)\simeq\CP^2$ over a point $b\in\CP^2$. Since $C$ is a line in $\CP^2$, we have $N_{C/Z_b}\simeq\mathcal{O}_{\CP^1}(1)$. The inclusions $C\subset Z_b\subset Z$ give rise to the exact sequence: $\displaystyle 0\longrightarrow N_{C/Z_b}\longrightarrow N_{C/Z}\longrightarrow T_b\CP^2\otimes\mathcal{O}_C\longrightarrow0$. Since $H^1(C,N_{C/Z_b})=0$, the associated cohomology sequence yields: $\displaystyle 0\longrightarrow H^0(C,N_{C/Z_b})\longrightarrow H^0(C,N_{C/Z})\longrightarrow T_b\CP^2\longrightarrow0$. In particular, $h^0(C,N_{C/Z})=4$. On the other hand, let $q:G=\operatorname{Gr}_{\CP^2}(2,E_a)\longrightarrow\CP^2$ denote the relative Grassmannian parametrizing the lines in the fibers of $\pi$. The tangent space to the fiber of $q$ at the point $[C]\in G$ is naturally identified with $H^0(C,N_{C/Z_b})$. Moreover, the infinitesimal deformation map induced by the universal family of fiber lines identifies $T_{[C]}G$ with $H^0(C,N_{C/Z})$. Indeed, this map induces the canonical isomorphism on the vertical tangent spaces and the identity on the quotient spaces identified with $T_b\CP^2$ in the corresponding exact sequences. Let $s_Y\in H^0(G,F_a)$ denote the section induced by the anticanonical equation defining $Y$. Under the preceding identification and the natural identification $(F_a)_{[C]}\simeq H^0(C,N_{Y/Z}|_C)\simeq H^0(\CP^1,\mathcal{O}_{\CP^1}(3))$, the differential of $s_Y$ at its zero $[C]$ is precisely the map on global sections induced by the normal-bundle sequence: $\displaystyle 0\longrightarrow N_{C/Y}\longrightarrow N_{C/Z}\longrightarrow N_{Y/Z}|_C\longrightarrow0$. Since $s_Y$ is transverse to the zero section and $\dim G=\operatorname{rank}F_a=4$, this differential is an isomorphism. Consequently:
\[
H^0(C,N_{C/Y})=\operatorname{Ker}\left(H^0(C,N_{C/Z})\longrightarrow H^0(C,N_{Y/Z}|_C)\right)=0.
\]
The normal-bundle observation established above yields $N_{C/Y}\simeq\mathcal{O}_{\CP^1}(-1)^{\oplus2}$.

\smallskip
\noindent\textit{The $C_1$ construction.} Recall that $C_1=\CP_{\CP^2}\bigl(\mathcal{O}_{\CP^2}(2)^{\oplus2}\oplus\mathcal{O}_{\CP^2}\bigr)$. Write $[u:v:w]$ for the base coordinates and $[x_1:x_2:y]$ for the fiber coordinates. The coefficients of the anticanonical cubic have degrees $1$, $3$, $5$ and $7$, according to whether the corresponding monomials contain respectively zero, one, two or three powers of $y$. Over the line $L=(w=0)$, consider first the section $D_0=(x_1=x_2=0)$. The anticanonical section $\displaystyle P_0=wu^6y^3+u^3v^2x_1y^2+v^5x_2y^2+v(x_1^3+x_2^3)$ vanishes along $D_0$. Its normal map induces the isomorphism: $\displaystyle H^0\bigl(\mathcal{O}(1)\oplus\mathcal{O}(2)^{\oplus2}\bigr)\overset{(u^6,u^3v^2,v^5)}{\longrightarrow}H^0(\mathcal{O}(7))$. Indeed, the three components produce respectively the degree-seven monomials in which the exponent of $v$ belongs to $\{0,1\}$, $\{2,3,4\}$ and $\{5,6,7\}$. Consider next the section $D_1$ induced by the embedding $\mathcal{O}_L(1)\hookrightarrow\mathcal{O}_L(2)^{\oplus2}\oplus\mathcal{O}_L$ given by $(u,v,0)$. Its ambient normal bundle is $\mathcal{O}(1)\oplus\mathcal{O}(2)\oplus\mathcal{O}(-1)$. Consider the anticanonical section:
\[
P_1=(ux_2-vx_1)x_2^2+wx_1^3+u^3x_1^2y+u^7y^3.
\]
It vanishes along $D_1$, and its normal map induces the isomorphism:
\[
H^0\bigl(\mathcal{O}(1)\oplus\mathcal{O}(2)\oplus\mathcal{O}(-1)\bigr)\overset{(u^3,v^2,0)}{\longrightarrow}H^0(\mathcal{O}(4)).
\]
Indeed, the first two components produce all five degree-four monomials in $u,v$, while $H^0(\CP^1,\mathcal{O}(-1))=0$. By the preliminary deformation argument, a general anticanonical hypersurface contains curves of both types having normal bundle $\mathcal{O}_{\CP^1}(-1)^{\oplus2}$. These curves are disjoint: every curve of the type $D_1$ lies in the distinguished projective subbundle $(y=0)$, since the component of the defining embedding in the summand $\mathcal{O}_L$ belongs to $H^0(\CP^1,\mathcal{O}(-1))=0$, whereas the curves of the type $D_0$ under consideration arise from embeddings whose last component is a non-zero constant and hence avoid this subbundle. We now estimate the number of fiber lines that can meet these two curves. Let $\mathfrak{D}\subset\CP^2$ be the discriminant of the family of plane cubics induced by the anticanonical hypersurface. The discriminant of a ternary cubic is homogeneous of degree twelve in its coefficients and transforms under linear changes of variables by the twelfth power of the determinant. Consequently, in our situation it is a section of:
\[
(\det E^*)^{\otimes12}\otimes\mathcal{O}_{\CP^2}(84)\simeq\mathcal{O}_{\CP^2}(36).
\]
Thus $\mathfrak{D}$ has degree $36$. Moreover, the curves $D_0$ and $D_1$ can be chosen so that neither of their projections is contained in the discriminant. Indeed, the fiber of $(P_0=0)$ over $[0:1:0]$ is the smooth plane cubic $x_1^3+x_2^3+x_2y^2=0$, whereas the fiber of $(P_1=0)$ over $[1:0:0]$ is the smooth plane cubic $x_2^3+x_1^2y+y^3=0$. The existence of a smooth cubic over a point of the projected line is an open condition in the corresponding incidence space. The preliminary deformation argument therefore ensures that a general anticanonical hypersurface contains curves of both types with this additional property.

Every plane cubic containing a line is singular, so the base points corresponding to the $177$ fiber lines counted above belong to $\mathfrak{D}$. Since the projections of $D_0$ and $D_1$ are lines not contained in $\mathfrak{D}$, B\'ezout's theorem shows that each meets $\mathfrak{D}$ in at most $36$ distinct points. As there is at most one enumerated fiber line over each base point, at most $72$ of the $177$ fiber lines can meet $D_0\cup D_1$. Consequently, at least $105$ fiber lines are disjoint from both curves. Choose one such fiber line $F$ for contraction together with $D_0$ and $D_1$. Their classes generate $H_2(Y,\Z)$ and satisfy the relation $[D_0]=[D_1]+[F]$. Moreover, by the normal-bundle argument established above, all the enumerated fiber lines have normal bundle $\mathcal{O}_{\CP^1}(-1)^{\oplus2}$. Thus the conifold-transition criterion applies. At least $104$ remaining fiber lines are disjoint from the contracted locus, since distinct enumerated fiber lines lie in distinct fibers. Their images in the nodal threefold therefore lie in its regular locus and retain their normal bundles. By Lemma~\ref{lem:persistence-minus-one-curves}, these curves persist simultaneously under smoothing after possibly shrinking the parameter disc.

\smallskip
\noindent\textit{The $B_4$ and $C_4$ constructions.} The cases $B_4=\CP^1\times\CP^3$ and $C_4=\CP^2\times\CP^2$ follow from the more general result established in \cite[Theorem~3 and Proposition~4]{xu2013conifold}. A general anticanonical hypersurface in either product contains three smooth rational curves of respective degrees $(1,0)$, $(0,1)$ and $(1,1)$, each having normal bundle $\mathcal{O}_{\CP^1}(-1)^{\oplus2}$. Moreover, any two smooth rational curves with this normal bundle and distinct degrees belonging to these three types are disjoint on a general anticanonical hypersurface. In the $B_4$ case, all the $64$ fiber curves counted above have degree $(1,0)$, whereas in the $C_4$ case, all the $189$ fiber lines have degree $(0,1)$. Their pairwise disjointness and normal bundles have already been established. Consequently, exactly one curve from each of these enumerative families is contracted in the corresponding transition, while all the remaining curves are disjoint from the contracted locus. Thus the remaining $63$ and $188$ fiber curves, respectively, persist simultaneously under smoothing by Lemma~\ref{lem:persistence-minus-one-curves}. Combining the preceding constructions, we obtain:
\[
\begin{array}{c|c|c}
\text{Ambient fourfold}&\text{Fiber curves counted}&\text{Fiber curves persisting (at least)}\\
\hline
B_2&48&35\\
B_3&60&49\\
B_4&64&63\\
C_1&177&104\\
C_4&189&188
\end{array}
\]

In each case, the contraction involves three disjoint rational curves with normal bundle $\mathcal{O}_{\CP^1}(-1)^{\oplus2}$ whose classes generate the integral second homology group of the initial anticanonical hypersurface. The corresponding nontrivial homological relation, with all coefficients non-zero, ensures the existence of a smoothing with holomorphically trivial canonical bundle by the conifold-transition theorem \cite{friedman1986simultaneous,friedman1991threefolds}. For completeness, we recover the diffeomorphism types directly from the Euler characteristics of the initial anticanonical hypersurfaces. If $Y\subset Z$ is anticanonical, the adjunction formula and the Chern--Gauss--Bonnet theorem give: $\displaystyle\chi(Y)=\int_Z\left(c_1(Z)c_3(Z)-c_1(Z)^2c_2(Z)\right)$. For $Z=\CP_{\CP^d}(E)$, with $E=\bigoplus_i\mathcal{O}_{\CP^d}(a_i)$, we have $\displaystyle c(TZ)=(1+H)^{d+1}\prod_i(1+\xi+a_iH)$. Applying the projective-bundle formula gives the Euler characteristics listed below.

Since three ordinary double points are smoothed, the resulting smooth threefold $\widetilde{Y}$ satisfies $\chi(\widetilde{Y})=\chi(Y)-6$. Moreover, the initial threefold $Y$ is simply connected by the Lefschetz hyperplane theorem, and the conifold transition preserves the fundamental group. Hence $\widetilde{Y}$ is simply connected. Denoting by $\Gamma_1,\Gamma_2,\Gamma_3$ the three contracted curves, the integral homology formula for a conifold transition gives: $\displaystyle H_2(\widetilde{Y},\Z)\simeq\frac{H_2(Y,\Z)}{\langle[\Gamma_1],[\Gamma_2],[\Gamma_3]\rangle}=0$, where the last equality follows from the fact that the contracted curve classes generate $H_2(Y,\Z)$. By Poincar\'e duality, $H^4(\widetilde{Y},\Z)=0$. The universal coefficient theorem therefore implies that $\operatorname{Ext}_{\Z}^1(H_3(\widetilde{Y},\Z),\Z)=0$, so $H_3(\widetilde{Y},\Z)$ is torsion-free. Together with simple connectedness and Poincar\'e duality, this shows that $\widetilde{Y}$ has torsion-free integral homology. Furthermore, since $K_{\widetilde{Y}}\simeq\mathcal{O}_{\widetilde{Y}}$, we have $w_2(\widetilde{Y})\equiv c_1(\widetilde{Y})\equiv0\pmod2$, while $p_1(\widetilde{Y})=0$ since $H^4(\widetilde{Y},\Z)=0$. We may therefore apply Wall's classification theorem for simply connected, closed, oriented, smooth spin six-manifolds with torsion-free integral homology \cite{wall1966classification}. Since $H^2(\widetilde{Y},\Z)=0$, the diffeomorphism type of $\widetilde{Y}$ is determined by its third Betti number. More precisely, $\widetilde{Y}$ is diffeomorphic to $X_k=\#_k(\Sp^3\times\Sp^3)$, where:
\[
k=\frac{b_3(\widetilde{Y})}{2}=1-\frac{\chi(\widetilde{Y})}{2}=4-\frac{\chi(Y)}{2}.
\]
\[
\begin{array}{c|c|c}
\text{Ambient fourfold}&\chi(Y)&\text{Smooth threefold}\\
\hline
B_2&-200&X_{104}\\
B_3&-176&X_{92}\\
B_4&-168&X_{88}\\
C_1&-186&X_{97}\\
C_4&-162&X_{85}
\end{array}
\]
Since each of these smoothings contains at least one surviving rational curve, we conclude that there exist non-Kobayashi-hyperbolic complex structures with holomorphically trivial canonical bundle on $X_{85}$, $X_{88}$, $X_{92}$, $X_{97}$ and $X_{104}$.

\item \textbf{Friedman's construction.} We finally consider Friedman's construction \cite{friedman1991threefolds}, which allows us to exhibit Kobayashi non-hyperbolic complex structures with trivial canonical bundle on $X_k$ for every $k\geq103$. The starting point is the construction, originating in the work of H. Clemens \cite{clemens1983homological} and developed by R. Friedman, of smooth quintic threefolds in $\CP^4$ containing arbitrarily many pairwise disjoint smooth rational curves with normal bundle $\mathcal{O}_{\CP^1}(-1)^{\oplus2}$, one of which is a line (see \cite[pp.~129--130]{friedman1991threefolds} and \cite[p.~83]{bozhkov1994geometry}). Fix an integer $r\geq2$ and choose such a smooth quintic threefold $N\subset\CP^4$ containing $r+1$ pairwise disjoint rational curves $C_1,\ldots,C_{r+1}$ with normal bundle $\mathcal{O}_{\CP^1}(-1)^{\oplus2}$, where $C_1$ is a line. Contracting $C_1,\ldots,C_r$ and leaving $C_{r+1}$ uncontracted, we obtain a compact complex threefold $Y_0$ with precisely $r$ ordinary double points. Denote by $\rho:N\longrightarrow Y_0$ the contraction map. By the Lefschetz hyperplane theorem, $N$ is simply connected and $H_2(N,\Z)\simeq\Z$, generated by the class $[\ell]$ of a line. Writing $[C_j]=d_j[\ell]$, where $d_j>0$ denotes the degree of $C_j$, and setting $\lambda_j=1$ for $1\leq j\leq r-1$ and $\displaystyle\lambda_r=-\frac{d_1+\cdots+d_{r-1}}{d_r}$, we obtain: $\displaystyle\sum_{j=1}^r\lambda_j[C_j]=0$ in $H_2(N,\C)$, with $\lambda_j\neq0$ for every $j$. By Poincar\'e duality and the Hodge decomposition, this gives the required relation in $H^2(N,\Omega_N^2)$. Since $K_N\simeq\mathcal{O}_N$ and $H^1(N,\mathcal{O}_N)=H^2(N,\mathcal{O}_N)=0$, Friedman's smoothing theorem yields a one-parameter smoothing $\pi:\mathcal{Y}\longrightarrow\Delta$ of $Y_0$ whose nearby smooth fibers have holomorphically trivial canonical bundle. Let $M=Y_t$ be a sufficiently nearby smooth fiber. Since $C_1$ is a line, the contracted curve classes generate $H_2(N,\Z)$. By Friedman's topological calculations \cite[Lemma~8.1 and Corollary~8.8]{friedman1991threefolds}, we have: $\displaystyle\pi_1(M)\simeq\pi_1(N)=0$, and $\displaystyle H_2(M,\Z)\simeq\frac{H_2(N,\Z)}{\langle[C_1],\ldots,[C_r]\rangle}=0$. On the other hand, since $N$ is a smooth quintic threefold, we have $\chi(N)=-200$. The conifold transition gives: $\chi(M)=\chi(N)-2r=-200-2r$. As in the preceding constructions, Poincar\'e duality, the universal coefficient theorem and the triviality of the canonical bundle ensure that the hypotheses of Wall's classification theorem are satisfied. Consequently:
\[
M\underset{\mathscr{C}^\infty}{\simeq}\#_{b_3(M)/2}(\Sp^3\times\Sp^3)=\#_{r+101}(\Sp^3\times\Sp^3),
\]
since $b_3(M)=2-\chi(M)=2(r+101)$. Finally, since $C_{r+1}$ is disjoint from the contracted curves, its image $C:=\rho(C_{r+1})$ lies in the regular locus of $Y_0$ and retains its normal bundle $\mathcal{O}_{\CP^1}(-1)^{\oplus2}$. By Lemma~\ref{lem:persistence-minus-one-curves}, the curve $C$ persists under smoothing. Thus every sufficiently nearby smooth fiber contains a rational curve and is therefore Kobayashi non-hyperbolic. Setting $k=r+101$, we conclude that, for every $k\geq103$, the manifold $X_k=\#_k(\Sp^3\times\Sp^3)$ admits a Kobayashi non-hyperbolic complex structure with holomorphically trivial canonical bundle.
\end{itemize}

\bibliographystyle{alpha}
\bibliography{p-cyc}
\end{document}